\documentclass[reqno, twoside, 12pt]{amsart}

\usepackage[utf8]{inputenc}    
\usepackage[shortlabels,inline]{enumitem} 
\usepackage[backend=biber,style=alphabetic, backref=true, maxbibnames=99]{biblatex}
\usepackage{comment}
\usepackage{microtype}
\usepackage{lipsum}

\usepackage[english]{babel}       
\usepackage{amsthm, xpatch}               
\usepackage{amsmath,amssymb}      
\usepackage{amsfonts}             
\usepackage{dsfont}              
\usepackage{stmaryrd}           
\usepackage{mathrsfs}
\usepackage{manfnt}
\usepackage{upgreek}
\usepackage{apptools}

\usepackage{faktor}

\usepackage[dvipsnames]{xcolor}
\definecolor{rred}{RGB}{255,0,0}
\usepackage[a4paper, left=1.25in, right=1in, top=1in, bottom=1.5in]{geometry} 
\usepackage{graphicx}           
\usepackage{mathtools}          
\usepackage{listings}           
\usepackage{todonotes}          
\usepackage{tikz}\usetikzlibrary{matrix,arrows,calc,decorations.pathmorphing} 
\usepackage{tikz-cd}            
\usepackage[autostyle]{csquotes} 
\usepackage{hyperref}           
\usepackage{adjustbox}
\allowdisplaybreaks

\newtheorem{FactCounter}{dummy}[section] 
\newtheorem{theorem}[FactCounter]{Theorem}
\newtheorem{corollary}[FactCounter]{Corollary}
\newtheorem{lemma}[FactCounter]{Lemma}
\newtheorem{proposition}[FactCounter]{Proposition}

\theoremstyle{definition}
\newtheorem{definition}[FactCounter]{Definition}

\theoremstyle{definition}

\theoremstyle{definition}

\theoremstyle{remark}
\newtheorem{remark}[FactCounter]{Remark}

\theoremstyle{remark}

\theoremstyle{remark}

\theoremstyle{remark}

\theoremstyle{definition}
\newtheorem{example}[FactCounter]{Example}

\theoremstyle{definition}

\theoremstyle{definition}

\theoremstyle{definition}

\theoremstyle{plain}

\newcommand\N{\mathds{N}}

\newcommand\R{\mathds{R}}

\newcommand\cre{\preccurlyeq}

\newcommand{\onto}{\twoheadrightarrow}

\newcommand{\lra}{\longrightarrow}%
\newcommand{\Ra}{\Rightarrow}%
\newcommand{\La}{\Leftarrow}%
\DeclareRobustCommand\lonto
     {\relbar\joinrel\twoheadrightarrow}
\DeclareRobustCommand\linto
     {\lhook\joinrel\longrightarrow}

\DeclareMathOperator*{\bdwedge}{\bigwedge\mkern-15mu\bigwedge}

\newcommand{\subsetsim}{\mathrel{\ooalign{\raise.4ex\hbox{$\subset$}\cr$\raise-.9ex\hbox{$\sim$}$}}}
\newcommand{\subsetnsim}{\mathrel{\ooalign{\raise.4ex\hbox{$\subset$}\cr$\raise-.9ex\hbox{$\not\sim$}$}}}
\newcommand{\supsetsim}{\mathrel{\ooalign{\raise.4ex\hbox{$\supset$}\cr$\raise-.9ex\hbox{$\sim$}$}}}
\newcommand{\supsetnsim}{\mathrel{\ooalign{\raise.4ex\hbox{$\subset$}\cr$\raise-.9ex\hbox{$\not\sim$}$}}}

\let\emptyset\varnothing

\let\phi\varphi

\let\epsilon\varepsilon

\calclayout

\hypersetup{colorlinks=true}    

\colorlet{red}{BrickRed}
\colorlet{green}{OliveGreen}
\colorlet{magenta}{Thistle}

\makeatletter
\tikzset{
    dot diameter/.store in=\dot@diameter,
    dot diameter=3pt,
    dot spacing/.store in=\dot@spacing,
    dot spacing=10pt,
    dots/.style={
        line width=\dot@diameter,
        line cap=round,
        dash pattern=on 0pt off \dot@spacing
    }
}
\makeatother

\makeatletter
\def\@tocline#1#2#3#4#5#6#7{\relax
	\ifnum #1>\c@tocdepth 
	\else
	\par \addpenalty\@secpenalty\addvspace{#2}%
	\begingroup \hyphenpenalty\@M
	\@ifempty{#4}{%
		\@tempdima\csname r@tocindent\number#1\endcsname\relax
	}{%
		\@tempdima#4\relax
	}%
	\parindent\z@ \leftskip#3\relax \advance\leftskip\@tempdima\relax
	\rightskip\@pnumwidth plus4em \parfillskip-\@pnumwidth
	#5\leavevmode\hskip-\@tempdima
	\ifcase #1
	\or\or \hskip 1em \or \hskip 2em \else \hskip 3em \fi%
	#6\nobreak\relax
	\dotfill\hbox to\@pnumwidth{\@tocpagenum{#7}}\par
	\nobreak
	\endgroup
	\fi}
\makeatother

\usepackage{latexsym}
\newtheorem{customtheorem}{Theorem}
\date{\today}

\title[Convexity relations and the patching condition in $ \ell $-groups]{Convexity relations and the patching condition in lattice-ordered Abelian groups}
\author[R. J. Palomino Piepenborn]{Ricardo Jesús Palomino Piepenborn}
\address{Instituto de Matemática, Estatística e Ciência da Computação,  Universidade de São Paulo, Rua do Matão, 1010, São Paulo, 05508–090, SP, Brasil}
\email{\href{mailto:ricardo.palomino@ime.usp.br}{ricardo.palomino@ime.usp.br}}
\urladdr{\href{http://www.rjpp.net}{http://www.rjpp.net}}

\author[J. Stokes-Waters]{John Stokes-Waters}
\address{Department of Mathematics, The University of Manchester, Alan Turing Building, Oxford Rd, Manchester, M13 9PL, UK}
\email{\href{mailto:john.stokes-waters@manchester.ac.uk}{john.stokes-waters@manchester.ac.uk}}

\thanks{RJPP was partially supported by FAPESP, the São Paulo Research Foundation, Brazil; process number 2026/17929-2. JSW was supported by the Heilbronn Doctoral Partnership.}

\begin{document}

\maketitle
\begin{abstract}
We extend Prestel and Schwartz's notion of a convexity relation on a totally ordered Abelian group and define convexity relations on a lattice-ordered Abelian group ($ \ell $-group for short) $ G $ as binary predicates  $ \cre $ on $ G^+ $ satisfying a finite set of axioms. Each convexity relation $ \cre $ on $ G $ yields a set of $ \cre $-ideals. The resulting $ \cre $-ideals  are used to prove that convexity relations on $ G $ are in bijective correspondence with inductive nuclei on the frame  of $ \ell $-ideals of $ G $, as well as with spectral subspaces containing $ G $ of the spectral root system $ \ell\text{-Spec}(G) $. We introduce the patching condition on a convexity relation $ \cre $  as a first-order  condition on $ \cre $ which provides an abstraction of Shen and Weispfenning's notion of an $ \ell $-group of functions being closed under patching. The patching condition admits 18 equivalent characterizations which we relate with various parts of the literature, such as  Rump's $ d $-projectability condition on  $ \ell $-groups and Tressl's diamond construction of $ z $-ideals in rings of continuous functions. We also prove that the category of $ \ell $-groups with convexity relations and $ \ell $-group morphisms preserving the convexity relations is complete and cocomplete by showing that a certain forgetful functor is topological. 
\end{abstract}

\tableofcontents

\newpage
\section{Introduction}

The motivation for this work stems from the model theory of lattice-ordered Abelian groups (henceforth, $ \ell $-groups) as we now explain. An  $ \ell $-subgroup $ G \subseteq N^X $ of functions   from a set $ X $ to a totally ordered Abelian group (henceforth, $ o $-group) $ N $ is defined in \cite[p. 5]{shenweis} to be \textit{closed under patching} if  for all $ G $-zero sets $ A, B \subseteq X $ and all  $ f, g \in G $, \[
f_{\upharpoonright A\cap B} = g_{\upharpoonright A\cap B} \implies \exists h \in G\  (h_{\upharpoonright A} = f_{\upharpoonright A} \ \text{ and } \ h_{\upharpoonright B} = g_{\upharpoonright B})
,\] where a \textit{$ G $-zero set} is a subset of $ X $ of the form $ \{ f= 0 \}:= \{  x\in X \mid f(x)=0\} $ for some $ f \in G $. Shen and Weispfenning show in  \cite[Theorem 2.1]{shenweis} that there exists a primitive recursive procedure in a two-sorted language, uniform across all divisible $ \ell $-groups of functions $ G $ which are closed under patching,  which reduces every first-order property of $ G $ to a first-order property of the lattice of $ G $-zero sets. Hence divisibility and closedness under patching are two conditions  which ensure an Ax-Kochen-Ershov principle for $ \ell $-groups of functions. This result was used extensively in the second author's work on \textit{valued $ \ell $-groups} \cite{john}, which are expansions of $ \ell $-groups  by a map into a bounded distributive lattice resembling the map $ f \mapsto \{ f=0 \}  $.

The condition of being closed under patching appears as the \textit{patchwork property}  in Weispfenning's treatment of the model theory of $ \ell $-groups in  \cite{weis.mod_th}, where  it is also used as a somewhat ad hoc tool to obtain model-theoretic results. The  sheaf-like flavour of the patching condition for $ \ell $-groups of functions is partially explained in Weispfenning's two-sorted abstract  framework  of \textit{lattice products} \cite{weispfenning.latprod, weis.latprod}, on which many of the ideas in \cite{shenweis} rest. More precisely, the category of lattice products satisfying the \textit{$ \infty $-patchwork principle} \cite[24-25]{weispfenning.latprod} is isomorphic to the category of non-empty sheaves of $ \mathscr{L} $-structures over topological spaces (with suitable morphisms) \cite[Part I,  2.3 and 2.10]{weispfenning.latprod}, and the patching condition for $ \ell $-groups of functions is a particular case of the $ 2 $-patchwork principle for lattice products. Such patchwork principles have also appeared in Krauss and Clark's universal-algebraic treatment of sheaves of structures via \textit{global subdirect products} \cite{global_subdirect}.

Driven by the model-theoretic significance of the patching condition for $ \ell $-groups of functions, our main contribution in this paper is to define a one-sorted first-order abstraction of the patching condition for arbitrary $ \ell $-groups and to provide an in-depth analysis of all its algebraic, topological and sheaf-theoretical content; see Theorem \ref{thm.B}. The framework which we present here shows that this patching condition is closely tied with  structural properties of an $ \ell $-group, some of which have not received much attention until now. Some of these structural properties have appeared sparsely in the literature on frames, $ \ell $-groups and rings of continuous functions, and we show how all of these can be regarded as particular instances  of the patching condition. The application of this abstract notion of the patching condition to the model theory of $ \ell $-groups will be carried out in a sequel to this paper.

A first problem to tackle is to suitably adapt the patching condition  for $ \ell $-groups of functions to arbitrary $ \ell $-groups. It is well known  that an arbitrary $ \ell $-group  $ G $ admits functional representations, that is,  $ \ell $-group embeddings $\epsilon: G \linto N^X $ for some set $ X $ and some $ o  $-group $ N $. It was observed by the first author in \cite[p. 67]{rjpp.thesis} that some functional representations $ \epsilon  $ of $ G $ yield an $ \ell $-group of functions $ \epsilon(G) $ closed under patching, while others do not. In particular, the patching condition is a property which depends on the functional representation of an $ \ell $-group, and not on the $ \ell $-group itself. Therefore, to define a suitable patching condition on an arbitrary $ \ell $-group $ G $ one must first enrich $ G $ in such a way that the resulting structure remembers some form of functional representation of $ G $. The set (or better, the space) $ \ell\text{-Spec}(G) $ of prime $ \ell $-ideals of an $ \ell $-group $ G $ serves as a universal substrate capturing all functional representations of $ G $. More precisely, if $ G \subseteq N^X $ is an $ \ell $-group of functions, then there exists a subset $ \widetilde{X} \subseteq \ell\text{-Spec}(G) $ and a map $ X \lra \widetilde{X} $ such that $ G $ is isomorphic to an $ \ell $-group of functions on $ \widetilde{X} $ (cf. Corollary \ref{cor.dense_inter_zero} and Example \ref{ex.abstract}). Hence enriching an $ \ell $-group $ G $ with information about a subset $ X \subseteq \ell\text{-Spec}(G) $ gives access to functional representations of $ G $ and thus to the patching condition. Such an enrichment has a precedent in commutative ring theory via Prestel and Schmid's radical relations on rings as discussed below. Convexity relations  on $ \ell $-groups $ G $ are  analogues of radical relations  which serve to capture information about subsets of prime $ \ell $-ideals of $ G $.

Prestel and Schmid introduced in \cite[Section 2]{prestel/schmid.ex_closed_dom_rad_rel} \textit{radical relations} as binary predicates $ \leqq $ on rings $ A $ satisfying a finite set of axioms  which capture information about subsets $ X \subseteq \text{Spec}(A) $ of the Zariski spectrum of $ A $. This was further developed by Prestel and Schwartz in \cite[Section 4]{prestel/schwartz.mod_th_rcr}, where they show that for every radical relation $ \leqq $ on $ A $ there exists a \textit{spectral subspace} \cite{dickmann/schwartz/tressl.specbook} $ \text{Spec}(A, \leqq) \subseteq \text{Spec}(A)$ with \[
a \leqq b \iff V (a)\cap \text{Spec}(A, \leqq) \subseteq V (b)\cap \text{Spec}(A, \leqq)
\] for all $ a, b \in A $, where $ V(a):= \{ \mathfrak{p} \in \text{Spec}(A)\mid a \in \mathfrak{p} \}  $. The usual radical relation $ b \in \sqrt{(a)} $ on a ring is the one corresponding to the full spectrum  $ \text{Spec}(A) $. Hence radical relations on rings remember information of certain spectral subspaces $ X \subseteq \text{Spec}(A) $ by interpreting the partial order of the poset $ \{ V(a) \cap X \mid a \in A \}  $. For certain classes of rings, such as \textit{real closed rings} \cite{schwartz.basic}, radical relations are in bijective correspondence with all spectral subspaces of $  \text{Spec}(A)$, and each radical relation $ \leqq $ interprets exactly the partial order of the dual  bounded distributive lattice  $ \overline{\mathcal{K}}(\text{Spec}(A, \leqq)) $ of  closed constructible subsets of the spectral space $ \text{Spec}(A, \leqq) $.

Prestel and Schwartz briefly introduce analogues of radical relations for $ o $-groups in \cite[Section 6]{prestel/schwartz.mod_th_rcr} which they term \textit{convexity relations}. These are binary relations on the positive cone of an $ o $-group satisfying finitely many axioms and which admit a representation via subsets of convex subgroups analogous to the representation of radical relations in rings as explained above.   Our definition of a dense convexity relation on an arbitrary $ \ell $-group $ G $ (Definition \ref{def.conv_rel}) specializes to that of Prestel and Schwartz  whenever $ G $ is an $ o $-group (Lemma \ref{lem.prestel_sch}). In Section \ref{sec.conv} we introduce three important examples of convexity relations on $ \ell $-groups: the standard convexity relation $ \cre^{\text{st}} $ and the polar relation $ \cre^{\perp} $ in any $ \ell $-group (Definitions \ref{def.st_conv_rel} and \ref{def.pol_rel}), and the relation $ \cre_z$ in $ \ell $-groups of functions (Definition \ref{def.z-conv_rel}). We use these throughout as concrete examples and sources of inspiration for the abstract development of convexity relations. For example, Proposition \ref{prop.semi} shows that \textit{semi-boolean $ \ell $-groups} are exactly those $ \ell $-groups $ G $ for which $ \cre^{\perp}	 $ is the unique dense convexity relation on $ G $.

Each convexity relation $ \cre $ on an $ \ell $-group gives rise to the notion of a \textit{$ \cre $-ideal}, which is roughly speaking, an $ \ell $-subgroup which is upwards-closed for $ \cre $ (Definition  \ref{def.cre-id}). For example, \textit{$ d $-ideals} in $ \ell $-groups are exactly the $ \cre^{\perp} $-ideals,  and \textit{$ z $-ideals} in  rings of continuous functions are exactly the $ \cre_z $-ideals, see Lemma \ref{lem.prop_prec-id.polar_imples_prec_perp} and Example \ref{ex.z-id}. 

Every $ \cre $-ideal is an $ \ell $-ideal (Lemma \ref{lem.prop_prec-id.l-id}), and every subset $ S \subseteq G $ is contained in a smallest $ \cre $-ideal $ \langle S \rangle_{\cre} $. This yields a map $ \langle - \rangle_{\cre} : \ell\text{-Id}(G) \lra  \ell\text{-Id}(G)$  on the frame of $ \ell $-ideals of $ G $. Moreover, $ \cre $ defines the subset $ \ell\text{-Spec}(G, \cre) \subseteq \ell\text{-Spec}(G) $ of those prime $ \ell $-ideals of $ G $ which are also $ \cre $-ideals. The relationship of these constructions is summarized in the next theorem, which can be regarded as an extension of Prestel and Schwartz's representation theorem for convexity relations on $ o $-groups:

\renewcommand{\thecustomtheorem}{A}
\begin{customtheorem}\label{thm.A}
Let $ G $ be an $ \ell $-group. There exist bijective correspondences:
\begin{center}
\begin{tikzpicture}[
  node distance=1.5cm,
  arr/.style={->}
]

\node (A) {$\{\text{inductive nuclei } j\colon \ell\text{-}\mathrm{Id}(G)\lra \ell\text{-}\mathrm{Id}(G)\}$};
\node (B) [below=of A] {$\{\text{convexity relations } \cre \text{ on } G\}$};
\node (C) [below=of B] {$\{\text{spectral subspaces } X\subseteq \ell\text{-}\mathrm{Spec}(G) \text{ with } G\in X\}$};

\draw[arr] ([xshift=-4pt]A.south) -- node[left=2pt]  {$\cre_{(-)}$}
                                     ([xshift=-4pt]B.north);
\draw[arr] ([xshift=4pt]B.north)  -- node[right=2pt] {$\langle \ \rangle_{(-)}$}
                                     ([xshift=4pt]A.south);

\draw[arr] ([xshift=-4pt]B.south) -- node[left=2pt]  {$\ell\text{-}\mathrm{Spec}(G,-)$}
                                     ([xshift=-4pt]C.north);
\draw[arr] ([xshift=4pt]C.north)  -- node[right=2pt] {$\cre_{(-)}$}
                                     ([xshift=4pt]B.south);

\end{tikzpicture}	
\end{center}
Moreover, these restrict to bijective correspondences between dense inductive nuclei on $ \ell\emph{-Id}(G) $, dense convexity relations on $ G $, and dense spectral subspaces  $X \subseteq  \ell\emph{-Spec}(G) $ with $ G \in X $.
\end{customtheorem}

\begin{proof}
	This is Theorem \ref{thm.ind-nuclei-arise-from-conv-rels} and Theorem \ref{cor.bij-of-conv-rels-and-procons}. See the introduction to Section \ref{sec.nucl} for the definition of an inductive nucleus and Definition \ref{def.conv_rel_from_subset} for the definition of the convexity relation corresponding to  $ X \subseteq \ell\text{-Spec}(G) $.
\end{proof}

Throughout this paper, the improper  $  \ell$-ideal $ G $ is regarded as a prime $ \ell $-ideal and thus $ G \in \ell\text{-Spec}(G) $. This condition was first considered by Schwartz in \cite{schwartz.sheaves}, and it ensures that the set $ \ell\text{-Spec}(G) $ of all prime $ \ell $-ideals is a spectral space and that the assignment $ G \mapsto \ell\text{-Spec}(G)$ is functorial. Note that if $ \ell\text{-Spec}^*(G) $ denotes the set of proper prime $ \ell $-ideals of $ G $, then the map $ G \mapsto \ell\text{-Spec}^*(G) $ is not functorial: consider the inclusion $ G \subseteq H $, where $ G $ is a proper prime $ \ell $-ideal of $ H $. Section \ref{sec.prelim} fixes the notation and terminology on $ \ell $-groups and summarizes the main properties of the spectral space   $ \ell\text{-Spec} (G) $, with particular emphasis on its relationship with the algebraic structure on $ G $. All the topological constructions related to $ \ell\text{-Spec}(G) $ are contained in Sections \ref{sec.spec} and  \ref{sec.cat}; functoriality of the $ \ell $-spectrum is key in the categorical development of $ \ell $-groups with convexity relations in Section \ref{sec.cat}.

It was observed in \cite[Section 4]{prestel/schwartz.mod_th_rcr} that in general, radical relations on rings $ A $ are not fully classified by spectral subspaces $ X \subseteq \text{Spec}(A) $. Therefore Theorem \ref{thm.A} shows that the relationship between convexity relations and $ \ell $-spectra is tighter than the relationship between radical relations and Zariski spectra. The frame-theoretic content of Theorem \ref{thm.A} is fully contained in Section \ref{sec.nucl}, and Sections \ref{sec.nucl} and \ref{sec.spec} can be read independently of each other. We remark that one of the consequences of Theorem \ref{thm.A} is that the set $ \cre$$\text{-Id}(G) $ of $ \cre $-ideals of $ G $ is an algebraic frame with FIP (Corollary \ref{cor.cre-id_alg_frm}). Some topological results in Section \ref{sec.spec} are an immediate consequence of Theorem \ref{thm.A} together with the results on inductive nuclei induced by prime elements in algebraic frames as developed in \cite[Sections 3 and 4]{mart_frames} by Bhattacharjee, Klingler and McGovern. We carry out the topological analysis in Section \ref{sec.spec} independently of the results on inductive nuclei in order to show directly how the algebraic properties of convexity relations and $ \cre $-ideals are witnessed topologically. This is particularly relevant for the proofs of the separation theorem and the Nullstellensatz for $ \cre $-ideals, see Theorems \ref{thm.sepa} and \ref{thm.nulls}, respectively. 

The patching condition for an arbitrary convexity relation is first presented in Definition \ref{def.cre_patch} in connection with the dense convexity relation $ \cre_z $ on $ \ell $-groups of functions.   Remark \ref{rem.closed_under_patch_z-cre} shows that Shen and Weispfenning's notion of an $ \ell $-group of functions $ G \subseteq N^X $ being closed under patching is equivalent to the statement that the convexity relation $ \cre_z $ on $ G $ satisfies the patching condition. We now give a compilation of all the equivalent characterizations of the patching condition for a convexity relation which are proved throughout the paper. Each of these characterizations appears naturally at different stages of the development of the abstract framework of convexity relations. The proof of Theorem \ref{thm.B} below is a guideline explaining  where each of the equivalences can be found and what sort of proof dependencies arise in these characterizations.

\renewcommand{\thecustomtheorem}{B}
\begin{customtheorem}\label{thm.B}
Let $ \cre $ be a convexity relation on an $ \ell $-group $ G $. The following are equivalent:
\begin{enumerate}[\normalfont(i)]
		\item The sum of an arbitrary non-empty set of $ \cre  $-ideals is a $ \cre $-ideal.
	\item The sum of two $ \cre  $-ideals is a $ \cre $-ideal \emph{(}i.e., $ \cre$\emph{-Id}$(G)$ is a sublattice of $ \ell\emph{-Id}(G)$\emph{)}. 
\item The sum of two principal $ \cre $-ideals is a  $ \cre $-ideal.
\item  $ \langle a \rangle_{\cre}+ \langle b \rangle_{\cre} = \langle |a|\vee |b| \rangle_{\cre}  $ for all $ a, b \in G $.
\item $ \langle a \rangle_{\cre}+ \langle b \rangle_{\cre} = \langle |a|+|b| \rangle_{\cre}  $ for all $ a, b \in G $.
\item\label{thm.B.patch}  $ \cre $ satisfies the \emph{patching condition}, that is,  for all $ a, b \in G^+ $ and all $c,d \in G$:
\[
  a + b \cre |c-d | \Ra \exists h \in G\emph{(} a \cre |h-c|  \text{ and }  b \cre |h-d| \emph{)}
.\] 
\item $ \cre $ satisfies the following  condition for all $ n \geq 2 $, $ a_i \in G^+ $ and $ c_i\in G $:
	\[
\left(\bdwedge_{1 \leq i, j \leq n}  a_i + a_j  \cre |c_i-c_j |\right) \Ra \exists h \in G\left(\bdwedge_{1 \leq i \leq n} a_i \cre |h-c_i | \right)
.\]
\item The Chinese remainder theorem holds for principal $ \cre $-ideals. That is, for all $ n \geq 2 $, $ a_i \in G^+ $ and $  c_i \in G $, if 
	\[
	c_i/\langle a_i+a_j\rangle_{\cre} = c_j/\langle a_i+a_j\rangle_{\cre} \ \text{ for all } \ 1\leq i, j \leq n,
	\] then there exists $ h \in G $ such that
\[
c_i/\langle a_i \rangle_{\cre}= h /\langle a_i \rangle_{\cre} \ \text{ for all } \ 1 \leq i \leq n.
\]
\item  $ \langle - \rangle_{\cre}: \ell\emph{-Id}(G) \lra \ell\emph{-Id}(G) $ preserves arbitrary non-empty joins.
\item $ \langle - \rangle_{\cre}: \ell\emph{-Id}(G) \lra \ell\emph{-Id}(G) $ preserves binary joins.
\item $ \langle - \rangle_{\cre}: \emph{Prin-}\ell\emph{-Id}(G) \lra \ell\emph{-Id}(G) $ preserves binary joins.
\item For all $ I \in \ell\emph{-Id}(G) $, if $ I $ contains a $ \cre $-ideal, then it contains a largest $ \cre $-ideal. 
	\item For all  $\mathfrak{p}\in \ell\emph{-Spec}(G) $, if $ \mathfrak{p} $  contains a prime $\cre$-ideal, then it contains a largest  $ \cre $-ideal (which is necessarily prime).

	\item For all $ C, D \subseteq \ell\emph{-Spec}(G, \cre) $ closed in $ \ell\emph{-Spec}(G, \cre)  $:
		 \[
	\overline{C \cap D}^{\ell\emph{-Spec}(G)}=	\overline{C}^{\ell\emph{-Spec}(G)} \cap \overline{D}^{\ell\emph{-Spec}(G)}.
		\] 
		
	\item For all  $ a, b \in G^+ $: \[
	 \overline{V_{\cre}(a) \cap V_{\cre}(b)}^{\ell\emph{-Spec}(G)} = \overline{V_{\cre}(a) }^{\ell\emph{-Spec}(G)} \cap \overline{V_{\cre}(b) }^{\ell\emph{-Spec}(G)}.
	\] 	
    \item $ \mathfrak{p} + \mathfrak{q}  $ is a $ \cre $-ideal for all $ \mathfrak{p}, \mathfrak{q} \in \ell\emph{-Spec}(G, \cre) $ \emph{(}i.e., $   \ell\emph{-Spec}(G, \cre) $ is a join-subsemilattice of $ \ell\emph{-Id}(G) $\emph{)}. 
	\item $ \ell\emph{-Spec}(G,\cre) $ contains all the branching points of $ \overline{\ell\emph{-Spec}(G,\cre)}^{\ell\emph{-Spec}(G)}$.
	\item\label{thm.B.sheaf} The presheaf $ \mathcal{F}_{\cre}	$ on $ \ell\emph{-Spec}(G,\cre)_{\emph{inv}} $ \emph{(Definition \ref{def.presh})} is a sheaf.
\end{enumerate}
\end{customtheorem}

\begin{proof}
	 The first and main chain of equivalences is (i) $ \Leftrightarrow \ldots \Leftrightarrow$ (viii); this is precisely Theorem \ref{thm.patching_sum}. All  the various other equivalences stem from this as is now explained.

	 Let $ (\bigstar )$ be a placeholder for any of  (i)$ , \ldots,  $ (viii). In the next diagram, the label $ \alpha $ in each arrow $ A \overset{\alpha}{\implies} B $ is the statement containing a direct proof of $ B $ assuming $ A $. An arrow  $ A \overset{\alpha}{\implies} (\bigstar) $ (resp. $ (\bigstar) \overset{\alpha}{\implies} B $) stands for: \enquote{there exists $ n \in \{  \text{i}, \ldots, \text{viii} \}  $ such that $ A \overset{\alpha}{\implies} (n) $ (resp. $ (n) \overset{\alpha}{\implies} B $)}.

\begin{center}
\begin{tikzpicture}[
  imp/.style={
    double, double distance=2pt,
    line width=0.5pt,
    -{Implies}
  },
  impback/.style={
    double, double distance=2pt,
    line width=0.5pt,
    {Implies}-
  },
  iff/.style={
    double, double distance=2pt,
    line width=0.5pt,
    {Implies}-{Implies}
  },
  lab/.style={
    inner sep=2pt,
    font=\scriptsize
  },
]

  \def\R{2.8}
  \def\rin{0.5}
  \def\rout{2.4}
  \def\trimang{9}

  \def\radial#1#2#3#4{%
    \draw[#2]
      ({180-30*(#1-9)}:\rin) --
      ({180-30*(#1-9)}:\rout)
      node[lab, midway, #4] {$#3$};
  }

  \def\chain#1#2#3#4#5{%
    \draw[#3]
      ({180-30*(#1-9)-\trimang}:\R) --
      ({180-30*(#2-9)+\trimang}:\R)
      node[lab, midway, #5] {$#4$};
  }

  \node at (0,0) {$ (\bigstar) $};

  \foreach \n/\condition in {
    9/ix, 10/x, 11/xi, 12/xii, 13/xiii,
    14/xiv, 15/xv, 16/xvi, 17/xvii, 18/xviii
  } {
    \node (cond-\n)
  at ({180-30*(\n-9)}:\R)      {$\mathrm{(\condition)}$};
  }

  \radial{9}{iff}{\ref{rem.patch_map}}{above}
  \radial{10}{iff}{\ref{rem.patch_map}}{xshift=6pt, yshift=8pt}
  \radial{11}{iff}{\ref{rem.patch_map}}{xshift=9pt, yshift=7pt}
  \radial{12}{iff}{\ref{prop.largest}}{xshift=12pt, yshift=2pt}
  \radial{15}{impback}{\ref{thm.patching_equiv_largest_prec-id}}{above}
  \radial{16}{imp}{\ref{thm.patching-and-sum-of-incomparable-prime-ideals}}{xshift=6pt, yshift=7pt}
  \radial{18}{iff}{\ref{thm.patching-via-sheafs}}{left}

  \chain{12}{13}{imp}{\ref{thm.patching_equiv_largest_prec-id}}{above=2pt}
  \chain{13}{14}{imp}{\ref{thm.patching_equiv_largest_prec-id}}{xshift=8pt, yshift=5pt}
  \chain{14}{15}{imp}{\ref{thm.patching_equiv_largest_prec-id}}{xshift=10pt, yshift=4pt}
  \chain{16}{17}{iff}{\ref{cor.patch_branch}}{xshift=10pt, yshift=-5pt}
\draw[imp]
  (cond-16.east)
  to[out=16, in=12, looseness=1.2]
  node[lab, midway, right=4pt]
  {$\ref{thm.patching-and-sum-of-incomparable-prime-ideals}$}
  (cond-13.east);
\end{tikzpicture}
\end{center}
In particular, there is a chain of proof dependencies:
\[
\ref{thm.patching_sum}  \leadsto \ref{prop.largest}\leadsto \ref{thm.patching_equiv_largest_prec-id} \leadsto \ref{thm.patching-and-sum-of-incomparable-prime-ideals} \leadsto \ref{cor.patch_branch}.
\] For example, Corollary \ref{cor.patch_branch} states that $ \cre $ satisfies the patching condition if and only if (xvii) holds. By Theorem \ref{thm.patching-and-sum-of-incomparable-prime-ideals}, $ \cre $ satisfies the patching condition if and only if (xvi) holds. The diagram above shows that the proof of Corollary \ref{cor.patch_branch} is a proof of the equivalence (xvi) $ \Leftrightarrow $ (xvii).
\end{proof}

 The sheaf-theoretical content of the patching condition is subsumed in Theorem \ref{thm.B} \ref{thm.B.sheaf} (Theorem \ref{thm.patching-via-sheafs} below), which builds on and extends Schwartz's structure sheaf on $ \ell\text{-Spec}(G)_{\text{inv}} $ given in \cite{schwartz.sheaves}; see also \cite{rump.z-projectable}. The $ \ell $-group of global sections of the presheaf $ \mathcal{F}_{\cre} $ is canonically isomorphic to $ G $ if and only if $ \cre $ is a dense convexity relation (Remark \ref{rem.global_sec}), hence the patching condition for dense convexity relations captures those dense proconstructible subsets $ X \subseteq \ell\text{-Spec}(G) $ with $ G \in X $ on which $ \mathcal{F}_{\cre} $ yields a sheaf representation of $ G $. The equivalence (i) $ \Leftrightarrow  $ (xviii) in Theorem \ref{thm.B} has a ring-theoretic analogue which inspired part of this work, namely  Schwartz's result in \cite[Satz 3]{schwartz.universelle} that the condition that sums of radical ideals in a ring $ A $ are radical is equivalent to a certain presheaf on $ \text{Spec}(A)_{\text{inv}} $ being a sheaf. The discussion after Theorem \ref{thm.patching_sum} points out that Chinese remainder theorems are known to be responsible for sheaf representations of universal algebras. 

We regard conditions (xvi) and (xvii) in Theorem \ref{thm.B} on branching points as one of the most notable characterizations of the patching condition. For example, this is deployed to prove that $ \ell $-groups with \textit{stranded primes} are exactly those for which every convexity relation has patching (Corollary \ref{cor.weakly-projectable-and-patching}), as well as to construct a plethora of examples of convexity relations without patching (Example \ref{ex.constr_not_patch}). In a spectral root system $ X $ (that is, a spectral space such that the specialization poset is a root system), branching points of $ X $  (Definition \ref{def.branch}) are a special subset of points which give important information about the structure of $ X $. Such branching points have appeared in the context of real spectra and convex extensions of porings \cite{schwartz.convex}, in $ z $-ideals of rings of continuous functions \cite{schwartz.rings_of_cts_functions_as_rcrs, tressl.z-radical}, and in the model theory of real closed rings \cite{piepenborn2024modeltheorylocalreal}. Theorem \ref{thm.B} relates branching points of  spectral subspaces  of $ \ell\text{-Spec}(G) $ to structural properties of $ G $ via the patching condition. In the dense case, Theorem \ref{thm.C} strengthens this conclusion to all branching points of $ \ell\text{-Spec}(G) $.  We hope that the significance of branching points of $ \ell\text{-Spec}(G) $ provided by Theorems \ref{thm.B} and \ref{thm.C} motivates a  systematic  analysis of branching points in arbitrary spectral root systems.

We place particular emphasis on the patching condition for $ \cre^{\perp} $ in arbitrary $ \ell $-groups  and for $ \cre_z $ in rings of continuous functions.  On the one hand we show that Rump's \textit{$ d $-projectable $ \ell $-groups} (Definition \ref{def.d-proj}) are exactly those $ \ell $-groups for which $ \cre^{\perp} $ has patching (Corollary \ref{cor.d-proj_prec_patch}); equivalently, these are $ \ell $-groups for which every dense convexity relation has patching (Corollary \ref{cor.d-proj_andPatch}). On the other hand, it follows from Theorem \ref{thm.B} and Example \ref{ex.z-id} that the following are equivalent for a Tychonoff space $ X $: sums of $ z $-ideals are $ z $-ideals in $ C(X) $;  the dense convexity relation $ \cre_z $ on $ C(X) $ has patching (Example \ref{ex.creX_has_patch}); and every $ \ell $-ideal $ I \subseteq C(X) $ contains a largest $ z	 $-ideal $ I^{\diamond}\subseteq I $. In particular, dense convexity relations with patching recover and generalize Tressl's diamond construction in \cite{tressl.z-radical} for ideals in rings of continuous functions; see Example \ref{ex.diamond} and Proposition \ref{prop.diamond}.   This becomes clearer from the next theorem, which collects strengthenings of the patching condition for dense convexity relations:

\renewcommand{\thecustomtheorem}{C}
\begin{customtheorem}\label{thm.C}
Let $ \cre $ be a dense convexity relation on an $ \ell $-group $ G $. The following are equivalent:
\begin{enumerate}[\normalfont(i)]
\item  $ \cre $ satisfies the \emph{patching condition}, that is,  for all $ a, b \in G^+ $ and all $c,d \in G$:
\[
	a + b \cre |c-d | \Ra \exists h \in G\emph{(} a \cre |h-c|  \text{ and }  b \cre |h-d| \emph{)}.
\]
\item  $ \langle - \rangle_{\cre}: \ell\emph{-Id}(G) \lra \ell\emph{-Id}(G) $ is a frame morphism.
\item $ \langle - \rangle_{\cre}: \ell\emph{-Id}(G) \lra \ell\emph{-Id}(G) $ is a morphism of bounded lattices.
\item $ \langle - \rangle_{\cre}: \emph{Prin-}\ell\emph{-Id}(G) \cup \{ G \} \lra \ell\emph{-Id}(G) $ is a morphism of bounded lattices.
\item Every $ \ell $-ideal contains a largest $ \cre $-ideal. 
	\item Every prime $ \ell $-ideal contains a largest  $ \cre $-ideal (which is necessarily prime).
	\item The poset inclusion $ \cre $\emph{-Id}$(G) \subseteq \ell\emph{-Id}(G)$ has a right adjoint.
	\item $ \cre $\emph{-Id}$(G)$ is a flat sublocale \emph{\cite[90]{johnstone.stone_spaces}} of $ \ell\emph{-Id}(G) $ .
	\item $ \mathfrak{p} +\mathfrak{q} \in \ell\emph{-Spec}(G, \cre)$ for all $ \mathfrak{p}, \mathfrak{q} \in \ell\emph{-Spec}(G)^{\emph{min}} $.
	\item $ \ell\emph{-Spec}(G,\cre) $ contains all branching points of $ \ell\emph{-Spec}(G) $.
\end{enumerate}
\end{customtheorem}

\begin{proof}
The equivalences (i) $ \Leftrightarrow $ (ii) $ \Leftrightarrow \ldots  \Leftrightarrow$ (vi) are immediate from  (vi) $ \Leftrightarrow  $ (ix) $ \Leftrightarrow \ldots  \Leftrightarrow$ (xiii) in Theorem \ref{thm.B} together with the fact that $ \cre $ is dense if and only if $ \{ 0 \}  $ is a $ \cre $-ideal (Lemma \ref{lem.prop_prec-id.dense}). The equivalence of (i) with (vii)/(viii)/(ix)/(x) is  Corollary \ref{cor.larg}/Remark \ref{rem.flat}/Corollary \ref{cor.patch_min_dense}/Corollary \ref{cor.patch_branch_dense}.
\end{proof}

Categorical properties of $ \ell $-groups with convexity relations (termed \textit{$ c\ell $-groups} for short, see Definition \ref{def.clgp}) are all contained in Section \ref{sec.cat}.  Theorem \ref{lem.conv-quotient-is-well-defined}  shows that there exists a natural definition of a factor $ c\ell $-group. We review and summarize the main properties of  \textit{topological functors} (Definition \ref{def.topfun}) and prove the forgetful functor $ U: c\ell\textbf{-Gp}\lra \ell\textbf{-Gp} $ sending a $ c\ell $-group to its underlying $ \ell $-group is topological (Theorem \ref{thm.clgrp-to-lgrp-funct-is-topological}). This allows us to prove completeness and cocompleteness of $  c\ell\textbf{-Gp} $ by explicitly computing arbitrary small limits and colimits in $  c\ell\textbf{-Gp} $, see Corollary \ref{cor.category-of-clgrps-is-complete-and-cocomplete}.

\section{\texorpdfstring{Preliminaries on $ \ell $-groups and spectral spaces}{Preliminaries on ℓ-groups and spectral spaces}}\label{sec.prelim}

This section  sets up the notation and terminology on $ \ell $-groups  and summarizes the main properties of spectral spaces  required for the topological constructions in Sections \ref{sec.spec} and \ref{sec.cat}.  We assume familiarity with the theory of lattice-ordered groups; standard references  are \cite{bkw.groupes, anderson.feil/lat_ord_pg, darnel.theory_of_l-groups}. Our main reference for spectral spaces is \cite{dickmann/schwartz/tressl.specbook}.

 \begin{center}
\textbf{Throughout this paper an \textit{$ \ell $-group} is a lattice-ordered Abelian group. Unless stated otherwise, $ G $ is always an arbitrary non-zero $ \ell $-group.}	
\end{center}   

The category of $ \ell $-groups and $ \ell $-group homomorphisms is denoted by $ \ell\textbf{-Gp} $. The category $ \ell\textbf{-Gp} $ is complete and cocomplete, as it is a variety in the sense of universal algebra. An  $ o $\textit{-group} is an $ \ell $-group for which the lattice order is a total order.   Write   \(G^+ := \{a \in G \ | \ 0 \leq a\} = \{|a| \ | \ a \in G\}\) for the positive cone of \(G\).

 We  use \(I,J,K, \ldots\) to denote \textit{\(\ell\)-ideals}, that is, convex $ \ell $-subgroups, and  write  \(\ell\textnormal{-Id}(G)\) for the set of all \(\ell\)-ideals of \(G\). The set \(\ell\textnormal{-Id}(G)\) is a frame under subset inclusion, with meet given by intersection and join given by $ \sum_{\lambda \in \Lambda}I_{\lambda} $ for $ \{ I_{\lambda} \}_{\lambda \in \Lambda} \subseteq \ell\text{-Id}(G)  $.

	For a non-empty subset \(S \subseteq G\),  write \(\langle S \rangle := \bigcap \{I \subseteq G \ |  I \text{ is an } \ell\text{-ideal with}\ S \subseteq I\}  \) for the \textit{$ \ell $-ideal generated by $ S $}; equivalently,  \[\langle S \rangle = \{a \in G \ | \exists s_1,\ldots,s_n \in S \text{ with }|a| \leq |s_1| + \ldots + |s_n|\}.\]

         An \(\ell\)-ideal is \textit{principal} if it is of the form $ \langle a \rangle := \langle \{ a \}  \rangle  $ for some $ a \in G $. We write \(\textnormal{Prin-}\ell\text{-Id}(G)\) for the set of principal \(\ell\)-ideals of $ G $. It follows from  $ \langle a \rangle  = \langle |a| \rangle  $,  \(\langle a \rangle \cap \langle b \rangle = \langle |a| \wedge |b| \rangle\) and \(\langle a \rangle + \langle b \rangle = \langle |a| + |b| \rangle = \langle |a| \vee |b| \rangle\) for all $ a, b \in G $  that \(\textnormal{Prin-}\ell\text{-Id}(G)\) is a sublattice of $ \ell\text{-Id}(G) $.

	 For  a non-empty \(S \subseteq G\), the \textit{polar of \(S\)} is the set \(S^{\perp} \coloneqq \{a \in G \ | \ |a| \wedge |s| = 0 \text{ for all } s \in S\}\). This is an \(\ell\)-ideal, and  any \(\ell\)-ideal of this form is a \textit{polar ideal}.  Write $ a^{\perp}= \{ a \} ^{\perp} $ for any $ a \in G $ and note that the smallest polar ideal containing \(a\) is  \(a^{\perp\perp} = (a^{\perp})^{\perp} = \{b \in G \ | \ \forall c \in G \ (|a| \wedge |c| = 0 \Ra |b| \wedge |c| = 0)\}\). As noted in the introduction to \cite[Chapter 3]{darnel.theory_of_l-groups}, many of the properties of polar ideals stem from what we call here the \textit{polar inequality}, namely 
	 \[
	 a \wedge (b + c) \leq  (a\wedge b) + (a\wedge c) \text{ for all } a, b, c \in G^+, 
	 \]  see \cite[Theorem 3.12]{darnel.theory_of_l-groups}.

A \textit{d-ideal} is an $ \ell $-ideal $ I  $ such that $ a^{\perp\perp} \subseteq I $ for all $ a \in I $. Convex $ \ell $-subgroups $ H \subseteq G $ satisfying $ h^{\perp\perp} \subseteq H $ for all  $ h \in H $ were previously known in the literature as $ z $-subgroups, see \cite[p. 82]{darnel.theory_of_l-groups} and \cite[Definition 3.3.8]{bkw.groupes}. We follow the now common convention of using the terminology  \enquote{$ d $-ideal} (stemming from the introduction in \cite{mart/zenk.when_alg_is_reg} of the notion of a $ d $-element in an algebraic frame), and reserve the use of \enquote{$ z $-ideal} to refer to the notion of a $ z $-ideal  in rings of continuous functions \cite[p. 27]{gillman/jerison.rings_cts_func}. 

We  use \(\frak{p},\frak{q}, \mathfrak{r}, \ldots\) to denote prime \(\ell\)-ideals of $ G $ and recall that if $ I \subseteq G $ is any $ \ell $-ideal containing a prime $ \ell $-ideal, then $ I $ is also prime \cite[Corollary 9.2]{darnel.theory_of_l-groups}. The improper $ \ell $-ideal $ G $ is also regarded in this note as a prime $ \ell $-ideal; in particular, if $ \mathfrak{p} $ and $ \mathfrak{q} $ are prime $ \ell $-ideals, then so is $ \mathfrak{p} + \mathfrak{q} $. We write \[\ell\textnormal{-Spec}(G) := \{\frak{p} \subseteq G \ | \ \frak{p} \text{ is a prime } \ell\text{-ideal}\}\]
and stress the fact that $ G \in \ell\text{-Spec}(G) $. The reason to consider $ G $ also as a prime $ \ell $-ideal is that this condition ensures that $ \ell\text{-Spec}(G) $ is always a spectral space when equipped with the \textit{hull-kernel} (also called \textit{Zariski} or \textit{Stone}) \textit{topology} and that the assignment $ G \mapsto \ell\text{-Spec}(G) $ is functorial. Before summarizing some of the main topological properties of $ \ell\text{-Spec}(G) $ in Theorem \ref{thm.l-spec} we recall some facts on spectral spaces  following the notation and terminology in \cite{dickmann/schwartz/tressl.specbook}, where all the material on spectral spaces of this section can be found.

Let $ X $ be a topological space.  A subset $ U \subseteq  X $ is \textit{quasi-compact} if every open cover of $ U $ admits a finite subcover, and $ X $ is \textit{compact} if it is quasi-compact and Hausdorff.  Write $ \overset{\circ}{\mathcal{K}}(X) $ for the set of quasi-compact open subsets of $ X $. If $ X $ is a $ T_0 $-space, the binary relation $ x \rightsquigarrow y 
 $ on $ X $ defined as $ y \in \overline{\{ x \} }$   is a partial order  called the \textit{specialization order}. If $ x \rightsquigarrow y $, say that  \textit{$ x $ specializes to $ y $} or that  \textit{$ y $ is a specialization of $ x $}. 

A topological space $ X $ is a \textit{spectral space} if $ X $ is a quasi-compact, sober, $ T_0 $-space such that $ \overset{\circ}{\mathcal{K}}(X) $ is a basis of open sets for $ X $ closed under finite intersections. A \textit{spectral root system}  is a spectral space $ X $ such that the specialization poset $ (X, \rightsquigarrow) $ is a \textit{root system}, that is, if for all $ x \in X $ the set $ \{ y \in X \mid x \rightsquigarrow y \}  $ is a chain in $ (X, \rightsquigarrow) $. Any non-empty spectral space $ X $ has minimal points with respect to the specialization order; the set of all such minimal points is denoted by $ X^{\text{min}} $.

Let  $ X $ be a spectral space. The \textit{inverse} (or \textit{co-Zariski}) \textit{topology} on $ X $ is the topology with a basis of opens given by $\overline{\mathcal{K}}(X):= \{  X\setminus U \mid  U \in \overset{\circ}{\mathcal{K}}(X) \},$ and the \textit{constructible} (or \textit{patch}) \textit{topology} on $ X $ is the topology with a basis of opens given by $ 
\{ U \cap V \mid U \in \overset{\circ}{\mathcal{K}}(X) \text{ and } V \in \overline{\mathcal{K}}(X) \}. $ The set $ X $ equipped with the inverse (resp. constructible) topology is denoted by $ X_{\text{inv}} $ (resp. $ X_{\text{con}} $). Both $ X_{\text{inv}} $ and $ X_{\text{con}} $ are spectral spaces. Moreover $ X_{\text{con}} $ is Hausdorff; equivalently, $ X_{\text{con}} $ is a Boolean space. In particular, $ \overset{\circ}{\mathcal{K}}(X_{\text{inv}}) = \overline{\mathcal{K}}(X) $ and 
\[
 \overset{\circ}{\mathcal{K}}(X_{\text{con}}) = \overline{\mathcal{K}}(X_{\text{con}}) = \left\{ \bigcup_{i =1}^n U_i \cap V_i \mid n \in \N	,  \ U_i \in \overset{\circ}{\mathcal{K}}, \  V_i \in \overline{\mathcal{K}}(X) \right\}.
\] 

A function $ f: X \lra Y $ between spectral spaces is a \textit{spectral map} if $ f^{-1}(U) \in \overset{\circ}{\mathcal{K}}(X) $ for all $ U \in \overset{\circ}{\mathcal{K}}(Y) $. The category of spectral spaces with spectral maps is denoted by \textbf{Spec}. A subset $ Z \subseteq X $ of a spectral space $ X $ is a \textit{spectral subspace} if the inclusion map is a spectral map. Spectral subspaces of $ X $ are exactly the \textit{proconstructible subsets} of $ X $, that is, those subsets of $ X $ which are closed with respect to the constructible topology on $ X $. In particular, if $ Z \subseteq X $ is any subset, then the closure of $ Z $ with respect to the constructible topology, denoted by $\overline{Z}^{\text{con}}  $, is the smallest spectral subspace of $ X $ containing $ Z $. 
 
\begin{theorem}\label{thm.l-spec}
The set $ \ell\emph{-Spec}(G) $ of all prime $ \ell $-ideals of $ G $ (including $ G $) equipped with the topology generated by the sets $ D(a) := \{ \mathfrak{p} \in \ell\emph{-Spec}(G) \mid a \notin \mathfrak{p} \}  $ $ (a \in G) $ is a spectral root system  called the \emph{$ \ell $-spectrum of $ G $}. Moreover:
\begin{enumerate}[\normalfont(i)]
\item $ \overset{\circ}{\mathcal{K}}(\ell\emph{-Spec}(G)) = \{ D(a) \mid a \in G \} \cup \{ \ell\emph{-Spec}(G) \}   $	and $ \overline{\mathcal{K}}(\ell\emph{-Spec}(G)) =\{ V(a) \mid a \in G \} \cup \{ \emptyset \}  $, where $ V(a) := \{ \mathfrak{p} \in \ell\emph{-Spec}(G) \mid a \in \mathfrak{p} \}  $. 
\item $ V(a) = V(|a|)$,  $ V(a) \cup V(b) = V(|a|\wedge |b|) $ and $  V(a) \cap V(b) = V(|a|\vee |b|) = V(|a|+|b|) $ for all $ a, b \in G $.
\item $ \mathfrak{p} \rightsquigarrow \mathfrak{q} $  if and only if $ \mathfrak{p} \subseteq \mathfrak{q} $.
\item The singleton $ \{ G \}  $ is closed in $ \ell\emph{-Spec}(G) $; in particular, it is proconstructible. Equivalently, the subset $ \ell\emph{-Spec}^*(G) := \{ \mathfrak{p} \in \ell\emph{-Spec}(G) \mid \mathfrak{p} \neq G\}  $ of proper prime $ \ell $-ideals of $ G $ is an open subspace of $ \ell\emph{-Spec}(G) $.
\item If $ f : G \lra H  $ is an $ \ell $-group morphism, then $ \ell\emph{-Spec}(f) := f^{-1} $ is a spectral map $ \ell\emph{-Spec}(f) : \ell\emph{-Spec}(H) \lra \ell\emph{-Spec}(G)$.  This yields a contravariant functor $ \ell\emph{-Spec} : \ell\textbf{\emph{-Gp}} \lra \textbf{\emph{Spec}} $.
\end{enumerate}
\end{theorem}

\begin{proof}
	All of this appears in \cite[Section 2]{schwartz.sheaves}. Note that $ G \in \ell\text{-Spec}(G) $ implies that there is no $ a \in G $ with $ V(a) = \emptyset $. In particular, some statements in \cite[Section 2]{schwartz.sheaves} require minor and harmless modifications to hold true. For example, \cite[Corollary 2.5]{schwartz.sheaves} should state that \textit{non-empty} quasi-compact opens in $ \ell\text{-Spec}(G)_{\text{inv}} $ are of the form $ V(a) $, so that $	\overset{\circ}{\mathcal{K}}(\ell\text{-Spec}(G)_{\text{inv}}) = \overline{\mathcal{K}}(\ell\text{-Spec}(G)) = \{ V(a) \mid a \in G \} \cup \{ \emptyset \} 
	.$ 	
\end{proof}

The open subspace $ \ell\text{-Spec}^*(G) \subsetneq \ell\text{-Spec}(G)$ is what is known  in the literature as a \textit{generalized spectral space} \cite{prime_spec_l-gp, wehrung.spectral}. Many other things can be said of $ \ell\text{-Spec}(G) $. For instance, $ \ell\text{-Spec}^*(G)  $ is quasi-compact (equivalently, proconstructible in $ \ell\text{-Spec}(G) $) if and only if $ G $ has a strong order unit, and the map $ V(a) \mapsto \langle a \rangle  $ is a poset anti-isomorphism $ \overline{\mathcal{K}}(\ell\text{-Spec}(G)) \setminus \{ \emptyset \}  \lra \text{Prin-}\ell\text{-Id}(G)  $ \cite[Theorem 2.4.9]{rjpp.thesis}.

\begin{theorem}[Nullstellensatz for $\ell$-ideals]\label{thm.nullsatz_l-id}
	For any non-empty $  S \subseteq G $, the  $ \ell $-ideal $ \langle S \rangle \subseteq G $ generated by $ S $ is
	\[
	\langle S \rangle = \bigcap V(S)
	,\] where $ V(S) := \{ \mathfrak{p} \in \ell\emph{-Spec}(G) \mid S \subseteq \mathfrak{p} \} $.	
\end{theorem}

\begin{proof}
	This is an almost immediate consequence of the fact that (Abelian) $ \ell $-groups are representable, and it was observed in \cite[p. 502]{schwartz.sheaves}. See \cite[Proposition 2.4.6]{rjpp.thesis} for a detailed proof.
\end{proof}

The Nullstellensatz  for $ \ell $-ideals is also a consequence of the Nullstellensatz for $ \cre $-ideals (Theorem \ref{thm.nulls}) applied to the standard convexity relation $  \cre^{\text{st}}$ (Definition \ref{def.st_conv_rel} and Lemma \ref{lem.prop_prec-id.l-id_st}). Such Nullstellens\"atze yield suitable polarities (that is, antitone Galois connections), see Lemma \ref{lem.gal_conn}.

\begin{corollary}\label{cor.dense_inter_zero}
A non-empty subset $ X \subseteq \ell\emph{-Spec}(G) $	is dense for the spectral topology on $ \ell\emph{-Spec}(G) $ if and only if $ \bigcap X = \{ 0 \}  $.
\end{corollary}

\begin{proof}
Suppose first that $ X $ is dense and let $ a \in  \bigcap X $, so that $ X \subseteq V(a)  $. Then $ V(a) = \ell\text{-Spec}(G) = V(0) $, so $ \langle a \rangle  = \{ 0 \}  $ by the Nullstellensatz for $ \ell $-ideals and $ a =0 $ follows. Conversely, suppose that $ \bigcap X  = \{ 0 \} $. Pick   \(a \in G\) with \(X \subseteq V(a)\). Then  $ \langle a \rangle = \bigcap V(a)\subseteq \bigcap X = \{ 0 \} $ by the Nullstellensatz for $ \ell $-ideals, so $ a=0 $. In particular,  the only non-empty basic closed set containing \(X\) is \(V(0)= \ell\text{-Spec}(G)\), hence \(\overline{X} = \ell\text{-Spec}(G)\). 
\end{proof}

Corollary \ref{cor.dense_inter_zero} implies that dense subsets of $ \ell\text{-Spec}(G) $ yield functional representations of $ G $ as an $ \ell $-group of functions on $ X $. Indeed, if $ X \subseteq \ell\text{-Spec}(G) $ is dense, then the canonical $ \ell$-group morphism $ G \lra \prod_{\mathfrak{p}\in X}G/\mathfrak{p} $ is injective by Corollary \ref{cor.dense_inter_zero}. Hence embedding all $ o $-groups $ G/\mathfrak{p} $ into a divisible $ o $-group $ N $ yields an $ \ell $-group embedding $ G \linto N^X $; see \cite[Corollary 2.4.7]{rjpp.thesis} for more details on this construction. Conversely, if $ G \subseteq N^X $ is already an $ \ell $-group of functions, then there is a canonical dense proconstructible $ Y \subseteq \ell\text{-Spec}(G) $ such that $ G $ can be regarded as an $ \ell $-group of functions on $ Y $, see Example \ref{ex.abstract}. Some of these functional representations of $ G $ on dense proconstructible subsets of $ \ell\text{-Spec}(G) $ can actually be regarded as sheaf representations, see Remark \ref{rem.global_sec} and Theorem \ref{thm.patching-via-sheafs}.

\section{Convexity relations: first examples and properties}\label{sec.conv}

\begin{definition}\label{def.conv_rel} 
 A \textit{convexity relation on $ G $} is a binary relation $ \cre \ \subseteq G^+ \times G^+ $ satisfying the following conditions for all $ a, b, c \in G^+ $:
	 \begin{enumerate}[\normalfont(C1)]
		 \item  $ a \cre a $.
		 \item   ($ a \cre b $ and $b \cre c$) $ \Ra a \cre c $.
		 \item $ a \cre b \Ra a + c \cre b + c $.
		 \item $ a \cre b \Ra   a \wedge c \cre b \wedge c$.
		 \item $ a \cre 2a $.
		 \item $ a \cre 0 $.
       	\end{enumerate}
A convexity relation $ \cre $   on $G $ is a \textit{dense convexity relation} if it satisfies in addition the following condition for all $ a \in G^+ $:
\begin{enumerate}
		 \item[(D)] $ 0 \cre a  \Ra a=0$.
       	\end{enumerate}
\end{definition}

Suppose that $ G $ is an $ o $-group. In  \cite[Section 6]{prestel/schwartz.mod_th_rcr}, Prestel and Schwartz define a \textit{convexity relation on  $ G $} to be a binary relation $ \cre\ \subseteq G^+ \times G^+ $ satisfying the following conditions for all  $ a, b,c \in G^+ $:

\begin{enumerate}[(PS1)]
		 \item  $ a \cre a $.
		 \item   ($ a \cre b $ and $b \cre c$) $ \Ra a \cre c $.
		 \item $ a \cre b \Ra a + c \cre b + c $.
		 \item $ a \cre 2a $.
		 \item $ a \cre 0 $.
		 \item $ 0 \cre a  \Ra a=0$.
\end{enumerate}

\begin{lemma}\label{lem.prestel_sch}
	If  $ G $ is an $ o $-group, then dense convexity relations on $ G $ in the sense of \emph{Definition \ref{def.conv_rel}} are exactly convexity relations on $ G $ in the sense of Prestel and Schwartz.
\end{lemma}

\begin{proof}
Clearly a dense convexity relation on $ G $  in the sense of Definition \ref{def.conv_rel}  satisfies (PS1) - (PS6). Conversely, let $ \cre$ be a convexity relation on $ G $ in the sense of Prestel and Schwartz and note  that  $ a \leq b $  implies $ b \cre a $ for all  $ a, b \in G^+ $, see \cite[Section 6]{prestel/schwartz.mod_th_rcr}. It suffices to check that $ \cre $ satisfies (C4). Let $ a, b, c \in G^{+}$, suppose that $ a  \cre b$ and consider the following cases:
\begin{enumerate}[$ \bullet $]
\item 	  $ b \leq a$. Then  $ b \wedge c \leq a \wedge c $, therefore $ a \wedge c \cre b\wedge c $.
\item $ c \leq a < b  $. Then  $  a \wedge c  = b \wedge c= c $, therefore $ a \wedge c \cre b\wedge  c $ by (PS1).
\item $ a < c \leq  b  $. Then  $a \wedge c  = a$, and $  b \wedge c  = c$. Since  $ c \leq b $, it follows that $ a \cre b \cre c $, therefore $ a \cre c $ by (PS2) and thus $ a \wedge c \cre b\wedge c $.
\item $ a <  b < c $. Then   $a\wedge c = a$ and $ b \wedge  c = b$, therefore $ a \wedge c \cre b \wedge c $ follows from  $ a \cre b $. \qedhere
\end{enumerate}
\end{proof}

We introduce two dense convexity relations which can be defined in any $ \ell $-group, the standard convexity relation $ \cre^{\text{st}} $ and the polar relation $ \cre^{\perp} $.  Proposition \ref{prop.semi} below shows that $ \ell $-groups for which these two convexity relations coincide are exactly the semi-boolean $ \ell $-groups.

\begin{definition}\label{def.st_conv_rel}
	The  \textit{standard convexity relation $\cre^{\emph{st}} \ \subseteq G^+ \times G^+ $}   is given by 
	\begin{align*}
		a \cre^{\text{st}} b &\overset{\text{def}}{\iff} \exists n \in \N (b \leq n a) \\
	&\hspace{0.1cm}(\hspace{-0.1cm}\iff  b \in \langle a \rangle  \iff \langle b \rangle \subseteq \langle a \rangle)
	\end{align*}
for all $ a, b \in G^+ $. 
\end{definition}

It is straightforward to check that $ \cre^{\text{st}} $ is a dense convexity relation on  $ G $, noting that  (C3) and  (C4) follow from $ n(a+c)= na + nc $ and $ n(a \wedge c) = na \wedge nc $ for all $ a, c \in G^+$ and all $ n \in \N $, respectively. 

\begin{definition}\label{def.pol_rel}
	The  \textit{polar relation} $\cre^{\perp} \ \subseteq G^+ \times G^+ $ is given by   
		\begin{align*}
			a \cre^{\perp} b &\overset{\text{def}}{\iff} \forall g \in G^+ (a \wedge g = 0 \Ra b\wedge g = 0)  \\
		 &\hspace{0.1cm}(\hspace{-0.1cm}\iff a^{\perp}\subseteq b^{\perp} \iff b \in a^{\perp\perp}  \iff b^{\perp\perp} \subseteq a^{\perp\perp})
		\end{align*}	
for all $ a, b \in G^+ $.
\end{definition}

\begin{lemma}
The polar relation $ \cre^{\perp} $ is a dense convexity relation.	
\end{lemma}

\begin{proof}
	Clearly $ \cre^{\perp} $ satisfies (C1) and (C2). Let $ a, b \in G^+ $.

(C3). Suppose that  $  a \cre^{\perp} b$ and let $ c , g \in G^+ $ be such that $ (a+c)\wedge g = 0 $. Since $ 0 \leq a, c \leq a+c$, it follows that $ a \wedge g = c \wedge g = 0  $, and thus $ b \wedge g = 0 $ by $  a \cre^{\perp} b$. Therefore  $ (b+c)\wedge g \leq (b \wedge g) + (c\wedge g) =0$ by the polar inequality,  hence $  (b+c)\wedge g = 0 $ and thus $ a+c \cre^{\perp}b+c $. 

(C4). Suppose that $ a \cre^{\perp} b $  and let  $ c , g \in G^+ $ be such that $ (a\wedge c)\wedge g = 0 $. Then $ a \wedge (c \wedge g) = 0 $, therefore $ b \wedge (c\wedge g) =0 $ by $ a \cre^{\perp} b $, i.e. $ (b\wedge c)\wedge g =0$, and thus $ a\wedge c \cre^{\perp}b\wedge c $. 

(C5). Let $ g \in G^+ $ be such that $ a \wedge g = 0 $. Then  $ 2a \wedge g \leq  2a\wedge 2g = 2 (a\wedge g) = 0$, therefore $ 2a \wedge g = 0 $.

(C6). Obvious since $ 0 \wedge g = 0 $ for all  $ g \in G^+ $.

(D). Suppose that $ 0 \cre^{\perp} a $, so that $ 0 \wedge g = 0 $ implies $ a \wedge g = 0 $ for all $ g \in G^+ $. In particular,  $ 0 \wedge a = 0 $, therefore $ a = a \wedge a = 0 $. 
\end{proof}

\begin{example}\label{ex.cre_l-gp_fun}
Let $ G $ be an $ \ell $-subgroup of functions $ X \lra N $ from a non-empty set $ X $ to an $ o $-group $ N $. If $ f: X \lra N $ is a function, write $ \{ f=0 \} := \{ x \in X \mid f(x) =0 \}  $ for its zero set. For any subset $ S \subseteq X $, define \[
f \cre_S g \overset{\text{def}}{\iff} \{ f=0 \} \cap S \subseteq \{ g=0 \}  \cap S
\] for all $ f, g \in G^+ $. Then $ \cre_S $ is a convexity relation on  $ G $. That $ \cre_S $ satisfies (C1), (C2) and (C6) is clear, and  $ \cre_S $ satisfies (C3) - (C5) by an easy pointwise computation. For example, for  (C3) pick $ f, g,h \in G^+ $ with $ f\cre_S g $. If $ x \in \{ f+h = 0 \} \cap S  $, then $ f(x)=h(x)=0 $, hence $ g(x)=0 $ by $ f\cre_S g $ and thus  $ x \in \{ g+h = 0 \} \cap S  $, therefore $ f+h\cre_S g+h $.	It is clear that $ \cre_{S} $ is a dense convexity relation if $ S = X $.  See Definition \ref{def.conv_rel_from_subset} and Example \ref{ex.abstract} for an abstraction this construction.
\end{example}

\begin{example}\label{ex.cre_l-gp_fun_cont}
Let $ X $ be a perfectly normal topological space.  Given any subset $ S \subseteq X $, the convexity relation $ \cre_S $ on $ C(X) := C(X, \R)$ defined in Example \ref{ex.cre_l-gp_fun} is a dense convexity relation if and only if $ S $ is dense in $ X $. If  $ S $  is dense in $ X $ and $ f \in C(X)^+ $ satisfies $ 0 \cre_S f $, then $ S \subseteq \{ f=0 \}  $, hence $ f = 0 $ since continuous functions to Hausdorff spaces are determined by their values on dense subsets. Conversely, suppose that $ \cre_S $ is a dense convexity relation and assume for contradiction that there exists $  U \subseteq X $ open and non-empty with $ S \cap U = \emptyset $. By  Vedenissoff's theorem \cite[Theorem 1.5.19]{engelking.gen_top} there exists $ f \in C(X)^+ $ with $ X \setminus U = \{ f=0 \}  $. Then $ S \subseteq \{ f=0 \}  $, hence $ 0 \cre_S f $ and thus $ f=0 $. But then $  X \setminus U = \{ f=0 \}  = X $ contradicts that $ U $ is non-empty.
\end{example}

\begin{definition}\label{def.z-conv_rel}
	Let $ G $ be an $ \ell $-subgroup of functions $ X \lra N $ from a non-empty set $ X $ to an $ o $-group $ N $. Define $ \cre_z \ \subseteq G^{+} \times G^{+} $ to be the relation given by \[
 f \cre_z g \overset{\text{def}}{\iff}  \{ f=0 \} \subseteq \{ g=0 \}. 
	\] 	This is a dense convexity relation on $ G $ by Example \ref{ex.cre_l-gp_fun}.
\end{definition}

The dense convexity relation $ \cre_z $ is related to $ z $-ideals in rings of continuous functions (Examples \ref{ex.z-id}, \ref{ex.z-rad} and \ref{ex.creX_has_patch}) and it serves as the main motivating example to introduce the patching condition on a convexity relation, see Remark \ref{rem.closed_under_patch_z-cre}.

\begin{definition}\label{def.cre_patch}
	A convexity relation $ \cre $ on  $ G $ \textit{satisfies the patching condition}, or it \textit{has patching} for short, if for all $ a, b \in G^+ $ and all $c,d \in G$:
\[
  a + b \cre |c-d | \Ra \exists h \in G( a \cre |h -c|  \text{ and }  b \cre |h-d| )
.\] 
\end{definition}

\begin{remark}\label{rem.closed_under_patch_z-cre}
	Let $ G  $ be an $ \ell $-subgroup of functions $ X \lra N$ from a non-empty set $ X $ to an $ o $-group $ N $. In \cite[p. 5]{shenweis}, Shen 	and Weispfenning say that $ G $ is \textit{closed under patching} if the following holds for all $ a, b \in G^+ $ and all $c,d \in G$: if  \[
	\{ a=0 \} \cap \{ b=0 \} \subseteq \{ c= d \}
	\] then there exists  $ h \in G $ with 	
\[
\{ a=0 \} \subseteq \{ h =c\}  \text{ and }  \{ b=0 \} \subseteq \{ h = d\} .\] 
The property of $ G $ being closed under patching  also appears in a different but equivalent form in \cite[p. 72]{weis.mod_th} under the name of \textit{patchwork property}. Let now $ a, b \in G^+ $ and $ c, d\in G $. It  follows from \[
\{ a=0 \} \cap \{ b=0 \} = \{ a +b =0 \}  \ \text{ and }\ \{ c=d \} =\{ |c-d| = 0\} 
\] that $ G $ is closed under patching if and only if $ \cre_z $ satisfies the patching condition. \end{remark}

The remark above provides many examples of $ \ell $-groups of functions $ G $ for which $ \cre_z $ has patching whenever $ G $ satisfies a Tietze extension property:

\begin{example}
Let $ G  $ be an $ \ell $-subgroup of functions $ X \lra N$ from a non-empty set $ X $ to an $ o $-group $ N $.
	\begin{enumerate}[\normalfont(i)]
		\item  This appears in \cite[Lemma 1.1.2]{shenweis}. Suppose that $ X  $ is a normal space, $ N := \R $ and $ G:= C(X) $. Let  $a, b \in G^+ $ and $ c, d \in G$ be such that $ \{ a=0 \} \cap \{ b=0 \} \subseteq \{ c= d \} $. Then the function $ h_0 : Z \lra \R $ given by $ h_0(x):= c(x) $ if $ x \in \{ a=0 \}  $ and $ h_0(x):= d(x) $ if $ x \in \{ b=0 \}  $  is a well-defined continuous function on  $ Z:= \{ a=0 \}  \cup \{ b=0 \}  $, hence by Tietze extension there exists $ h \in G $ with $ h_{\upharpoonright Z} = h_0 $. Any such $ h $ satisfies $ \{ a=0 \} \subseteq \{ h =c\}  $ and $ \{ b=0 \} \subseteq \{ h=d \}  $, hence $ \cre_z $ has patching by Remark \ref{rem.closed_under_patch_z-cre}. See also Example \ref{ex.creX_has_patch}. 
	\item Let $ N $ be a real closed field,  $ X \subseteq N^m $ be a semi-algebraic subset and $ G $ be the $ \ell $-group of all continuous semi-algebraic functions $ X \lra N $. The same argument as in  (i) together with the semi-algebraic Tietze extension theorem \cite[Proposition 2.6.9]{bcr.rag} implies that $ \cre_z $ has patching.
	\item Generalizing the previous two items, if $ G $ is a \textit{constructible $ \ell $-group} in the sense of Tressl \cite[Definition 2.1 and Examples 2.2]{tressl2016interpretingformulasdivisiblelattice}, then $ \cre_z $ has patching due to its Tietze extension property \cite[Definition 2.1 (C3)]{tressl2016interpretingformulasdivisiblelattice}.
	\end{enumerate}
\end{example}

The standard convexity relation $ \cre^{\text{st}} $ always has patching, but this is not the case for the polar relation $ \cre^{\perp} $. This is addressed in Theorem \ref{thm.patching_sum} and in Examples  \ref{ex.z-proj} and \ref{ex.not_z-proj}. A general method for constructing convexity relations without patching is described in Example \ref{ex.constr_not_patch}. 

  \begin{lemma}\label{lem.prop_conv_rel}
Let $ \cre $ be a convexity relation on $ G $. 
\begin{enumerate}[\normalfont(I), ref=\ref{lem.prop_conv_rel} (\Roman*)]
\item\label{lem.prop_conv_rel.I} 	The following hold for all $ a, b, c, d \in G^+ $:
	\begin{enumerate}[\normalfont(i), ref=\ref{lem.prop_conv_rel.I} (\roman*)]
	\item\label{lem.prop_conv_rel.I.leq} 	 $ a \leq b  \Ra b \cre a $.
	\item\label{lem.prop_conv_rel.I.sum}\emph{(}$ a \cre c $ and $  b\cre d $\emph{)} $ \Ra a+b \cre c+d $.
	\item\label{lem.prop_conv_rel.I.meet}\emph{(}$ a \cre c $ and $  b\cre d $\emph{)} $ \Ra a\wedge b \cre c\wedge d $.
	\item\label{lem.prop_conv_rel.I.join} \emph{(}$ a \cre c $ and $  b\cre d $\emph{)} $ \Ra a\vee b \cre c\vee d $.
	\item\label{lem.prop_conv_rel.I.join_sum} $ a \vee b \cre c \Leftrightarrow a + b \cre c$.	
	\item\label{lem.prop_conv_rel.I.a_prec_na} $ a \cre na $ for all  $ n \in \N $.
	\item\label{lem.prop_conv_rel.I.st_con_rel_is_initial} $ a\cre^{\emph{st}} b \Ra a\cre b$.
\end{enumerate}
\item\label{lem.prop_conv_rel.II} The following are equivalent:
	\begin{enumerate}[\normalfont(i)]
	\item 	$ \cre $ is a dense convexity relation.
	\item $ a\cre b \Ra a \cre^{\perp} b $ for all $ a, b \in G^+ $.
	\end{enumerate}
\end{enumerate}
 \end{lemma}

 \begin{proof}
	 (I). Let $ a, b, c, d \in G^+ $.

	 (I) (i).  Consider the chain of implications \[
a \leq b \implies 0 \leq b-a \implies  b-a \in G^+  \overset{\text{(C6)}}{\implies} b-a \cre 0 \overset{\text{(C3)}}{\implies} b\cre a
.\]	

	 (I) (ii).  Suppose that $ a \cre c $ and $ b \cre d $.  Then  $ a+b \cre c + b $ and  $ b+c \cre d+c  $ by  (C3), therefore $ a+b \cre c+d $ by  (C2).

	 (I) (iii). Analogous to (I) (ii) appealing to (C4) instead of (C3).

	(I) (iv). By the same argument as in (I) (ii), it suffices to show that $ a \vee c \cre  b \vee c$ whenever $ a \cre b $. Since $ a, c \leq a \vee c $,  (I) (i) implies $ a\vee c \cre a, c $, and if  $ a \cre b $, then  $ a \vee c \cre b, c $ by  (C2). Then $ 2(a\vee c) \cre b+c $ by (I) (ii), therefore $ a \vee c \cre b+c $ by  (C5) and (C2). Finally, since $ b \vee c \leq b + c  $, again (I) (i)  implies $ b+c \cre b\vee c $, therefore  $ a \vee c \cre b \vee c $ by  (C2).

	(I) (v). Suppose that $ a \vee b \cre c $. Since  $ a \vee b \leq a+ b  $,  (I) (i) implies $ a + b \cre a\vee b  $, therefore  $ a+ b \cre c $ by assumption and (C2). Conversely, suppose that $ a+b \cre c $. Since \[
	a+b = (a \vee b )+ (a\wedge b) \leq (a \vee b ) + (a\vee b) = 2(a\vee b)
	,\] it follows $ 2(a\vee b) \cre a+b $ by (I) (i), therefore $ 2(a\vee b) \cre c $ by (C2) and thus $ a\vee b \cre c$ by (C5) and (C2).

	(I) (vi). By induction on $ n $. The base case is  (C1), and if $ a \cre na $ holds for some  $ n\in \N $, then  $ a \cre 2a = a+a \cre na+a = (n+1)a$ by  (C5) and (C3), hence $ a \cre (n+1)a $ by (C2).

	(I) (vii). Suppose that $ a \cre^{\text{st}}b  $, so that there exists $ n \in \N $ with $ b \leq na $. Then $ na \cre b $ by  (I) (i), therefore $ a \cre b  $ by (I) (vi) and  (C2). 

(II). \underline{(i) $ \Ra $ (ii)}. Let $ a, b , g \in G^+ $ be such that $ a\cre b $ and $ a \wedge g = 0 $. Then $ 0 =  a\wedge g \cre b\wedge g $ by (C4), therefore $ b\wedge g =0 $ by  (D), hence $ a\cre^{\perp}b $.

\underline{(ii) $ \Ra $ (i)}. Let $ a \in G^+ $ be such that $ 0 \cre a $. Then $ 0 \cre^{\perp} a $ by assumption, therefore $ a =0 $ since  $ \cre^{\perp} $ satisfies  (D). 
 \end{proof}

 \begin{remark}\label{rem.order_conv_rels}
 	Items (I) (vii) and (II) in Lemma \ref{lem.prop_conv_rel} imply that $ \cre^{\text{st}} $ is the smallest convexity relation and that $ \cre^{\perp} $ is the largest dense convexity relation, when ordering convexity relations on $ G $ under subset inclusion. Hence $ \cre^{\text{st}} \ \subseteq \ \cre \ \subseteq  \ \cre^{\perp} $ for every dense convexity relation $ \cre $.
 \end{remark}

 In \cite{bigard.semi}, Bigard introduces the notion of a semi-boolean $ \ell $-group and provides three equivalent characterizations for this class of $ \ell $-groups. One of these characterizations is that $ G $ is a \textit{semi-boolean $ \ell $-group} if $ \langle a \rangle  = a^{\perp\perp} $ for all $ a \in G $. Scowcroft noted in \cite[p. 277]{scowcroft.alg} that an $ \ell $-group is semi-boolean if and only if it satisfies what Weispfenning calls in \cite[p. 69]{weis.mod_th} the \enquote{disjunction property}. This disjunction property, hence the property of being semi-boolean, is the unique condition in Weispfenning's axiomatization of existentially closed $ \ell $-groups which is not expressible by a first-order sentence in the language of $ \ell $-groups, see \cite[Theorem 3.6.3 (2)]{weis.mod_th} and \cite[p. 70]{weis.mod_th}. This is one of the reasons which prompted the authors in \cite{semi} to provide a more thorough investigation of semi-boolean $ \ell $-groups; see in particular \cite[Theorem 4.1]{semi} for 12 equivalent characterizations  of semi-boolean $ \ell $-groups. The final result of this section provides a characterization of this class of $ \ell $-groups in terms of convexity relations, and can be read model-theoretically as follows: an $ \ell $-group is semi-boolean if  and only if it admits a unique expansion to the theory of $ \ell $-groups with dense convexity relations.

 \begin{proposition}\label{prop.semi}
	The following are equivalent:
	\begin{enumerate}[\normalfont(i)]
	\item $ G $ is a semi-boolean $ \ell $-group, that is, $ \langle a \rangle  = a^{\perp\perp} $ for all $ a \in G $.
	\item $ \cre^{\perp} \ =\  \cre^{\emph{st}} $.
	\item There exists exactly one dense convexity relation on $ G $.
	\end{enumerate}
\end{proposition}

\begin{proof}
\underline{(i) $ \Ra $ (ii)}. Let $ a, b \in G^+ $ be such that $ a\cre^{\perp} b $. By Remark \ref{rem.order_conv_rels} it suffices to show that $ a\cre^{\text{st}}b $. Indeed, $ a \cre^{\perp} b $ is equivalent to $ b \in a^{\perp\perp} = \langle a \rangle $, hence $ a \cre^{\text{st}} b $ by definition of $ \cre^{\text{st}} $.

\underline{(ii) $ \Ra $ (i)}. It suffices to show that $ a^{\perp\perp} \subseteq \langle a \rangle  $ for $ a \in G^+ $. Fix  $ a \in G^+ $ and let $ b \in a^{\perp\perp}   $. Then $ a\cre^{\perp} |b| $, hence $ a \cre^{\text{st}}|b| $ and thus $ b \in \langle a \rangle  $, as required.

\underline{(ii) $ \Leftrightarrow  $ (iii)}. Clear by Remark \ref{rem.order_conv_rels}.      
\end{proof}

Proposition \ref{prop.semi} also follows from the topological characterization of semi-boolean $ \ell $-groups in \cite[Theorem 4.1 (6)]{semi} together with  Example \ref{ex.polar-cre-spectrum} and Theorem \ref{cor.bij-of-conv-rels-and-procons}.

\section{\texorpdfstring{$ \cre $-ideals}{≼-ideals}}\label{sec.id}

\begin{center}
	\textbf{Throughout this section $ \cre $ is a (not necessarily dense) convexity relation on an $ \ell $-group $ G $.}
\end{center}

The notion of a  $ \cre $-ideal introduced here is motivated  by  the results of Prestel and Schmid on the $ \leqq $-closure of an ideal \cite[p. 182]{prestel/schmid.ex_closed_dom_rad_rel}, where $ \leqq $ is a radical relation on a ring, as well as by the notion of  a $ z $-ideal in a ring of continuous functions (Example \ref{ex.z-id}).  We point out that $ \cre $-ideals were not considered by Prestel and Schwartz in their study of convexity relations on $ o $-groups in \cite[Sections 6 and 7]{prestel/schwartz.mod_th_rcr}.   The algebraic content of the patching condition via $ \cre $-ideals can be found from page \pageref{thm.patching_sum} to the end of this section.

\begin{definition}\label{def.cre-id}
A \textit{$ \cre $-ideal of $ G $}  is an $ \ell $-subgroup $I\subseteq  G $ such that for all $ g, h \in G $: \[
	(|g| \cre  |h| \text{ and } g \in I)  \Ra  h \in I
.\] Write $ \cre$-Id$ (G) $ for the set of all $ \cre $-ideals of $ G $. 
\end{definition}

\begin{lemma}\label{lem.prop_prec-id}
\begin{enumerate}[\normalfont(i), ref=\ref{lem.prop_prec-id} (\roman*)]
		\item\label{lem.prop_prec-id.l-id} Every $ \cre $-ideal is an $ \ell $-ideal.
	\item\label{lem.prop_prec-id.l-id_st} The $ \cre^{\emph{st}} $-ideals of $ G $ are exactly the $ \ell $-ideals of $ G $.
	\item\label{lem.prop_prec-id.polar_imples_prec_perp} The $ \cre^{\perp} $-ideals of $ G $ are exactly the $ d $-ideals of $ G $. 
\end{enumerate}
\end{lemma}

\begin{proof}
		(i). Let $ I $ be a $\cre$-ideal and let $ g \in G $ and $ h \in I $ be such that $ 0 \leq g \leq h  $. Then $ h \cre g \cre 0 $ by Lemma \ref{lem.prop_conv_rel.I.leq}, hence $ g \in I $.

	(ii).  By   (i) it suffices to show that if $ g, h \in G $ and $ I $ is an $ \ell $-ideal, then $ |g| \cre^{\text{st}} |h| $ and  $ g \in I $ imply  $ h\in I $.  By definition, $  |g| \cre^{\text{st}} |h|  $ if and only if  $ |h| \leq n|g|  $ for some $ n \in \N $, and since $ g \in I $ implies  $ n|g|\in I $ and $ I  $ is convex, $ h \in I $ follows.

	(iii).     Suppose first $ I\subseteq G $ is a $ d $-ideal. Let \(a,b \in G^+\) with \(a \cre^{\perp} b\) and \(a \in I\). Then \(b \in a^{\perp\perp} \subseteq I\), and so \(I\) is a \(\cre^{\perp}\)-ideal.  Suppose now that $ I\subseteq G $ is a $ \cre^{\perp} $-ideal. Let \(a \in I\). Since \(a^{\perp\perp} = |a|^{\perp\perp}\), assume without loss of generality that $ a \geq 0 $. Let \(b \in a^{\perp\perp}\). Then   \(a \cre^{\perp} |b|\), and so \(|b| \in I\). As \(I\) is an \(\ell\)-ideal by (i), \(b \in I\) follows.
\end{proof}

Lemma \ref{lem.prop_prec-id.polar_imples_prec_perp}  implies that   minimal prime $ \ell $-ideals and  polar ideals are $ \cre^{\perp}$-ideals. Other natural  examples  of $ \cre $-ideals are the $ z $-ideals in rings of continuous functions:

\begin{example}\label{ex.z-id}
	Let $ X  $ be a Tychonoff space, that is, a completely regular Hausdorff space. Recall that a ring-theoretic ideal $ I \subseteq C(X) $ is a \textit{$ z $-ideal} \cite[27]{gillman/jerison.rings_cts_func} if $ \{ f=0 \}= \{ g=0 \}    $ and $ f \in I $ imply  $ g \in I $ for all $ f, g \in C(X)$. Using the fact that $ \{ fg=0 \} = \{ f=0 \} \cup \{ g=0 \}  $, the $ z $-ideal condition is equivalent to \[
		(\{ |f|=0 \} \subseteq \{ |g|=0 \} \text{ and } f \in I) \Ra g \in I.
	\]  We now show that $ z $-ideals of the ring $ C(X) $ are exactly the $ \cre_z $-ideals of the $ \ell $-group $ C(X) $,  where $ \cre_z $ is the dense convexity relation on $ C(X) $ from Definition \ref{def.z-conv_rel}. This is a consequence of the following observations:
	\begin{enumerate}[\normalfont(i)]
		\item 	Clearly every $ z $-ideal  is a radical ideal, and every radical ideal in $ C(X) $ is an $ \ell $-subgroup due to the identities $ f^2=|f|^2 $ and $ f\vee g= 2^{-1}(f+g+|f-g|) $. It follows that a radical ideal of the ring $ C(X) $ is a $ z $-ideal if and only if it is a $ \cre_z $-ideal of the $ \ell $-group $ C(X) $.
\item Every $ \cre_z $-ideal is a radical ideal of the ring $ C(X) $. Indeed, let $ I\subseteq C(X) $ be a $ \cre_z $-ideal. If $ g \in I $ and $ f\in C(X) $, then $ \{ |g| = 0 \} \subseteq \{ |fg| =0 \}  $ implies $ fg \in I $, so $ I $ is an ideal of the ring $ C(X) $, and if $ f^n \in I $, then $ \{ |f^n|=0 \} \subseteq \{ |f|=0 \}  $ implies $ f \in I $, so $ I $ is radical.
	\end{enumerate}
One can also arrive at this conclusion later on via a topological argument,  using Example \ref{ex.abstract} together with the Nullstellensatz for $ \cre $-ideals (Theorem \ref{thm.nulls}).
\end{example}

Therefore some naturally occurring classes of $ \ell $-ideals are exactly $ \cre $-ideals for a suitable choice of $ \cre $. A very prominent class of $ \ell $-ideals which can  be defined in any $ \ell $-group is that of Archimedean kernels. In Example \ref{ex.arch_ker} below we will see that in general one cannot capture Archimedean kernels with convexity relations.

\begin{lemma}\label{lem.prop_prec-id.dense}
The following are equivalent:
		\begin{enumerate}[\normalfont(i)]
		\item $ \cre $ is a dense convexity relation.
		\item Every $ d$-ideal is a $ \cre $-ideal. 
		\item Every $ \mathfrak{p} \in \ell\emph{-Spec}(G)^{\emph{min}} $ is a $ \cre $-ideal.
		\item Every polar ideal is a  $ \cre $-ideal.	
		\item $ \{ 0 \}  $ is a $ \cre $-ideal.
		\end{enumerate}
\end{lemma}

\begin{proof}
	\underline{(i) $ \Ra $ (ii)}. Let $ I $ be a $ d $-ideal, so that $ I $ is a $ \cre^{\perp} $-ideal by Lemma \ref{lem.prop_prec-id.polar_imples_prec_perp}. Let $ g \in I $ and $ h \in G $ be such that   $ |g| \cre |h| $. Then $ |g| \cre^{\perp} |h| $ by the implication (i) $ \Ra $ (ii) in Lemma \ref{lem.prop_conv_rel.II}, so $ h \in I $  by assumption on $ I $.

\underline{(ii) $ \Ra $  (iii)}. Let $ \mathfrak{p} \in \ell\text{-Spec}(G)^{\text{min}} $, and suppose that $ h \in \mathfrak{p} $ and $ a \in G $ are such that $ |h| \cre |a| $. By the implication (a) $ \Ra $  (c) in  \cite[Theorem 1.2.11]{anderson.feil/lat_ord_pg}, $\mathfrak{p} = \bigcup\{g^{\perp} \mid g \in G \setminus \mathfrak{p}\} $, therefore, there exists $ g \in G\setminus \mathfrak{p} $ with $ h \in g^{\perp} $. Now $ g^{\perp} $  is a $ \cre $-ideal by (ii), therefore  $ |h| \cre |a| $ implies $ a \in g^{\perp} \subseteq \mathfrak{p} $. 

\underline{(iii) $ \Ra $  (iv)}.  Immediate from the fact that the intersection of $ \cre $-ideals is a $ \cre $-ideal and that every polar ideal is an intersection of minimal prime $ \ell $-ideals \cite[Corollary 1.2.12]{anderson.feil/lat_ord_pg}.

\underline{(iv) $ \Ra $  (v)}. Clear from the fact that $ \{ 0 \}  $ is a polar ideal.

\underline{(v) $ \Ra $  (i)}. Let $ a \in G^+ $ and suppose that $ 0 \cre a $. Then $ a \in \{ 0 \}  $ by assumption, hence $ a =0 $.
\end{proof}

We now turn to generation of $ \cre $-ideals. Since $ G $ is a $ \cre $-ideal and an arbitrary intersection of $ \cre $-ideals is a $ \cre $-ideal, given any subset $S\subseteq G $ there exists a smallest $ \cre $-ideal containing $ S $:

\begin{definition}\label{def.cre_id_gen}
Given any $S \subseteq G $, the  \textit{$ \cre$-ideal generated by $ S $}	is
\[
\langle S \rangle_{\cre} := \bigcap\{I \subseteq G \mid I \text{ is a }\cre\text{-ideal and } S\subseteq I\}
.\] Given $ a \in G $, write $ \langle a  \rangle_{\cre}:= \langle \{ a \}  \rangle_{\cre}    $ for the \textit{principal $ \cre $-ideal of $ G $ generated by $ a $}. Write also Prin-$ \cre$-Id$(G) $ for the set of principal $ \cre $-ideals of $ G $.
\end{definition}

\begin{remark}\label{rem.prin_prec_prin_id}
Let $ a \in G $. If $ I $ is a $ \cre $-ideal, then $ a \in I $ if and only if $ \langle a \rangle \subseteq I $  	by Lemma \ref{lem.prop_prec-id.l-id}, so $ \langle a \rangle_{\cre}= \langle \langle a \rangle  \rangle_{\cre}  $. 
\end{remark}

If $ S \subseteq G $ is any subset, then $ \langle S \rangle_{\cre^{\text{st}}} = \langle S \rangle $ by Lemma \ref{lem.prop_prec-id.l-id_st}. Clearly	an  $ \ell $-ideal $ I\subseteq G $   is a $ \cre $-ideal if and only if $ I =\langle I \rangle_{\cre} $, hence $ \langle - \rangle_{\cre} : \ell\text{-Id}(G)\lra \ell\text{-Id}(G) $  is a map whose image is the set $ \cre $-Id$(G)$ of all $ \cre $-ideals.  

The next proposition provides an intrinsic description of the $ \cre $-ideal generated by a set, cf. \cite[182]{prestel/schmid.ex_closed_dom_rad_rel}.

\begin{proposition}\label{prop.cre-id_gen}
Let $ S \subseteq G $ be a non-empty subset. Then	\[
\langle S \rangle_{\cre} =   \{  g \in G \mid \exists m \in \N, \   \exists s_1, \dots, s_m \in S \ (|s_1| + \ldots + |s_m| \cre |g|) \}
.\] 
 In particular:
 \begin{enumerate}[\normalfont(i)]
 \item\label{prop.cre-id_gen.a}	If $ a \in G $, then
	$ 
	\langle a \rangle_{\cre} =   \{  g \in G \mid  |a| \cre |g| \}.
$	
\item\label{prop.cre-id_gen.H} If $ H \subseteq G $ is an $ \ell $-subgroup, then  $ \langle H \rangle_{\cre}= \{ a \in G \mid \exists h \in H \text{ such that } |h| \cre |a| \}  $.
 \end{enumerate}
\end{proposition}

\begin{proof}
	Let $ J:= \{  g \in G \mid \exists m \in \N, \   \exists s_1, \dots, s_m \in S \ (|s_1| + \ldots + |s_m| \cre |g|) \} $ and pick $ g \in J $, so that $ |s_1| + \ldots + |s_m| \cre |g| $ for some  $ m \in \N $ and $ s_1, \ldots s_m \in S $. Let $ I \subseteq G $ be a $ \cre $-ideal with $ S \subseteq I $. Then $ |s_1| + \ldots + |s_m| \in I $, therefore $ g \in I $ by $ |s_1| + \ldots + |s_m| \cre |g| $ and by assumption on $ I $.  This shows that  $ J \subseteq \langle S \rangle_{\cre} $.

	Note that $ S \subseteq J $ by (C1). Therefore it remains to show that $ J $ is a $ \cre $-ideal, since then $ S \subseteq J \subseteq \langle S \rangle_{\cre}  $ implies $ J= \langle S \rangle_{\cre}  $ by minimality of $ \langle S \rangle_{\cre} $. Since $ \emptyset \neq S $, there exists  $ s \in S $,  therefore $ 0 \in J $ by (C6) applied to $ |s| $.  Clearly $ J $ is closed under additive inverses. Now pick $ g, h \in J $, so that $ |s_1| + \ldots + |s_m| \cre |g| $ and  $ |s'_1| + \ldots + |s'_{m'}| \cre |h| $, and let $ * \in \{ \vee, \wedge, + \}  $. Since  $ |g*h| \leq |g|+ |h| $,  Lemma \ref{lem.prop_conv_rel.I.leq} implies $ |g|+ |h| \cre  |g* h| $. Moreover,  $ |s_1| + \ldots + |s_m| + |s'_1| + \ldots + |s'_{m'}| \cre |g| + |h| $ by Lemma \ref{lem.prop_conv_rel.I.sum}, therefore $ g * h \in J $ by  (C2) and thus $ J $ is an $ \ell $-subgroup. That $ J $ is a $ \cre $-ideal is  now clear by definition of $ J $ and (C2).

	For item (i), if $ a \in G $, then \[	
	\langle a \rangle_{\cre}  = \{ g \in G \mid \exists m \in \N \ (m|a| \cre |g|) \} \overset{(*)}{=} \{ g \in G \mid |a| \cre |g| \} 
	,\] where $ (*)  $ follows by Lemma \ref{lem.prop_conv_rel.I.a_prec_na} and (C2). Item (ii) is clear. 
\end{proof}

\begin{example}\label{ex.comput_d-rad}
One can check that  $ \langle a \rangle_{\cre^{\perp}} = a^{\perp\perp}$ for any $ a \in G $ and  $  \langle H \rangle_{\cre^{\perp}} = \sum_{h \in H} h ^{\perp\perp}$ for any $ \ell $-subgroup $ H \subseteq G $, see also Lemma \ref{lem.compact-prec-ideals}. This is also a consequence of Lemma \ref{lem.prop_prec-id.polar_imples_prec_perp}, which implies that the map $ \langle - \rangle_{\cre^{\perp}} : \ell\text{-Id}(G) \lra \ell\text{-Id}(G) $ is a particular case of the \textit{$d $-nucleus} on an algebraic frame with FIP, see  \cite[Section 5]{mart/zenk.when_alg_is_reg} and \cite{dube.d-nucl}.
\end{example}

\begin{example}\label{ex.z-rad}
Continuing with Example \ref{ex.z-id}, let $ X  $ be a Tychonoff space. The \textit{$ z $-radical of a ring-theoretic ideal $ I \subseteq C(X) $}  is the smallest $ z $-ideal $ \sqrt[z]{I} $ containing $ I $. Explicitly, $$ \sqrt[z]{I}= \{ f \in C(X) \mid \exists g \in I \text{ such that } \{ g = 0 \}  \subseteq \{ f=0 \}  \}, $$ see \cite[p. 27]{gillman/jerison.rings_cts_func} and \cite[Definition 3.2]{tressl.z-radical}. The following are consequences of items (i) and (ii) in Proposition \ref{prop.cre-id_gen}, respectively:
	\begin{enumerate}[\normalfont(i)]
	\item $ \langle f \rangle_{\cre_z} = \sqrt[z]{(f)} $ for any $ f \in C(X) $, where $ (f) := f \cdot C(X)	 $ is the  principal ring-theoretic ideal generated by $ f $. 
	\item 	If $ I \subseteq C(X) $ is a radical ideal (hence an $ \ell $-subgroup), then  $ \sqrt[z]{I} = \langle I \rangle_{\cre_z}  $.
	\end{enumerate}
\end{example}

\begin{corollary}\label{prop.prec-id_gen}
Let $ S, T \subseteq G $ be non-empty subsets. 
\begin{enumerate}[\normalfont(i), ref=\ref{prop.prec-id_gen} (\roman*)]
\item\label{prop.prec_id_gen.id_gen-intersect} $  \langle S \rangle_{\cre} \cap \langle T \rangle_{\cre} =  \langle |S| \wedge |T| \rangle_{\cre} $, where $ |S|\wedge |T| := \{ |s|\wedge |t| \mid s \in S, \ t \in T \} $.  In particular, given $ a, b \in G $:  \[
\langle a \rangle_{\cre} \cap \langle b \rangle_{\cre} =  \langle |a| \wedge |b| \rangle_{\cre} \overset{\ref{prop.cre-id_gen} \emph{ \ref{prop.cre-id_gen.a}}}{=} \{  g \in G \mid |a| \wedge |b| \cre |g|\} 
.\] 	
\item\label{prop.prec-id_gen.cup} $ \langle S \cup T \rangle_{\cre}  = \langle |S|+|T| \rangle_{\cre} =  \langle |S|\vee |T| \rangle_{\cre}  $, where $ |S| + |T| := \{ |s| + |t| \mid s \in S, \ t \in T \} $ and $ |S| \vee |T| := \{ |s| \vee |t| \mid s \in S, \ t \in T \} $. In particular, given $ a, b \in G $,
\[
\langle \{ a, b \}  \rangle_{\cre} =  \langle |a| \vee |b| \rangle_{\cre} \overset{\ref{prop.cre-id_gen} \emph{ \ref{prop.cre-id_gen.a}}}{=} \{  g \in G \mid |a| \vee |b| \cre |g|\} 
\] 	
and every finitely generated $ \cre $-ideal is a principal  $ \cre $-ideal.
\end{enumerate}
\end{corollary}

\begin{proof}
	(i). Since $ \langle S \rangle_{\cre} \cap \langle T \rangle_{\cre} $ is a $ \cre $-ideal, to show the inclusion $ \langle |S| \wedge |T| \rangle_{\cre}\subseteq \langle S \rangle_{\cre} \cap \langle T \rangle_{\cre} $ it suffices to show that $ |S| \wedge |T| \subseteq  \langle S \rangle_{\cre} \cap \langle T \rangle_{\cre} $. Let $ s \in S $ and $ t \in T $; then  $ |s|\wedge |t| \leq |s|, |t| $, therefore $ |s| , |t| \cre |s|\wedge |t| $ by Lemma \ref{lem.prop_conv_rel.I.leq}, so $ |s|\wedge |t| \in  \langle S \rangle_{\cre} \cap \langle T \rangle_{\cre} $. For the other inclusion, let $ g \in \langle S \rangle_{\cre} \cap \langle T \rangle_{\cre}  $, so that there exist $ m, n \in \N $, $ s_i \in S$ and $ t_j \in T $ such that  \[
	\sum_{i = 1}^m |s_i| \cre |g| \ \text{ and } \ \sum_{j = 1}^n |t_j| \cre |g|
	.\] Then \[
	\left(\sum_{i = 1}^m |s_i|\right) \wedge \left(\sum_{j = 1}^n |t_j|\right) \cre |g|\wedge |g| = |g|
	\] by Lemma \ref{lem.prop_conv_rel.I.meet}. Moreover, \[
	\left(\sum_{i = 1}^m |s_i|\right) \wedge \left(\sum_{j = 1}^n |t_j|\right) \leq \sum_{i=1}^m\sum_{j=1}^n |s_i| \wedge |t_j| 
	\] by  induction on the polar inequality, therefore \[
	\sum_{i=1}^m\sum_{j=1}^n |s_i| \wedge |t_j| \cre |g|
	\] by Lemma \ref{lem.prop_conv_rel.I.leq} and (C2), hence $ g \in \langle |S|\wedge |T| \rangle_{\cre}  $ by Proposition \ref{prop.cre-id_gen}.

	(ii). The inclusion $ \langle S \cup T\rangle_{\cre} \supseteq \langle |S| + |T| \rangle_{\cre}   $ is clear  by Proposition \ref{prop.cre-id_gen}. For the other inclusion, let $ g \in \langle S \cup T\rangle_{\cre} $, so that by Proposition \ref{prop.cre-id_gen} there exist $ m, n \in \N $,  $ s_i \in S $ and $ t_j \in T $ such that  $ h:= \sum_{i =1}^m|s_i| + \sum_{j =1}^n|t_j| \cre |g| $. If $ m=n $, then $ h = \sum_{i = 1}^m (|s_i|+|t_i|)  $, hence $ g \in  \langle |S| + |T| \rangle_{\cre}$ by Proposition \ref{prop.cre-id_gen}. Assume now without loss of generality that $ m = n+ k $ for some  $ k \geq 1 $, and define $ t_{n+1} = \ldots = t_{m}:= t_n \in T $. Then  \[
	h= \sum_{i =1}^m|s_i| + \sum_{j =1}^n|t_j|  \leq  \sum_{i =1}^m|s_i| + \sum_{j =1}^m|t_j| =  \sum_{i=1}^m(|s_i| +|t_i|)
	,\] therefore  $ \sum_{i=1}^m(|s_i| +|t_i|)  \cre |g|$ by Lemma \ref{lem.prop_conv_rel.I.leq} and (C2), and thus $ g \in  \langle |S| + |T| \rangle_{\cre}$. 

	To prove the equality $ \langle |S| + |T|\rangle_{\cre} = \langle |S| \vee |T| \rangle_{\cre}   $, let $ g \in G $,  $ m \in \N $,  $ s_i \in S $ and $ t_i \in T $. Then  \[
	\sum_{i=1}^m (|s_i| +|t_i|) \cre |g| \iff \bigvee_{i=1}^m (|s_i| \vee|t_i|) \cre |g| \iff  \sum_{i=1}^m (|s_i| \vee|t_i|) \cre |g|
	\] by a straightforward induction on Lemma \ref{lem.prop_conv_rel.I.join_sum}, therefore  $ \langle |S| + |T|\rangle_{\cre} = \langle |S| \vee |T| \rangle_{\cre}   $ by Proposition \ref{prop.cre-id_gen}.
\end{proof}

\begin{remark}\label{rem.sum_two_princ}
Let $  a, b \in G $. Then $ \langle |a|+|b| \rangle_{\cre} = \langle \langle |a|+|b| \rangle  \rangle_{\cre}  = \langle \langle a \rangle +  \langle b \rangle\rangle_{\cre}  $	by Remark \ref{rem.prin_prec_prin_id}, from which  $ \langle a \rangle_{\cre} + \langle b \rangle_{\cre} \subseteq \langle |a|+|b| \rangle_{\cre} $ follows.
\end{remark}

The intersection of two $ \cre $-ideals is always a $ \cre $-ideal, but their sum is generally not. In the remaining part of this section we provide the first characterizations for when this is the case, one of which is that $ \cre $ satisfies the patching condition introduced in Definition \ref{def.cre_patch}. This is followed by various examples  relating these  characterizations with other parts of the literature. In this regard, we mention that the proof of the equivalence (v) $ \Leftrightarrow $ (vi)  in Theorem \ref{thm.patching_sum} below is an adaptation of   \cite[Satz 3]{schwartz.universelle}, where Schwartz provides a sheaf-theoretic characterization for  the sum of any two radical ideals in a ring to be radical.  

\begin{theorem}\label{thm.patching_sum}
The following are equivalent:
\begin{enumerate}[\normalfont(i), ref=\ref{thm.patching_sum} (\roman*)]
	\item\label{thm.patch_sum.abri} The sum of an arbitrary non-empty set of $ \cre  $-ideals is a $ \cre $-ideal.
	\item\label{thm.patch_sum.two_id_sum} The sum of two $ \cre  $-ideals is a $ \cre $-ideal \emph{(}i.e., $ \cre$\emph{-Id}$(G)$ is a sublattice of $ \ell\emph{-Id}(G)$\emph{)}. 
\item\label{thm.patch_sum.two_prin_id_sum} The sum of two principal $ \cre $-ideals is a  $ \cre $-ideal.
\item  $ \langle a \rangle_{\cre}+ \langle b \rangle_{\cre} = \langle |a|\vee |b| \rangle_{\cre}  $ for all $ a, b \in G $.
\item\label{thm.patch_sum.prin_sum}  $ \langle a \rangle_{\cre}+ \langle b \rangle_{\cre} = \langle |a|+|b| \rangle_{\cre}  $ for all $ a, b \in G $.
\item\label{thm.patching_sum.P}  $ \cre $ satisfies the patching condition, that is, for all $ a, b \in G^+ $ and all $c,d \in G$:
\[
  a + b \cre |c-d | \Ra \exists h \in G\emph{(} a \cre |h-c|  \text{ and }  b \cre |h-d| \emph{)}
.\] 
\item $ \cre $ satisfies the following  condition for all $ n \geq 2 $, $ a_i \in G^+ $ and $ c_i\in G $:
	\[
\left(\bdwedge_{1 \leq i, j \leq n}  a_i + a_j  \cre |c_i-c_j |\right) \Ra \exists h \in G\left(\bdwedge_{1 \leq i \leq n} a_i \cre |h-c_i| \right)
.\]
\item The Chinese remainder theorem holds for principal $ \cre $-ideals. That is, for all $ n \geq 2 $, $ a_i \in G^+ $ and $  c_i \in G $, if 
	\[
	c_i/\langle a_i+a_j\rangle_{\cre} = c_j/\langle a_i+a_j\rangle_{\cre} \ \text{ for all } \ 1\leq i, j \leq n,
	\] then there exists $ h \in G $ such that
\[
c_i/\langle a_i \rangle_{\cre}= h /\langle a_i \rangle_{\cre} \ \text{ for all } \ 1 \leq i \leq n.
\]
\end{enumerate}
\end{theorem}

\begin{proof}
\underline{(i) $ \Ra $  (ii) $ \Ra $ (iii)}. Obvious. 

\underline{(iii) $ \Ra $ (iv)}.  Note that $ |a|\vee |b|\in \langle a \rangle_{\cre} + \langle b \rangle_{\cre}  $. Since $ \langle a \rangle_{\cre} + \langle b \rangle_{\cre}  $ is a $ \cre $-ideal by  (iii) and $ \langle a \rangle_{\cre} + \langle b \rangle_{\cre}  \subseteq \langle |a|\vee |b| \rangle_{\cre}  $ by item  (ii) in Corollary \ref{prop.prec-id_gen}, the equality $  \langle a \rangle_{\cre} + \langle b \rangle_{\cre}  = \langle |a|\vee |b| \rangle_{\cre}   $ follows by minimality of  $ \langle |a|\vee |b| \rangle_{\cre} $.

\underline{(iv) $ \Leftrightarrow $  (v)}. Immediate by Lemma \ref{lem.prop_conv_rel.I.join_sum} and Proposition \ref{prop.cre-id_gen} \ref{prop.cre-id_gen.a}.

\underline{(v) $ \Ra $  (i)}. Let $ \{ I_{\lambda} \}_{\lambda \in \Lambda} $ be a non-empty family of $ \cre $-ideals and set $ I:= \sum_{\lambda \in \Lambda} I_{\lambda} $. Clearly $ I $ is an $ \ell $-subgroup, so pick $ g \in G $ and $ h \in I $ with $ |h| \cre |g|$. Then there exist some $ \Lambda_0\subseteq \Lambda $ finite and $ a_{\lambda} \in I_{\lambda} $ with $ h = \sum_{\lambda \in \Lambda_0}a_{\lambda} $. In particular, $ h  $ belongs to the $ \cre $-ideal $  \sum_{\lambda \in \Lambda_0}\langle a_{\lambda} \rangle_{\cre} =   \langle \sum_{\lambda\in \Lambda_0}|a_{\lambda}| \rangle_{\cre}  $, hence $ \langle h \rangle_{\cre} \subseteq  \sum_{\lambda \in \Lambda_0}\langle a_{\lambda} \rangle_{\cre} \subseteq \sum_{\lambda \in \Lambda_0}I_{\lambda} \subseteq I$. But $ g \in \langle h  \rangle_{\cre}  $ by Proposition \ref{prop.cre-id_gen} \ref{prop.cre-id_gen.a}, hence $ g \in I $.

\underline{(v) $ \Ra $  (vi)}. Let $ a, b \in G^+ $ and $c,d \in G$ be such that $ a + b \cre |c-d|$. Then $ |c-d| \in \langle a + b \rangle_{\cre}  $ by Proposition \ref{prop.cre-id_gen} \ref{prop.cre-id_gen.a}, therefore $ c- d \in \langle a \rangle_{\cre} +  \langle b \rangle_{\cre} $ by (v), and thus there exist $ h_1 \in \langle a \rangle_{\cre} $ and $ h_2 \in  \langle b \rangle_{\cre}$ such that $ c-d = h_1 + h_2 $. Define  $ h:= c-h_1 = d+h_2 $. Then $ |h-c|= |-h_1| \in \langle a \rangle_{\cre}$   and $|h-d|= |h_2| \in \langle b \rangle_{\cre} $, therefore $ a \cre |h-c| $ and  $ b \cre |h-d| $ by Proposition \ref{prop.cre-id_gen} \ref{prop.cre-id_gen.a}.

\underline{(vi) $ \Ra $  (v)}. Let $ a, b \in G $. By Remark \ref{rem.sum_two_princ} it suffices to show that $ \langle |a|+|b| \rangle_{\cre} \subseteq \langle a \rangle_{\cre} + \langle b \rangle_{\cre}   $. Let $ g \in  \langle |a|+|b| \rangle_{\cre} $, so that $ |a|+|b| \cre |g|  $ by Proposition \ref{prop.cre-id_gen} \ref{prop.cre-id_gen.a}. In particular, $ |a|+|b| \cre |0-g| $ and  $ |a|+|b| \cre |g-0| $ therefore by (vi) there exist $ h_a, h_b \in G$ such that \[
|a| \cre |0 - h_a| = |h_a| \text{ and } |b| \cre |g - h_a|,
\] and \[
|a| \cre |g - h_b|  \text{ and } |b| \cre |0 - h_b| = |h_b|,
\] respectively. Note that $ h_a, g-h_b \in \langle a \rangle_{\cre}  $ and $ h_b, g-h_a \in \langle b \rangle_{\cre}  $ by Proposition \ref{prop.cre-id_gen} \ref{prop.cre-id_gen.a}, therefore  \[
|g - (h_a+h_b)| = |(g-h_a) + (-h_b)| \leq |g- h_a| + |h_b| \in \langle b \rangle_{\cre}, 
\] and thus $ g - (h_a+h_b) \in  \langle b \rangle_{\cre}$ by Lemma \ref{lem.prop_prec-id.l-id}, and by symmetry $ g - (h_a+h_b) \in  \langle a \rangle_{\cre}$. Then $ g -(h_a+h_b) \in \langle a \rangle_{\cre} \cap \langle b \rangle_{\cre} \subseteq \langle a \rangle_{\cre} + \langle b \rangle_{\cre}$ and $ h_a + h_b \in  \langle a \rangle_{\cre} + \langle b \rangle_{\cre}$ imply $ g = (g-(h_a+h_b)) + (h_a+h_b) \in   \langle a \rangle_{\cre} + \langle b \rangle_{\cre}$, as required. 

\noindent \underline{(vi) $ \Ra $  (vii)}. By induction on $ n\geq 2 $. The base case   is (vi). Suppose that the statement holds for some $ n \geq 2 $ and let $ a_i \in G^+ $ and $ c_i \in G $  ($ 1 \leq i \leq n+1$) be such that $ a_i + a_j  \cre |c_i-c_j | $ for all  $ 1 \leq i, j \leq n+1$. By inductive hypothesis there exists $ h_0 \in G $ such that  $ a_i \cre |c_i-h_0| $ for all  $ 1 \leq i \leq n $. Since $ |c_{n+1}-h_0| \leq |c_{n+1}-c_i| + |c_i-h_0| $, it follows that  $ |c_{n+1}-c_i| + |c_i-h_0| \cre |c_{n+1}-h_0| $ for each $ 1 \leq i \leq n   $ by Lemma \ref{lem.prop_conv_rel.I.leq}. Moreover, $ a_i+a_{n+1}\cre |c_i-c_{n+1}|$ and $ a_i \cre |c_i-h_0| $ imply \[
a_i + a_{n+1} \cre 2a_i + a_{n+1} \cre |c_i-c_{n+1}|+|c_i-h_0| = |c_{n+1}-c_i|+|c_i-h_0|
\]
by Lemma \ref{lem.prop_conv_rel.I.sum}, therefore  $a_i + a_{n+1}\cre |c_{n+1} -h_0|  $ for all $ 1 \leq i \leq n $. This implies that \[
	 \left(\bigwedge_{1 \leq i \leq n}a_i\right)+ a_{n+1}=\bigwedge_{1 \leq i \leq n}(a_i + a_{n+1})\cre \bigwedge_{1 \leq i \leq n}|c_{n+1} -h_0| = |c_{n+1} -h_0| = |h_0-c_{n+1}|
 \] by Lemma \ref{lem.prop_conv_rel.I.meet}, hence by (vi) there exists $ h \in G $ such that  \[
  \bigwedge_{1 \leq i \leq n}a_i \cre |h_0 - h|  \ \text{ and }\ a_{n+1}\cre|c_{n+1}-h|
 .\] If $ 1 \leq i \leq n $, then  $ a_i \cre |h_0-h| $  by Lemma \ref{lem.prop_conv_rel.I.leq} and $ a_i \cre |c_i -h_0| $, therefore \[
 a_i \cre 2a_i \cre |h_0-h| + |c_i -h_0| \cre |(c_i-h_0) + (h_0 -h)|=|c_i -h|
 ,\] and thus $ a_i \cre |c_i -h| $ for all  $ 1 \leq i \leq n+1 $.

\noindent \underline{(vii) $ \Ra $  (vi)}. Obvious noting also that $ a_i +a_i \cre 0 = |c_i - c_i|  $ by (C6).

\noindent \underline{(vii) $ \Leftrightarrow $  (viii)}. Clear since  if $ a_i \in G^+ $ and $ c_i, h\in G $ ($ i \in [n] $), then \[
a_i+a_j \cre |c_i - c_j| \iff c_i -c_j \in \langle a_i+a_j \rangle_{\cre} \ \text{ and } \ a_i \cre|c_i-h| \iff c_i-h \in \langle a_i \rangle_{\cre} 
\] by Proposition \ref{prop.cre-id_gen} \ref{prop.cre-id_gen.a}. 
\end{proof}

	The Chinese remainder theorem for $ \ell $-ideals in $ \ell  $-groups \cite[Lemme 10.6.3]{bkw.groupes} admits  universal-algebraic generalizations in terms of congruences on universal algebras. Moreover, it is known since the early to mid-1970s that Chinese remainder theorems for universal algebras are responsible for the existence of sheaf representations of such algebras. See \cite{wolf.sheaf_arithm, swamy.rep_ua_sheaf, cornish.chinese_sheaf, johnson/sun.rep_ua_sheaf_quot, vaggione.sheaf_chinese} for such first results in the literature, as well as the more recent \cite{marra.chinese_MV_l-gp, gehrke/vanGool.sheaves_duality}.  The sheaf-theoretical content of the equivalent conditions in Theorem \ref{thm.patching_sum}, and hence of the patching condition, is given  in Theorem \ref{thm.patching-via-sheafs}.

\begin{remark}\label{rem.patch_map}
Note  that since $ \langle I \cap J \rangle_{\cre} = \langle |I| \wedge |J| \rangle_{\cre}  $, Corollary \ref{prop.prec_id_gen.id_gen-intersect} implies that $ \langle - \rangle_{\cre}: \ell\text{-Id}(G)\lra \ell\text{-Id}(G) $ preserves finite meets. Now the patching condition is also equivalent to the map $ \langle - \rangle_{\cre}: \ell\text{-Id}(G)\lra \ell\text{-Id}(G) $ preserving certain joins. This is because each of the items (i) - (iii) in Theorem \ref{thm.patching_sum} is respectively equivalent to:
	\begin{enumerate}[\normalfont(i)]
	\item 	 $ \langle \sum I_{\lambda} \rangle_{\cre} = \sum \langle I_{\lambda} \rangle_{\cre} $ for every non-empty family $ \{ I_{\lambda} \}_{\lambda \in \Lambda} \subseteq \ell\text{-Id}(G) $.
\item $ \langle I + J \rangle_{\cre} = \langle I \rangle_{\cre} + \langle J \rangle_{\cre} $ for all $ I, J \in \ell\text{-Id}(G) $.
\item $ \langle \langle a \rangle  + \langle b \rangle  \rangle_{\cre} = \langle a \rangle_{\cre} + \langle b \rangle_{\cre} $ for all $ a, b  \in G $.
	\end{enumerate}
	For instance, (ii) above implies item (ii) in Theorem \ref{thm.patching_sum}. Conversely,  suppose that item (ii) in Theorem \ref{thm.patching_sum}  holds and let $ I, J \in \ell\text{-Id}(G) $. Then $ I + J \subseteq \langle I \rangle_{\cre} + \langle J \rangle_{\cre} \subseteq \langle I+J \rangle_{\cre} $  and $ \langle I \rangle_{\cre} + \langle J \rangle_{\cre} \in\  \cre $-Id$(G)$ implies $ \langle I + J \rangle_{\cre} = \langle I \rangle_{\cre} + \langle J \rangle_{\cre} $ by minimality of $ \langle I + J \rangle_{\cre} $.
\end{remark}

Clearly $ \cre^{\text{st}} $ has patching for any $ \ell $-group  by Theorem \ref{thm.patch_sum.two_id_sum} and Lemma \ref{lem.prop_prec-id.l-id_st}. The patching condition for the polar relation $ \cre^{\perp} $ is equivalent to a projectability condition on $ G $:

\begin{definition}[Definition 2 in \cite{rump.z-projectable}]\label{def.d-proj}
$ G $ is \textit{d-projectable} if $ (a+b)^{\perp\perp} = a^{\perp\perp}+b^{\perp\perp} $ for all $ a, b \in G^{+} $.
\end{definition}

The notion of $ d $-projectable $ \ell $-group first appeared in \cite{rump.z-projectable} under the name of \textit{$ z $-projectable}. We choose to use the label of $ d $-projectable instead due to the now standard convention of calling $ d $-ideals in $ \ell $-groups what are called $ z $-ideals  in \cite{bkw.groupes}, \cite{darnel.theory_of_l-groups} and \cite{rump.z-projectable}.

\begin{corollary}\label{cor.d-proj_prec_patch}
$ G $ is $ d $-projectable if and only if $ \cre^{\perp} $ has patching.	
\end{corollary}

\begin{proof}
Immediate from 	Theorem \ref{thm.patch_sum.prin_sum} and the fact that $ \langle a \rangle_{\cre^{\perp}}= a^{\perp\perp}  $ for all $ a \in G^+ $.
\end{proof}

\begin{example}\label{ex.z-proj}
 Every  $ \ell $-group with stranded primes\footnote{Also called \textit{semi-projectable} or \textit{weakly projectable}, cf. \cite[Proposition 7.5.1]{bkw.groupes} and \cite[Definition 18.2]{darnel.theory_of_l-groups}.} is $ d $-projectable  \cite[Proposition 4]{rump.z-projectable}, but the converse does not hold \cite[2209]{rump.z-projectable}. In particular, if $ G $ satisfies any of the properties in \cite[Proposition 2.9]{fleeby}, then $ \cre^{\perp} $ has patching. This also follows by Corollary \ref{cor.weakly-projectable-and-patching}.
\end{example}

\begin{remark}\label{rem.d-nucl}
Recall from Example \ref{ex.comput_d-rad} that $ \langle - \rangle_{\cre^{\perp}} $ is precisely the $ d $-nucleus on the frame $ \ell\text{-Id}(G) $. By  Lemma \ref{lem.prop_prec-id.polar_imples_prec_perp} and Theorem \ref{thm.patch_sum.two_id_sum}, an $ \ell $-group is $ d $-projectable if and only if $ d $-ideals are closed under finite joins in $ \ell\text{-Id}(G) $. The condition that the fixed elements $ dL $ of the $ d $-nucleus on an algebraic frame $ L $ is  closed under finite joins in $ L $ has appeared in \cite[Proposition 5.4 and Remark 5.5]{mart/zenk.when_alg_is_reg}. 
\end{remark}

The next construction appeared first in \cite[Example 2.4.22]{rjpp.thesis} as an example of an $ \ell $-group of functions on a two-element set which is not closed under patching in the sense of Shen-Weispfenning, see Remark \ref{rem.closed_under_patch_z-cre}.

\begin{example}\label{ex.not_z-proj}
The following is a somewhat minimal example of an $ \ell $-group which is not $ d $-projectable, hence an $ \ell $-group for which $ \cre^{\perp} $ does not have patching by Corollary \ref{cor.d-proj_prec_patch}. 	Let $ N $ be a non-Archimedean  $ o $-group and $ \mathfrak{q} \in \ell\text{-Spec}(N)$ be such that $ \{ 0 \} \subsetneq \mathfrak{q} \subsetneq N $. Let $ \pi_{\mathfrak{q}}: N \lonto N/\mathfrak{q} $ be the canonical map and set \[
G:= N\times_{N/\mathfrak{q}}N := \{ (a, b) \in N\times N\mid \pi_{\mathfrak{q}}(a) = \pi_{\mathfrak{q}}(b) \} 
.\] Then $ G $ is an $ \ell $-subgroup of $ N \times N $. Let $ \mathfrak{p}_i := \text{ker}(\pi_i) \in \ell\text{-Spec}(G)$, where $ \pi_i : G \lonto N $ is the projection onto the $ i $-th coordinate. A straightforward calculation shows that if $0 \neq \epsilon \in  \mathfrak{q}  $, then \[
\mathfrak{p}_1 = (0, \epsilon)^{\perp\perp}, \ \mathfrak{p}_2=(\epsilon, 0)^{\perp\perp} \ \text{ and }\ \mathfrak{p}_1 +\mathfrak{p}_2 = \text{ker}(G\onto N/\mathfrak{q}) \subsetneq G
,\]
hence  $ (0, \epsilon)^{\perp\perp} + (\epsilon, 0)^{\perp\perp} \subsetneq  G =  (\epsilon, \epsilon)^{\perp\perp} = ((0,\epsilon)+(\epsilon, 0))^{\perp\perp}  $ and thus $ G $ is not $ d $-projectable. See also Example \ref{ex.constr_not_patch}.
\end{example}

\begin{example}\label{ex.creX_has_patch}
Let $ X $ be a Tychonoff space. The dense convexity relation on  $ C(X) $ \[
f \cre_z g \iff \{ f = 0 \} \subseteq \{ g =0 \} 
\] from Definition \ref{def.z-conv_rel} has patching. Indeed, pick $ f, g \in C(X) $. Then $ \langle f \rangle_{\cre_z} + \langle g \rangle_{\cre_z} = \sqrt[z]{(f)} + \sqrt[z]{(g)}  $  by item (i) in Example \ref{ex.z-rad}. Since the sum of two $ z $-ideals in $ C(X) $ is a $ z $-ideal  (\cite[198]{gillman/jerison.rings_cts_func} or \cite[Corollary 3.3]{tressl.z-radical}), it follows from Example \ref{ex.z-id} that $ \langle f \rangle_{\cre_z} + \langle g \rangle_{\cre_z} $ is a $ \cre_z $-ideal, hence $ \cre_z $ has patching by Theorem \ref{thm.patch_sum.two_prin_id_sum}. 
\end{example}

\begin{proposition}\label{prop.largest}
The following are equivalent:
\begin{enumerate}[\normalfont(i)]
\item $ \cre $ satisfies the patching condition.
\item For all $ I \in \ell\emph{-Id}(G) $, if $ I $ contains a $ \cre $-ideal, then it contains a largest $ \cre $-ideal. 
\end{enumerate}
\end{proposition}

\begin{proof}
	\underline{(i) $ \Ra $ (ii)}. Fix $ I\in \ell\text{-Id}(G) $ and suppose that $ I $ contains a $ \cre $-ideal. Then $ J:= \sum \{ K \mid  K \text{ a}\cre$-ideal$\text{ with } K \subseteq I \}  $ is a $ \cre $-ideal by (i)  and Theorem \ref{thm.patch_sum.abri}. Clearly $ J  $ is the largest $ \cre $-ideal contained in $ I $.

	\underline{(ii) $  \Ra$ (i)}. Let $ \{ I_{\lambda} \}_{\lambda \in  \Lambda} $ be a non-empty family of $ \cre $-ideals and $ J:= \sum I_{\lambda} $. By (ii), there exists a largest $ \cre $-ideal $ K $ with $ K \subseteq J $. Then  $ I_{\lambda} \subseteq K $ for all $ \lambda $, from which $ J = \sum I_{\lambda} \subseteq K  \subseteq J$ follows. Hence $ J = K $ is a  $ \cre $-ideal and thus $ \cre $ has patching by Theorem \ref{thm.patch_sum.abri}.
\end{proof}

\begin{corollary}\label{cor.larg}
Let $ \cre $ be a dense convexity relation. The following are equivalent:
\begin{enumerate}[\normalfont(i)]
\item $ \cre $ satisfies the patching condition.
\item Every $ \ell $-ideal  contains a largest $ \cre $-ideal.
\item The poset inclusion $ \cre$\emph{-Id}$(G)	\subseteq \ell\emph{-Id}(G)  $ has a right adjoint.
\end{enumerate}
\end{corollary}

\begin{proof}
	The equivalence of (i) and (ii) is clear from Proposition \ref{prop.largest} and the equivalence (i) $ \Leftrightarrow $ (ii) in Lemma \ref{lem.prop_prec-id.dense}. The equivalence of (ii) and (iii)  is the known characterization for the existence of a right adjoint of a monotone map between posets, see for example \cite[Proposition 1-9.6]{lat_th}.
\end{proof}

\begin{definition}
	Let $ \cre  $ be a dense convexity relation with patching. For each $ I \in \ell\text{-Id}(G) $, denote by $  I^{\cre} $ the largest $  \cre$-ideal contained in $ I $. This is well-defined by Corollary \ref{cor.larg} and the map $ (-)^{\cre}: \ell\text{-Id}(G)\lonto \ \cre$-Id$(G)$ is right adjoint to the poset inclusion $ \cre $-Id$(G) \subseteq \ell\text{-Id}(G)$.
\end{definition}

The next example shows how  to recover Tressl's diamond construction in \cite[Section 3]{tressl.z-radical} using the result above with the convexity relation $ \cre_z $ from Definition \ref{def.z-conv_rel}:

\begin{example}\label{ex.diamond}
	Let $ X  $ be a Tychonoff space. In the ring $ C(X) $, every ring-theoretic ideal $ I \subseteq C(X) $ contains a largest $ z $-ideal $ I^{\diamond} \subseteq I $ \cite[Definition 3.4]{tressl.z-radical}. Let $ I \subseteq C(X) $ be any ring-theoretic ideal and recall that $ I^{\diamond} $ is a $ \cre_z $-ideal by Example \ref{ex.z-id}. By Zorn's lemma and the fact that the sum of $ \ell $-ideals is an $ \ell $-ideal, $ I $ contains a largest $ \ell $-ideal $ J \subseteq I $. Since $ \cre_z $ is a dense convexity relation with patching by Example \ref{ex.creX_has_patch}, it follows that  $ I^{\diamond} \subseteq J^{\cre_z} \subseteq J \subseteq I$. But $ J^{\cre_z} $ is 
	also a $ z $-ideal of the ring $ C(X) $ by Example \ref{ex.z-id}, hence $ I^{\diamond} = J^{\cre_z} $ by maximality of $ I^{\diamond} $.
\end{example}

 Tressl's explicit description of $ I^{\diamond} $ in \cite[Corollary 3.5]{tressl.z-radical} has an analogue for $ I^{\cre} $:

\begin{proposition}\label{prop.diamond}
Suppose that $ \cre $ is a dense convexity relation with patching. Then  \[
I^{\cre}= \{ a \in G \mid \forall g \in G(|a | \cre |g| \Ra g \in I) \} 
\] for every $  \ell $-ideal $ I \subseteq G $.	
\end{proposition}

\begin{proof}
Let $ J $ be the set on the right hand side. Let $ K \subseteq I $ be a  $ \cre $-ideal and  $ a \in K $. If  $ g \in G $ is such that $ |a| \cre |g| $, then  $ g \in K $ since  $ K $ is a $ \cre $-ideal, therefore  $ g \in I $, and thus $ a \in J $. This shows that every  $ \cre $-ideal $ K $ contained in  $ I $ is also contained in $ J $, so it remains to show that $ J $ is a $ \cre $-ideal.

Since  $ \cre $ is dense,  $ 0 \cre |g| $ implies  $ g = 0 \in I $ for all $ g \in G $, therefore  $ 0 \in J $. Clearly $ J $ is closed under taking additive inverses. Now let $ a, b \in J $ and  $ * \in \{ +, \vee, \wedge \}  $. Pick $ g \in G $ and suppose that $ |a*b| \cre |g| $. Then $ |a* b| \leq |a|+|b| $ implies $ |a|+|b| \cre |g| = |g-0| $. By the patching condition for  $ \cre $, there exists  $ h \in G $ such that  $ |a|\cre |g-h| $ and  $ |b| \cre |0-h| = |h| $. Since  $ a, b \in J $, it follows that  $ g-h, h \in I $, hence $ g = g-h+h \in I $. This shows that  $ J $ is an $ \ell $-subgroup of $ G $. To conclude, let $ a \in J $ and  $ f \in G $ be such that  $ |a| \cre |f| $. Then for any  $ g \in G $ with  $ |f| \cre |g| $ it follows that  $ |a| \cre |g| $, therefore $ g \in I $ and thus  $ f \in J $. This shows that  $ J $ is a $ \cre $-ideal, as required. 
\end{proof}

\section{Convexity relations and inductive nuclei}\label{sec.nucl}

Let $ \cre $ be a convexity relation on an $ \ell $-group $ G $. It is immediate from Definition \ref{def.cre_id_gen} and Corollary \ref{prop.prec_id_gen.id_gen-intersect} that the map $ \langle - \rangle_{\cre}: \ell\text{-Id}(G)\lra \ell\text{-Id}(G) $ is a nucleus on the frame $ \ell\text{-Id}(G) $. Moreover, it was already observed in Example \ref{ex.comput_d-rad} that $ \langle - \rangle_{\cre^{\perp}} $ is a particular case of a $ d $-nucleus on an algebraic frame \cite[Section 5]{mart/zenk.when_alg_is_reg}.  Each such $ d $-nucleus has the property of being inductive \cite[Definition \& Remarks 5.1 (i)]{mart/zenk.when_alg_is_reg}. The main result of this section is that inductive nuclei on the frame $ \ell\text{-Id}(G) $ are in bijective correspondence with convexity relations on $ G $ (Theorem \ref{thm.ind-nuclei-arise-from-conv-rels}). As a  by-product, the set $ \cre$-Id$(G) $ of $ \cre $-ideals of $ G $ is  an algebraic frame with FIP (Corollary \ref{cor.cre-id_alg_frm}).

We now recall the frame-theoretic terminology needed for this section. Standard references for frame theory are \cite{johnstone.stone_spaces} and \cite{picado/pultr.frames_and_locales}.

Let \(L\) be a frame. An element \(c\in L\) is \textit{compact} if, for every non-empty family \( \{ a_\lambda \}_{\lambda\in \Lambda} \subseteq  L\) such that \(c \leq \bigvee_{\lambda \in \Lambda} a_\lambda\), there exists \(\Lambda_0 \subseteq \Lambda\) finite such that \(c \leq \bigvee_{\lambda \in \Lambda_0} a_\lambda\).  The frame $ L $ is \textit{algebraic} if $ a = \bigvee \{ c \in L \mid c\text{ compact with } c \leq a \}  $ for all $ a \in L $, and $ L $ has \textit{FIP} (\textit{finite intersection property}) if the meet of two compact elements is compact. If $ G $ is an $ \ell $-group, then $ \ell\text{-Id}(G) $ is an algebraic frame with FIP whose compact elements are the principal $ \ell $-ideals. 

A  function \(j : L \lra L\) is a \textit{nucleus} if it satisfies the following for all \(a,b \in L\):
    \begin{enumerate} [\normalfont(N1)]
        \item \(a \leq j(a)\).

        \item \(j(a) = j(j(a))\).

        \item \(j(a \wedge b) = j(a) \wedge j(b)\).
    \end{enumerate}
These properties imply that every nucleus is monotone. Nuclei on $ L $ are in bijective correspondence with sublocales of $ L $ \cite[Theorem II 2.3]{johnstone.stone_spaces}.

Let now $ j : L \lra L $  be a nucleus on a frame $ L $. The image of $ j $ will be denoted by $ jL := j(L) $, which is itself a frame with same meets as in $ L $ and with join given by $ \bigvee_{jL}S := j(\bigvee S) $ for all $ S \subseteq jL $. The nucleus $ j $ is  \textit{dense} if $ j(0) = 0 $, where $ 0 $ is the bottom element of $ L $; equivalently, $ 0 \in jL $. If for all \(a \in L\) we have
\[ j(a) = \bigvee \{j(c) \ | \ c \leq a, \ c \text{ is compact}\} 
\] then \(j\) is an \textit{inductive nucleus}, where the join is taken in $ L $. The notion of an inductive nucleus appeared first in \cite[Section 4]{mart/zenk.when_alg_is_reg}, but there are related and equivalent notions spread over the literature. For instance, it follows from \cite[Proposition 4.3]{mart/zenk.when_alg_is_reg} that a nucleus $ j : L \lra L$ on an algebraic frame $ L $ is inductive if and only if it is \textit{Scott continuous}, that is, if $ j(\bigvee T) = \bigvee_{t \in T} j(t) $ for every upwards-directed subset $ T \subseteq L $. See also \cite[Remark 3.3]{mart_frames} and the references therein.

\begin{lemma}\label{lem.compact-prec-ideals}
    Let  \(\cre\) be a convexity relation on  $ G $ and \(I \subseteq G\) a \(\cre\)-ideal. Then, \(I = \sum_{a \in I} \langle a \rangle_\cre\).
\end{lemma}
\begin{proof}
One inclusion is clear. Let \(b \in \sum_{a \in I} \langle a \rangle_\cre\). By definition, there exist \(a_1, \ldots, a_n \in I\) and \(g_i \in \langle a_i \rangle_\cre\) such that \(b = g_1 + \ldots + g_n\). Then \(|a_i| \cre |g_i|\) by Proposition \ref{prop.cre-id_gen} \ref{prop.cre-id_gen.a}, and so \(|a_1| + \ldots + |a_n| \cre |g_1| + \ldots + |g_n|\) by Lemma \ref{lem.prop_conv_rel.I.sum}. Therefore \(|g_1| + \ldots + |g_n| \in I\) by Proposition \ref{prop.cre-id_gen} and definition of $ \cre $-ideal. Now from \(-|g_i| \leq g_i \leq |g_i|\) it follows that
        \[-(|g_1| + \ldots + |g_n|) \leq b \leq |g_1| + \ldots + |g_n|\]
hence \(b \in I\) by  Lemma \ref{lem.prop_prec-id.l-id}. 
\end{proof}

\begin{lemma} \label{lem.prec-cl-is-ind-nucleus}
        Let  \(\cre\) be a convexity relation on $ G $. The map
    \begin{align*}
	    \langle - \rangle_\cre : \ell\textnormal{-Id}(G) &\lra \ell\textnormal{-Id}(G)  \\ 
    I &\longmapsto \langle I \rangle_{\cre}
    \end{align*}
is an inductive nucleus.  Moreover, $ \langle - \rangle_{\cre} $ is a dense nucleus if and only if $ \cre $ is a dense convexity relation.
\end{lemma}
\begin{proof}
    Clearly $ \langle - \rangle_{\cre} $ satisfies  (N1) and  (N2). That $ \langle - \rangle_{\cre} $ satisfies (N3) follows from  Corollary \ref{prop.prec_id_gen.id_gen-intersect} noting that if $ I, J \subseteq G $ are $ \ell $-ideals, then $  \langle |I| \wedge |J| \rangle_{\cre} = \langle I \cap J \rangle_{\cre}$.  Further, by Lemma \ref{lem.compact-prec-ideals}, we see that for \(I \subseteq G\) an \(\ell\)-ideal:
    \[\sum_{a \in I} \langle a \rangle_\cre \subseteq \sum_{a \in \langle I \rangle_\cre} \langle a \rangle_\cre = \langle I \rangle_\cre.\]
Since $ \langle \langle a \rangle  \rangle_\cre = \langle a \rangle_{\cre} $ by Remark \ref{rem.prin_prec_prin_id}, in order to show \(\langle - \rangle_\cre\) is inductive we only need to show the reverse inclusion. Thus, let \(b \in \langle I \rangle_\cre\), so that there exists \(a \in I\) such that \(|a| \cre |b|\). Hence, \(b \in \langle a \rangle_\cre \subseteq \sum_{a \in I} \langle a \rangle_\cre\), as required. The moreover part is immediate by the equivalence (i) $ \Leftrightarrow $ (v) in Lemma \ref{lem.prop_prec-id.dense}.
\end{proof}

\begin{corollary}\label{cor.cre-id_alg_frm}
  Let  \(\cre\) be a convexity relation on an $ \ell $-group $ G $. The set $ \cre $\emph{-Id}$(G)$ of $ \cre $-ideals of $ G $ is an algebraic frame with FIP whose compact elements are exactly the principal $ \cre $-ideals.
\end{corollary}

\begin{proof}
	Immediate from \cite[Lemma 4.2]{mart/zenk.when_alg_is_reg}, Lemma \ref{lem.prec-cl-is-ind-nucleus} and Remark \ref{rem.prin_prec_prin_id}.
\end{proof}

\begin{lemma}\label{lem.conv_rel_from_nucl}
	 Let  \(j : \ell\textnormal{-Id}(G) \lra \ell\textnormal{-Id}(G)\) be a nucleus. The binary relation \(\cre_j\) defined for \(a,b \in G^+\) by
        \[a \cre_j b \overset{\emph{def}}{\iff} b \in j(\langle a \rangle)\]
is a convexity relation on \(G\). Further, $ j $ is dense if and only if $ \cre_j $ is dense.
\end{lemma}

\begin{proof}
	Let \(a,b,c \in G^+\).

	(C1) As \(a \in \langle a \rangle \subseteq j(\langle a \rangle)\), then \(a \cre_j a\).

	(C2) Let \(a \cre_j b \cre_j c\). Then \(\langle b \rangle \subseteq j(\langle a \rangle)\) and so \(c \in j(\langle b \rangle) \subseteq j(j(\langle a \rangle)) = j(\langle a \rangle)\), hence \(a \cre_j c\).

	(C3) Let \(a \cre_j b\), so that 
        \[b + c \in j(\langle a \rangle) + \langle c \rangle \subseteq j(\langle a \rangle) + j(\langle c \rangle).\]
As \(\langle a \rangle, \langle c \rangle \subseteq \langle a + c \rangle\), then \(j(\langle a \rangle) + j(\langle c \rangle) \subseteq j(\langle a + c \rangle)\), and so \(b + c \in j(\langle a + c\rangle)\). In particular, \(a + c \cre_j b + c\).

        (C4) Let \(a \cre_j b\). By convexity, it is clear that:
        \[b \wedge c \in j(\langle a \rangle) \cap \langle c \rangle \subseteq j(\langle a \rangle) \cap j(\langle c \rangle) = j(\langle a \rangle \cap \langle c \rangle) = j(\langle a \wedge c\rangle).\]

        (C5) Clear from \(2a \in \langle a \rangle \subseteq j(\langle a \rangle)\).

	(C6) Clear from  \(0 \in j(\langle a \rangle)\).
	 
	\noindent The last statement is straightforward by the definition of dense nucleus and dense convexity relation.
\end{proof}

\begin{remark}
		 Let  \(j : \ell\textnormal{-Id}(G) \lra \ell\textnormal{-Id}(G)\) be a nucleus. Then $ \langle - \rangle_{\cre_j} : \ell\textnormal{-Id}(G) \lra \ell\textnormal{-Id}(G) $ is an inductive nucleus by Lemmas \ref{lem.prec-cl-is-ind-nucleus} and \ref{lem.conv_rel_from_nucl}. Now if $ I \in \ell\text{-Id}(G) $, then \[
		 \langle I \rangle_{\cre_j}= \sum_{a \in I} \langle a \rangle_{\cre_j} =\sum_{a \in I} j(\langle a \rangle ), 
		 \] where the first equality is by the fact that $ \langle - \rangle_{\cre_j} $ is an inductive nucleus and the second is by Proposition \ref{prop.cre-id_gen} \ref{prop.cre-id_gen.a} and by definition of $ \cre_j $. In particular, $ \langle - \rangle_{\cre_j} $ is exactly what is known as the \textit{inductivization} of $ j $ \cite[Theorem 4.12]{mart/zenk.when_alg_is_reg}. 
\end{remark}

\begin{theorem}\label{thm.ind-nuclei-arise-from-conv-rels}
 Define
    \[
         \textnormal{IndNuc}(G) :=  \{ j : \ell\textnormal{-Id}(G) \lra \ell\textnormal{-Id}(G) \ | \ j \text{ is an inductive nucleus}\} 
    \] 
   and \[
   \textnormal{ConvRel}(G) :=  \{\cre\  \subseteq G^+ \times G^+ \ |  \cre \text{is a convexity relation}\}
   .\] The map \(\cre_{(-)} : \textnormal{IndNuc}(G) \lra \textnormal{ConvRel}(G)\) arising from \emph{Lemma \ref{lem.conv_rel_from_nucl}} is a bijection with inverse  \(\cre \hspace{1mm} \mapsto \langle - \rangle_\cre\), which restricts to a bijection  between dense inductive nuclei and dense convexity relations.
Further, if we order \(\textnormal{IndNuc}(G)\) by the relation
        \[j \leq j' \overset{\emph{def}}{\iff} \forall I \in \ell\textnormal{-Id}(G) : j(I) \subseteq j'(I)\]
and \(\textnormal{ConvRel}(G)\) by inclusion, then \(\cre_{(-)}\) is an order isomorphism.
\end{theorem}
\begin{proof}
The stated maps are well-defined by  Lemmas \ref{lem.prec-cl-is-ind-nucleus} and \ref{lem.conv_rel_from_nucl}. Next, let \(j \in \textnormal{IndNuc}(G)\) and note that for \(I \in \ell\textnormal{-Id}(G)\) and \(a \in G\) we have
    \[
    a \in \langle I \rangle_{\cre_j} \iff  \exists b \in I : |b| \cre_j |a| \iff  \exists b \in I : a \in j(\langle b \rangle).
    \] Therefore to prove $ \langle I \rangle_{\cre_j} = j(I) $ it suffices to show that $ a \in j(I) $ if and only if there exists $ b \in I $ with $ a \in j(\langle b \rangle ) $. One implication is clear, so suppose that $ a \in j(I) = \sum_{b \in I}j(\langle b \rangle )$. Then there exist $ b_1, \ldots, b_n \in I $ with $ a \in \sum_{i=1}^{n}j(\langle b_i \rangle ) $. Let $ b := \sum_{i=1}^n|b_i| $. Since $ \langle b_i \rangle \subseteq \langle b \rangle  $, it follows that $ j(\langle b_i \rangle) \subseteq j(\langle b \rangle) $, and so $ a \in  \sum_{i=1}^{n}j(\langle b_i \rangle ) \subseteq j(\langle b \rangle ) $.

       Now let \(\cre\  \in \textnormal{ConvRel}(G)\) and \(a,b \in G^+\). Then:
    \[a \cre_{\langle - \rangle_\cre} b \iff b \in \langle a \rangle_{\cre} \iff a \cre b.\]
Hence \(\cre_{(-)}\) is a bijection with inverse \(\cre \hspace{1mm} \mapsto \langle - \rangle_\cre\). Finally, we show that both maps are monotone. First, let \(j,j' \in \textnormal{IndNuc}(G)\) with \(j \leq j'\). We see for \(a,b \in G^+\) that:
    \[a \cre_j b \implies b \in j(\langle a \rangle) \subseteq j'(\langle a \rangle) \implies a \cre_{j'} b.\]
Now let \(\cre,\cre' \ \in \textnormal{ConvRel}(G)\) with \(\cre \ \subseteq\ \cre'\). We see for \(I \in \ell\textnormal{-Id}(G)\) and \(a \in G\) that:
\[
a \in \langle I \rangle_\cre \implies (\exists b \in I)(|b| \cre |a|) \implies (\exists b \in I)(|b| \cre' |a|)  \implies  a \in \langle I \rangle_{\cre'}. \qedhere
\] 
\end{proof}

We conclude by pointing out how the patching condition for a convexity relation relates to the localic notion  of flatness:

\begin{remark}\label{rem.flat}
Let $ j: L \lra L $ be a  nucleus on a frame $ L $.   In \cite[90]{johnstone.stone_spaces}, Johnstone defines  $ jL $  as a \emph{flat sublocale of $ L $} if $ jL $ is closed under all finite joins of $ L $ (including the empty join). Equivalently, $ j $ is a morphism of bounded lattices, hence in particular $ j $ is a dense nucleus. 	It follows from Theorem \ref{thm.ind-nuclei-arise-from-conv-rels} and Theorem \ref{thm.patch_sum.two_id_sum} that for an $ \ell $-group $ G $:
\begin{enumerate}[\normalfont(i)]
\item If $ j: \ell\text{-Id}(G) \lra \ell\text{-Id}(G) $ is a dense inductive nucleus, then $ j \ell\text{-Id}(G)$ is a flat sublocale if and only if its corresponding  convexity relation $ \cre_j $ has patching.
\item If $ \cre $ is a dense convexity relation, then $ \cre $ has patching if and only if $ \cre$-Id$(G) $ is a flat sublocale of $ \ell\text{-Id}(G) $. 
\end{enumerate}
\end{remark}

\section{Convexity relations and spectra}\label{sec.spec}

The relationship between convexity relations on $ G $ and proconstructible subsets of $ \ell\text{-Spec}(G) $ presented in this section  closely follows the correspondence developed in \cite[Section 2]{prestel/schmid.ex_closed_dom_rad_rel} and \cite[Section 4]{prestel/schwartz.mod_th_rcr} between radical relations on a ring $ A $ and proconstructible subsets of its Zariski spectrum $ \text{Spec}(A) $. In particular, the construction of a convexity relation from a subset $ X \subseteq \ell\text{-Spec}(G) $ (Definition \ref{def.conv_rel_from_subset} and Proposition \ref{prop.conv_rel_from_subset}) and the definition of the $ \ell $-spectrum of a convexity relation (Definition \ref{def.spec_of_conv_rel}) is  borrowed \textit{verbatim} from the theory of radical relations on rings.

Some results in this section can be obtained as corollaries of the description of convexity relations via inductive nuclei from Theorem \ref{thm.ind-nuclei-arise-from-conv-rels} together with the results in  \cite[Sections 3 and 4]{mart_frames} about nuclei induced by primes on algebraic frames. We chose to give a self-contained treatment of this topic independent of the results on inductive nuclei in order to highlight how the algebraic properties of convexity relations and $ \cre $-ideals from Sections \ref{sec.conv} and \ref{sec.id} directly interact with the topology on $ \ell\text{-Spec}(G) $. This is particularly evidenced in the Nullstellensatz for $ \cre $-ideals (Theorem \ref{thm.nulls}), as well as in the analysis of the topological and sheaf-theoretical content of the patching condition carried out from  page \pageref{thm.patching_equiv_largest_prec-id} to the end of the section.

\begin{definition}\label{def.conv_rel_from_subset}
		Let $ X \subseteq \ell\text{-Spec}(G) $ be a non-empty subset. Define  the binary relation $ \cre_X \ \subseteq  G^+ \times G^+ $ by:
        \[a \cre_X b \overset{\text{def}}{\iff} V(a) \cap X \subseteq V(b) \cap X \iff X \subseteq D(a)\cup V(b).\]
\end{definition}

Note that $ \cre_{\ell\text{-Spec}(G)}  $ is the standard convexity relation $ \cre^{\text{st}} $ by the Nullstellensatz for $ \ell $-ideals. If $ \text{Reg}(G)\subseteq \ell\text{-Spec}(G) $ is the set of regular $ \ell $-ideals of $ G $, then also $ \cre_{\text{Reg}(G)} \ = \ \cre^{\text{st}} $; see Example \ref{ex.reg} below.

\begin{proposition}\label{prop.conv_rel_from_subset}
	Let $ X \subseteq \ell\emph{-Spec}(G) $ be a non-empty subset. Then the binary relation $ \cre_X \ \subseteq  G^+ \times G^+$ in \emph{Definition \ref{def.conv_rel_from_subset}} is a convexity relation on  $ G $. Moreover, if $ X $ is proconstructible, then the following are equivalent: 
    \begin{enumerate}[\normalfont(i), ref=\ref{prop.conv_rel_from_subset}]
		\item 	$ \cre_X $ is a dense convexity relation.
		\item $ \ell\emph{-Spec}(G)^{\emph{min}}\subseteq X $.
		\item $ X $ is dense in $ \ell\emph{-Spec}(G) $.
    \end{enumerate}
\end{proposition}

\begin{proof}
	It is first checked that $ \cre_X $  satisfies all the axioms (C1) - (C6). Let $ a, b, c \in G^+ $.

	(C1) ,  (C2) \& (C5). Clear.

	(C3). Suppose that \(a \cre_X b\). Let $ \mathfrak{p}\in X $ and notice that \(0 \leq a,c \leq a + c\). It follows that  $ a+c \in \mathfrak{p} $ implies $ b+c \in \mathfrak{p} $, therefore  \(a + c \cre_X b + c\).

	(C4). Suppose that \(a \cre_X b\). In particular, 
            \[V(a \wedge c) \cap X = (V(a) \cap X) \cup (V(c) \cap X) \subseteq (V(b) \cap X) \cup (V(c) \cap X) = V(b \wedge c) \cap X,\]
        and so \(a \wedge c\cre_X b \wedge c\).

	(C6). Recall that $  V(0) = \ell\text{-Spec}(G) $. Hence, \(V(a) \cap X \subseteq X = V(0) \cap X\), and so \(a \cre_X 0\).

Now consider the items in the second part of the statement. The  equivalence (ii) $ \Leftrightarrow $  (iii) holds by \cite[Corollary 4.4.6, items (ii) and (iii)]{dickmann/schwartz/tressl.specbook}, so it remains to show that  $ \cre_X $ is a dense convexity relation if and only if $ X $ is dense in  $ \ell\text{-Spec}(G)$. 

Suppose first $ \cre_X $ is dense and pick any  \(a \in G^+\) such that \(X \subseteq V(a)\). Then \( V(0) \cap X =  \ell\text{-Spec}(G) \cap X = X  \subseteq V(a) \cap X\), and so \(0 \cre_X a\). By assumption, \(a = 0\), and therefore the only basic closed set containing \(X\) is \(V(0)= \ell\text{-Spec}(G)\). In particular, \(\overline{X} = \ell\text{-Spec}(G)\). 

 Conversely, suppose that $ X $ is dense and let $ a \in G^+ $ be such that \(0 \cre_X a\), so \(V(0) \cap X \subseteq V(a) \cap X\). Now \(V(0) \cap X = X\) implies \( X \subseteq V(a)\), therefore
            \[\langle a \rangle\overset{(1)}{=}\bigcap V(a)\subseteq  \bigcap X \overset{(2)}{=} \{ 0 \}  ,\]
         where $ (1) $ follows by the Nullstellensatz for \(\ell\)-ideals and $ (2) $ by assumption and Corollary \ref{cor.dense_inter_zero}. In particular, \(a = 0\). \qedhere
\end{proof}

The next lemma shows that $ X $ can always be taken to be proconstructible in Definition \ref{def.conv_rel_from_subset}:

\begin{lemma}\label{lem.conv-rel-from-subset-vs-procon}
    Let  \(X \subseteq \ell\emph{-Spec}(G)\) be a non-empty subset and \(a,b \in G\). Then:
    \[V(a) \cap X \subseteq V(b) \cap X \iff V(a) \cap \overline{X}^{\textnormal{con}} \subseteq V(b) \cap \overline{X}^{\textnormal{con}}.\]
    In particular, $ \cre_X \ =\ \cre_{\overline{X}^{\emph{con}}} \ = \ \cre_{\overline{X}^{\emph{con}}\cup \{ G \} }$.
\end{lemma}
\begin{proof}
    Suppose first that \(V(a) \cap X \subseteq V(b) \cap X\) and let \(\mathfrak{p} \in V(a) \cap \overline{X}^{\text{con}}\). By definition, \(a \in \mathfrak{p}\) and for all \(g,h \in G\) with \(\mathfrak{p} \in D(g) \cap V(h)\), we have \(D(g) \cap V(h) \cap X \neq \emptyset\). Hence, if \(\mathfrak{p} \notin V(b) \cap \overline{X}^{\text{con}}\), then as \(\mathfrak{p} \in \overline{X}^{\textnormal{con}}\), it follows that \(\mathfrak{p} \in D(b) \cap V(a)\). However, we see then that
    \[\emptyset \neq D(b) \cap V(a) \cap X \subseteq D(b) \cap V(b) \cap X = \emptyset,\]
    therefore \(\mathfrak{p} \in V(b) \cap \overline{X}^{\text{con}}\).

    Suppose now that \(V(a) \cap \overline{X}^{\text{con}} \subseteq V(b) \cap \overline{X}^{\text{con}}\) and let \(\mathfrak{p} \in V(a) \cap X\). It is immediate that \(V(a) \cap X \subseteq V(a) \cap \overline{X}^{\text{con}} \subseteq V(b) \cap \overline{X}^{\text{con}}\), and so we see that \(\mathfrak{p} \in (V(b) \cap \overline{X}^{\text{con}}) \cap X = V(b) \cap X\), as required.
\end{proof}

\begin{example}\label{ex.reg}
	An $ \ell $-ideal $ I \subseteq G $ is \textit{regular} if there exists $ g \in G $ such that $ I $ is maximal among $ \ell $-ideals not containing $ g $ \cite[Definition 10.1]{darnel.theory_of_l-groups}; in this case $ I $ is called a \textit{value of $ g $}. If an $ \ell $-ideal $ I \subseteq G $ is regular and a value of some $ g \in G $, then $ I  $ is prime \cite[Corollary 10.4]{darnel.theory_of_l-groups}, hence $ I \in D(g)^{\text{max}} $. Conversely, for any $ g \in G $, every $ \mathfrak{p} \in D(g)^{\text{max}} $ is a value of $ g $ by Zorn's lemma and the fact that regular values are prime. By the equivalence (i) $ \Leftrightarrow $ (iii) in 	\cite[Corollary \(4.5.17\)]{dickmann/schwartz/tressl.specbook} this shows that the set $ \text{Reg}(G) \cup \{ G \}  $ of regular $ \ell $-ideals of $ G $ together with $ G $ is exactly the set of locally closed points of $ \ell\text{-Spec}(G) $. Hence $ \overline{\text{Reg}(G)\cup \{ G \}}^{\text{con}}= \overline{\text{Reg}}^{\text{con}} \cup \{ G \}  = \ell\text{-Spec}(G) $ for any non-trivial $ \ell $-group $ G $ by the last statement in \cite[Corollary 4.5.17]{dickmann/schwartz/tressl.specbook}, and thus  $ \cre_{\text{Reg}(G)} \ = \  \cre_{\ell\text{-Spec}(G)} \ =\  \cre^{\text{st}}$ by Lemma \ref{lem.conv-rel-from-subset-vs-procon}.
\end{example}

Hence proconstructible subsets of $ \ell\text{-Spec}(G) $ yield convexity relations on $ G $.  Conversely, convexity relations define proconstructible subsets of $ \ell\text{-Spec}(G)$:

\begin{definition}\label{def.spec_of_conv_rel}
    Let \(\cre\) be a convexity relation on $ G $. The \textit{$ \ell $-spectrum of $ \cre $} is defined as:
    \[\ell\text{-Spec}(G,\cre) \coloneqq \bigcap_{a \cre b} (D(a) \cup V(b)).\]
\end{definition}

\begin{lemma} \label{lem.conv-spec-props}
    Let \(\cre\) be a convexity relation on $ G $. Then:
    \begin{enumerate}[\normalfont(i), ref=\ref{lem.conv-spec-props} (\roman*)]
        \item\label{lem.conv-spec-props.conv-spec-is-procon} \(\ell\emph{-Spec}(G,\cre)\) is proconstructible in $ \ell\emph{-Spec}(G) $.

        \item\label{lem.conv-spec-props.conv-spec-contains-orig-space} If \(\cre\  =\  \cre_X\) for a proconstructible \(X \subseteq \ell\emph{-Spec}(G)\), then \(X \subseteq \ell\emph{-Spec}(G,\cre)\).

        \item\label{lem.conv-spec-props.conv-spec-is-prec-ideals} Let \(\mathfrak{p} \in \ell\emph{-Spec}(G)\). Then, \(\mathfrak{p} \in \ell\emph{-Spec}(G,\cre)\) if and only if \(\mathfrak{p}\) is a \(\cre\)-ideal.
    \end{enumerate}
\end{lemma}
\begin{proof}
    (i). Immediate, as \(\ell\text{-Spec}(G,\cre)\) is an intersection of proconstructible sets.

    (ii). Let \(X \subseteq \ell\text{-Spec}(G)\) be proconstructible such that \(\cre \ =\  \cre_X\). We remark that, for \(a,b \in G^+\):
    \[a \cre b \iff a \cre_X b \iff V(a) \cap X \subseteq V(b) \cap X \iff X \subseteq D(a) \cup V(b).\]
Thus, it follows that:
    \begin{align*}
        X \subseteq &\  \bigcap \{D(a) \cup V(b) \ | \ a,b \in G^+, \ X \subseteq D(a) \cup V(b)\} \\
        = & \ \bigcap \{D(a) \cup V(b) \ | \ a,b \in G^+, \ a \cre b\} \\
        = & \ \ell\text{-Spec}(G,\cre).
    \end{align*} 

    (iii). Let \(\mathfrak{p} \in \ell\text{-Spec}(G,\cre)\), and \(a,b \in G^+\). Suppose that $ a \in \mathfrak{p}  $ and $ a \cre b $. Then $ \mathfrak{p}\in V(a) \cap (D(a)\cup V(b))  $, and so $ b \in \mathfrak{p} $.    Hence, \(\mathfrak{p}\) is a \(\cre\)-ideal. For the other inclusion, let \(\mathfrak{p}\) be a prime \(\cre\)-ideal, and \(a,b \in G^+\) with \(a \cre b\). We see that:
    \[\mathfrak{p} \notin D(a) \implies a \in \mathfrak{p} \implies b \in \mathfrak{p} \implies \mathfrak{p} \in V(b).\]
Thus, \(\mathfrak{p} \in \bigcap_{a \cre b} (D(a) \cup V(b)) = \ell\text{-Spec}(G,\cre)\), as required.
\end{proof}

Since $ \cre^{\text{st}} $-ideals coincide with $ \ell $-ideals by Lemma \ref{lem.prop_prec-id.l-id_st}, it follows from Lemma \ref{lem.conv-spec-props.conv-spec-is-prec-ideals} that $ \ell\text{-Spec}(G, \cre^{\text{st}})  = \ell\text{-Spec}(G)$. We now present a direct computation of the spectrum of the polar relation,  followed by a topological description of $ \ell\text{-Spec}(G, \cre_X) $ for any non-empty $X \subseteq \ell\text{-Spec}(G)  $.

\begin{example} \label{ex.polar-cre-spectrum}
     We claim \( \ell\textnormal{-Spec}(G,\cre^{\perp}) = \overline{\ell\textnormal{-Spec}(G)^{\min}}^{\textnormal{con}} \cup \{G\} \).   For the right-to-left inclusion, let  \(a,b \in G^+\) be such that \(a \cre^{\perp} b\). In particular, \(a^{\perp} \subseteq b^{\perp}\), and so by \cite[Theorem 1.2.11]{anderson.feil/lat_ord_pg}, we have for \(\mathfrak{p} \in \ell\textnormal{-Spec}(G)^{\min}\):
    \[b \notin \mathfrak{p} \implies b^{\perp} \subseteq \mathfrak{p} \implies a^{\perp} \subseteq \mathfrak{p} \implies a \notin \mathfrak{p}.\]
Therefore, \(\ell\textnormal{-Spec}(G)^{\min} \subseteq D(a) \cup V(b)\), and so \(\ell\textnormal{-Spec}(G)^{\min} \subseteq \ell\textnormal{-Spec}(G,\cre^{\perp})\). As \(\ell\textnormal{-Spec}(G,\cre^{\perp})\) is proconstructible, then \(X:=\overline{\ell\textnormal{-Spec}(G)^{\min}}^{\textnormal{con}}\subseteq \ell\textnormal{-Spec}(G,\cre^{\perp})\). 
For the other inclusion, let \(\mathfrak{p} \in \ell\textnormal{-Spec}(G,\cre^{\perp})\) with  $ \mathfrak{p} \neq G $.  Assume for contradiction that $ \mathfrak{p}\notin X $, so that $ \mathfrak{p} $ has a constructible neighbourhood avoiding $ X $. Suppose first that there exists $ h\in G^+ $ with $ \mathfrak{p} \in \ell\text{-Spec}(G) \cap V(h) $ and $ \ell\text{-Spec}(G) \cap V(h) \cap X = \emptyset $. Then $ V(h)\cap X = \emptyset $, so $ h \cre_X a $ for all $ a \in G^+ $. Since $ X  $ is dense in $ \ell\text{-Spec}(G) $, it follows from Lemma \ref{lem.prop_conv_rel.II} that $ h \cre^{\perp} a $ for all $ a \in G^+ $ and thus $ \mathfrak{p} = G $, a contradiction. Suppose now that there exist $ g, h \in G^+ $ with  \(\mathfrak{p} \in D(g) \cap V(h)\) and \(D(g) \cap V(h) \cap X = \emptyset\), hence $ V(h) \cap X \subseteq V(g) \cap X $ and thus $ h \cre_X g $. Since $ X  $ is dense in $ \ell\text{-Spec}(G) $, it follows from Lemma \ref{lem.prop_conv_rel.II} that $ h \cre^{\perp} g $. Now it follows from $ \mathfrak{p} \in \ell\textnormal{-Spec}(G,\cre^{\perp}) $ and $ h \in \mathfrak{p} $ that $ g \in \mathfrak{p} $, a contradiction.
\end{example}

\begin{remark}
The set $ \ell\text{-Spec}(G,\cre^{\perp}) $ is exactly the set of prime $ d $-ideals of $ G $ by  Lemmas \ref{lem.prop_prec-id.polar_imples_prec_perp} and \ref{lem.conv-spec-props.conv-spec-is-prec-ideals}; hence   $ \ell\text{-Spec}(G,\cre^{\perp})  = \text{Spec}_d(G) \cup  \{ G \}  $ in the notation of \cite{semi}. In particular, the description of $ \ell\textnormal{-Spec}(G,\cre^{\perp})  $ given in Example \ref{ex.polar-cre-spectrum} also follows from the description of prime $ d  $-elements in an algebraic frame with FIP given in \cite[Theorem 2.4]{mart_frames}.
\end{remark}

\begin{lemma} \label{lem.conv-spec-of-procon-set}
    Let \(G\) be an \(\ell\)-group, and \(\emptyset \neq X \subseteq \ell\textnormal{-Spec}(G)\) be proconstructible. Then \[
    \ell\textnormal{-Spec}(G,\cre_X) = X \cup \{G\}.
    \]  
\end{lemma}

\begin{proof}
    By Lemma \ref{lem.conv-spec-props.conv-spec-contains-orig-space}, it is immediate that \(X \cup \{G\} \subseteq \ell\text{-Spec}(G,\cre_X)\). For the other inclusion, let \(\mathfrak{p}\) be a prime \(\cre_X\)-ideal, and assume that \(\mathfrak{p} \neq G\). We claim that \(\mathfrak{p} \in X\). If not, assume without loss of generality that there exist $ g, h \in G^+ $ with  \(\mathfrak{p} \in D(g) \cap V(h)\) and \(D(g) \cap V(h) \cap X = \emptyset\), cf. the proof in Example \ref{ex.polar-cre-spectrum}.  In particular, we have:
    \[D(g) \cap V(h) \cap X = \emptyset \implies V(h) \cap X \subseteq V(g) \cap X \implies h \cre_X g.\]
Thus, as \(h \in \mathfrak{p}\), then \(g \in \mathfrak{p}\). This is a contradiction, and so \(\mathfrak{p} \in X\), as required.
\end{proof}

\begin{corollary}\label{cor.cre_X_con_pimple}
Let $ X \subseteq \ell\textnormal{-Spec}(G) $ be any set. Then $ \ell\textnormal{-Spec}(G, \cre_{X}) = \overline{X}^{\textnormal{con}}\cup \{ G \}  $.
\end{corollary}

\begin{proof}
Combine Lemmas \ref{lem.conv-rel-from-subset-vs-procon} and \ref{lem.conv-spec-of-procon-set}.
\end{proof}

\begin{example}\label{ex.abstract}
		Let $ G $ be an $ \ell $-subgroup of functions $ X \lra N $ from a non-empty set $ X $ to an $ o $-group $ N $. For each $ x \in X $, let $ \widetilde{x} := \text{ker}(\text{ev}_x)$, where $ \text{ev}_x : G \lra N $ is the evaluation map at $ x $. Then $ \widetilde{X} := \{ \widetilde{x} \mid x \in X \} \subseteq \ell\text{-Spec}(G) $. Note that for all $ f, g \in G^+ $:
		\begin{align*}
			\{ f=0 \} \subseteq \{ g=0 \} &\iff \forall x \in X (f(x) =0 \Ra g(x)=0) 	 \\
		&\iff \forall x \in X (f \in \widetilde{x} \Ra g \in \widetilde{x})\\
		&\iff V(f) \cap \widetilde{X} \subseteq V(g) \cap \widetilde{X}
		\end{align*}
Therefore $ \cre_z \ = \ \cre_{\widetilde{X}}$ and thus $ \ell\text{-Spec}(G, \cre_z) = \overline{\widetilde{X}}^{\text{con}} \cup \{ G \}   $ by Corollary \ref{cor.cre_X_con_pimple}, where $ \cre_z $ is the convexity relation on $ G $ from Definition \ref{def.z-conv_rel}. Let now $ X $ be a Tychonoff space. Then \[
\widetilde{X}  \subseteq \text{Spec}(C(X)) \subseteq \ell\text{-Spec}(C(X))
\] and the Zariski spectrum $ \text{Spec}(C(X)) $ of the ring $ C(X) $ is proconstructible in the $ \ell $-spectrum of the $\ell$-group $ C(X) $ \cite[p. 532]{dickmann/schwartz/tressl.specbook}. In particular, the constructible closures of $ \widetilde{X} $ in $ \text{Spec}(C(X)) $ and in $ \ell\text{-Spec}(C(X)) $ agree. It follows from this and \cite[Theorem 3.2]{schwartz.rings_of_cts_functions_as_rcrs} that \[
\ell\text{-Spec}(C(X), \cre_z) =\overline{\widetilde{X}}^{\text{con}} \cup \{ G \} = z\text{-Spec}(C(X)) \cup \{ G \},
\] where $ z\text{-Spec}(C(X)) $ is the $ z $\textit{-spectrum of $ C(X) $}, that is, the space of prime $ z $-ideals of $ C(X) $.		
\end{example}

The next result, a separation theorem for $ \cre $-ideals, is the cornerstone of all the topological results which follow in this section.   This should be compared with the classical separation theorems for prime ideals in bounded distributive lattices and rings, cf. \cite[12.1.10 (d)]{dickmann/schwartz/tressl.specbook}.  The proof of this separation theorem for $ \cre $-ideals follows the same proof strategy of  \cite[Lemma 2.4]{prestel/schmid.ex_closed_dom_rad_rel}:

\begin{theorem}\label{thm.sepa}
	Let $ \cre $ be a convexity relation on $ G $. Let also \(\mathfrak{F} \subseteq G\) be a filter in the lattice $ (G, \leq) $, and \(I \subseteq G\) a \(\cre\)-ideal with \(I \cap \mathfrak{F} = \emptyset\). Then, there exists \(\mathfrak{p} \subseteq G\) maximal with the property that it is a \(\cre\)-ideal such that \(I \subseteq \mathfrak{p}\) and \(\mathfrak{p} \cap \mathfrak{F} = \emptyset\). Further, \(\mathfrak{p}\) is prime.
\end{theorem}
\begin{proof}
    Let \(S := \{J \subseteq G \ | \ J \text{ is a} \cre\text{-ideal}, \ J \cap \mathfrak{F} = \emptyset, \ I \subseteq J\}\) be ordered by \(\subseteq\). By assumption, \(S \neq \emptyset\), therefore  by Zorn's Lemma there exists a maximal element \(\mathfrak{p} \in S\). We claim \(\mathfrak{p}\) is prime. If not, then let \(a,b \in G^+\) such that \(a \wedge b \in \mathfrak{p}\) and \(a,b \notin \mathfrak{p}\). We define:
    \[
    \mathfrak{p}_a \coloneqq  \langle\mathfrak{p} + \langle a \rangle\rangle_{\cre} \ \text{ and } \         \mathfrak{p}_b \coloneqq  \langle\mathfrak{p} + \langle b\rangle\rangle_{\cre}.
    \] 
     The sets \(\mathfrak{p}_a,\mathfrak{p}_b\) are \(\cre\)-ideals with \(I \subseteq \mathfrak{p} \subsetneq \mathfrak{p}_a,\mathfrak{p}_b\). Hence, by maximality of \(\mathfrak{p}\), there exist \(f_a \in \mathfrak{p}_a \cap \mathfrak{F}\) and \(f_b \in \mathfrak{p}_b \cap \mathfrak{F}\). Then $|f_a| \in \mathfrak{p}_a \cap \mathfrak{F}$ and $|f_b| \in \mathfrak{p}_b\cap \mathfrak{F}$ since $\mathfrak{p}_a$ and $\mathfrak{p}_b$ are $\ell$-subgroups and $\mathfrak{F}$ is upwards closed, therefore
    \[|f_a| \wedge |f_b| \in \mathfrak{p}_a \cap \mathfrak{p}_b \cap \mathfrak{F}\]
since $\mathfrak{p}_a$ and $\mathfrak{p}_b$ are convex (Lemma \ref{lem.prop_prec-id.l-id}) and $\mathfrak{F}$ is downwards directed.
    We claim that \(\mathfrak{p}_a \cap \mathfrak{p}_b \subseteq \mathfrak{p}\), which yields together with the above that $\mathfrak{p} \cap \mathfrak{F} \neq \emptyset$, contradicting $\mathfrak{p} \in S$ and  so finishing the proof. 

    Hence, let \(g \in \mathfrak{p}_a \cap \mathfrak{p}_b\). In particular, by Proposition \ref{prop.cre-id_gen} \ref{prop.cre-id_gen.H}, there exist \(h_{a} \in \mathfrak{p} + \langle a \rangle\) and \(h_{b} \in \mathfrak{p} + \langle b \rangle\) such that $ |h_a|, |h_b| \cre |g| $. Since $\langle a \rangle \subseteq \langle a \rangle_{\cre}$ by Lemma \ref{lem.prop_prec-id.l-id},  there exist $p_{a} \in \mathfrak{p}$ and $g_{a} \in \langle a \rangle_{\cre}$ such that $h_{a} = p_{a} + g_{a}$. Then $ a \cre |g_a| $ by Proposition \ref{prop.cre-id_gen} \ref{prop.cre-id_gen.a} and thus
\[
	|p_a| + a \overset{\text{(C3)}}{\cre} |p_{a}| + |g_{a}| \overset{\textnormal{\ref{lem.prop_conv_rel.I.leq}}}{\cre} |h_a| \cre |g|
\] 
The same argument shows that there exists $p_b \in \mathfrak{p}$ with $|p_b| + b \cre |g|$. Let $p:= |p_a| \vee |p_b| \in \mathfrak{p}$. Then $p +a, p+b \cre |g|$ by Lemma \ref{lem.prop_conv_rel.I.leq} and (C2), therefore \[p+(a\wedge b) = (p+a) \wedge (p+b) \cre |g| \wedge |g| = |g|\] by Lemma \ref{lem.prop_conv_rel.I.meet}. Since $p \in \mathfrak{p}$ by construction  and $a \wedge b \in \mathfrak{p}$ by assumption, it follows that $g \in \mathfrak{p}$ since $\mathfrak{p}$ is a $\cre$-ideal, as required.
\end{proof}

\begin{theorem}[Nullstellensatz for \(\cre\)-Ideals]\label{thm.nulls}
Let $ \cre $ be a convexity relation on $  G$ and $ S\subseteq G $ be a non-empty subset. Then
    \[\langle S \rangle_{\cre} = \bigcap V_\cre(S)\]
where \(V_\cre(S) \coloneqq V(S) \cap \ell\textnormal{-Spec}(G,\cre)\). In particular, every $ \cre $-ideal is the intersection of all prime $ \cre $-ideals which contain it.
\end{theorem}
\begin{proof}
The left-to-right inclusion is clear by definition of $ \langle S \rangle_{\cre} $ and Lemma \ref{lem.conv-spec-props.conv-spec-is-prec-ideals}. For the other inclusion, let $ a \in G $ be such that \(a \notin \langle S \rangle_{\cre}\). Since  \(\langle S \rangle_{\cre}\) is an \(\ell\)-ideal by Lemma \ref{lem.prop_prec-id.l-id}, it follows that \(\langle S \rangle_{\cre} \cap |a|^{\uparrow} = \emptyset\), where $ |a|^{\uparrow }:= \{ b \in G \mid |a| \leq b \}  $. By Theorem \ref{thm.sepa}, there exists \(\mathfrak{p} \in \ell\textnormal{-Spec}(G,\cre)\)  such that \(\langle S \rangle_{\cre} \subseteq \mathfrak{p}\) and \(\mathfrak{p} \cap |a|^{\uparrow } = \emptyset\). In particular, $ a \notin\mathfrak{p} $, therefore \(a \notin \bigcap V_\cre(S)\) and so we have equality.
\end{proof}

We now use the Nullstellensatz for $ \cre $-ideals to show that  Archimedean kernels cannot be in general captured by convexity relations. Recall that an $ \ell $-ideal $ I \subseteq G $ is an \textit{Archimedean kernel} if $ G/I $ is an Archimedean $ \ell $-group \cite[Section 1]{ball/hager/kizanis.epi_adj}. Write $ \text{Arch}(G) $ for the set of all Archimedean kernels of $ G $. Then $ \text{Arch}(G) $ is a frame, in fact it is the image of a nucleus $ \ell\text{-Id}(G)  \lra \ell\text{-Id}(G)$ which can be constructed via relative uniform limits \cite[Section 5]{madden.frames_ass_with_l-gp} as well as via infinitesimals \cite[Section 3.2]{ball/hager.localic}. Note that $ \mathfrak{p} \in \ell\text{-Spec}(G)  $ is an Archimedean kernel if and only if $ \mathfrak{p} = G $ or if $ \mathfrak{p} $ is a proper maximal $ \ell $-ideal.

\begin{example}\label{ex.arch_ker}
Let $ G $ be a non-zero  Archimedean $ \ell $-group with no proper maximal $ \ell $-ideals \cite[p. 378, Example 54.1]{darnel.theory_of_l-groups}. Assume for contradiction that there exists a convexity relation $ \cre $ on $ G $ with $ \text{Arch}(G) =\  \cre $-Id$(G)$. Then \[
\{ G \}  = \text{Arch}(G) \cap \ell\text{-Spec}(G) = \ \cre\hspace{-0.1cm}\text{-Id}(G) \cap \ell\text{-Spec}(G) = \ell\text{-Spec}(G, \cre)
.\]  By the Nullstellensatz for $ \cre $-ideals, it follows that $ \cre $-Id$(G)= \{ G \} $. But then $ \{ 0 \}  \in \text{Arch}(G) \setminus \cre$-Id$(G)$ since $ G $ is Archimedean and non-zero, a contradiction.
\end{example}

A first immediate consequence of the Nullstellensatz for $ \cre $-ideals is the fact that every convexity relation $ \cre $ on $ G $ is of the form $ \cre_X $ for some $ X \subseteq \ell\text{-Spec}(G) $. This is a direct analogue of the Prestel-Schmid representation theorem for radical relations on rings \cite[Theorem 2.5]{prestel/schmid.ex_closed_dom_rad_rel}:

\begin{corollary}\label{cor.conv_rep_thm}
    Let $ \cre $ be a convexity relation on $ G $. Then, for \(a,b \in G^+\):
    \begin{align*}
	    a \cre b & \iff V(a)\cap \ell\emph{-Spec}(G, \cre) \subseteq V(b) \cap \ell\emph{-Spec}(G, \cre) \\
    &\hspace{0.1cm}(\hspace{-0.1cm}\iff a \cre_{\ell\emph{-Spec}(G, \cre)}b).
    \end{align*}
In particular, every convexity relation is of the form \(\cre_X\) for some non-empty spectral subspace \(X \subseteq \ell\emph{-Spec}(G)\) with $ G \in X $.
\end{corollary}
\begin{proof}
    Let \(a,b \in G^+\). We check each implication separately:

    \((\Ra)\) Immediate: for \(a,b \in G^+\) with \(a \cre b\), we have \(\ell\textnormal{-Spec}(G,\cre) \subseteq D(a) \cup V(b)\), and so \(V(a) \cap \ell\textnormal{-Spec}(G,\cre) \subseteq V(b) \cap \ell\textnormal{-Spec}(G,\cre)\).
    
    \((\La)\) Let \(V(a) \cap \ell\textnormal{-Spec}(G,\cre) \subseteq V(b) \cap \ell\textnormal{-Spec}(G,\cre)\). By the Nullstellensatz for \(\cre\)-ideals, it follows that \(\langle b \rangle_{\cre} \subseteq \langle a \rangle_{\cre}\), and so \(a \cre b\) by Proposition \ref{prop.cre-id_gen} \ref{prop.cre-id_gen.a}.
\end{proof}

We arrive at one of the main results of this section, stating that convexity relations on $ G $ are completely classified by proconstructible subsets of $ \ell\text{-Spec}(G) $ containing $ G $. In parallelism with radical relations on rings, Prestel and Schwartz show in  \cite[Section 4]{prestel/schwartz.mod_th_rcr} that, in general, radical relations on a ring $ A $ are not completely classified by proconstructible subsets of the Zariski spectrum $\text{Spec}(A)  $ of $ A $.  

\begin{theorem}\label{cor.bij-of-conv-rels-and-procons}
 The map 
\begin{align*}
	 \{\cre \text{a convexity relation on } G\} &\longrightarrow \{X \subseteq \ell\emph{-Spec}(G) \text{ proconstructible with } G \in X\}  \\
 \cre \ & \longmapsto \ell\emph{-Spec}(G,\cre)
 \end{align*}
is a bijection with inverse $ X \mapsto \ \cre_X $, which restricts to a bijection between dense convexity relations and dense spectral subspaces $ X\subseteq \ell\emph{-Spec}(G) $ with $ G \in X $. Further, this bijection is a poset anti-isomorphism when both sets are ordered under subset inclusion. 
\end{theorem}

\begin{proof}
    The stated maps are well-defined by Proposition \ref{prop.conv_rel_from_subset} and  Lemma \ref{lem.conv-spec-props.conv-spec-is-procon}. Let now \(\cre\) be a convexity relation on \(G\) and $ X \subseteq \ell\text{-Spec}(G) $ be proconstructible with $ G \in X $. Then  $  \cre \ = \  \cre_{\ell\text{-Spec}(G, \cre)} $ by Corollary \ref{cor.conv_rep_thm} and $ X=  \ell\text{-Spec}(G, \cre_X) $   by Lemma \ref{lem.conv-spec-of-procon-set}, hence the maps are mutually inverse. These maps restrict to dense convexity relations and dense spectral subspaces containing $ G $ by the equivalence (i) $ \Leftrightarrow $ (ii) in Proposition \ref{prop.conv_rel_from_subset}. For the last statement, if $ X, Y \subseteq \ell\text{-Spec}(G) $ are proconstructible with $ G\in X, Y $, clearly $ X \subseteq Y $ implies $ \cre_Y \ \subseteq \ \cre_X $ by Definition \ref{def.conv_rel_from_subset}. Conversely, if $ \cre_Y \ \subseteq \ \cre_X $, then \[
    X = \ell\text{-Spec}(G,\cre_X) = \bigcap_{a \cre_X b} (D(a) \cup V(b)) \subseteq \bigcap_{a \cre_Y b} (D(a) \cup V(b)) =  \ell\text{-Spec}(G,\cre_Y) = Y 
    \] by Definition \ref{def.spec_of_conv_rel}.  
\end{proof}

The next couple of lemmas establish the precise relationship between the algebra of $ \cre $-ideals and the topology of $ \ell\text{-Spec}(G, \cre) $.

\begin{lemma}\label{lem.gal_conn}
    Let \(\cre\) be a convexity relation on $ G $. Then:
    \begin{enumerate}[\normalfont(i)]
        \item The maps
        \begin{align*}
            V_{\cre}:	 \mathcal{P}(G)&\lra \mathcal{P}( \ell\emph{-Spec}(G, \cre)) \\
            	T&\longmapsto V_{\cre}(T) := V(T) \ \cap \ell\emph{-Spec}(G, \cre)
            \end{align*}
            and
            \begin{align*}
            I_{\cre}:	\mathcal{P}( \ell\emph{-Spec}(G, \cre)) &\lra \mathcal{P}(G) \\
            S &\longmapsto I_{\cre}(S):=   \bigcap_{\mathfrak{p} \in S} \mathfrak{p}
        \end{align*}
        form a polarity \emph{(}that is, an antitone Galois connection\emph{)} between the posets $( \mathcal{P}(G), \subseteq) $ and $( \mathcal{P}(\ell\emph{-Spec}(G, \cre)), \subseteq) $. 

        \item\label{lem.gal_conn.clos} For \(S \subseteq \ell\emph{-Spec}(G,\cre)\) non-empty and \(T \subseteq G\), we have \(V_{\cre}(I_{\cre}(S)) = \overline{S}^{\ell\emph{-Spec}(G,\cre)}\) and \(I_{\cre}(V_{\cre}(T)) = \langle T \rangle_{\cre}\).

        \item For \(I \subseteq G\) a \(\cre\)-ideal, \(I\) is a principal $ \cre $-ideal if and only if \(V_{\cre}(I)\) is a non-empty and closed constructible subset of $ \ell\emph{-Spec}(G, \cre) $.

	\item\label{lem.gal_conn.antiiso} The maps $ I_{\cre} $ and $ V_{\cre} $ restrict to mutually inverse poset anti-isomorphisms \[
  V_{\cre}:\  	\cre\hspace{-1mm}\emph{-Id}(G)  \overset{\cong}{ \mathrel{
  \substack{
    \longrightarrow \\
    \longleftarrow
  }
}} \ \mathcal{A}(\ell\emph{-Spec}(G, \cre)) \setminus \{ \emptyset \} :I_{\cre}
	\]  and \[	
	V_{\cre} : \emph{Prin-}\hspace{-1mm}\cre\hspace{-1mm}\emph{-Id}(G)\overset{\cong}{\mathrel{
  \substack{
    \longrightarrow \\
    \longleftarrow
  }
}}\  \overline{\mathcal{K}}(\ell\emph{-Spec}(G, \cre)) \setminus \{ \emptyset \}  : I_{\cre}	,\]
where 	$ \mathcal{A}(\ell\emph{-Spec}(G, \cre)) $ is the poset of closed subsets of  $ \ell\emph{-Spec}(G, \cre) $.
    \end{enumerate}  
\end{lemma}
\begin{proof}
    \((\textnormal{i})\). It is clear that both maps are well-defined and order-reversing. Let \(S \subseteq \ell\textnormal{-Spec}(G,\cre)\) and \(T \subseteq G\).  Note first that \(S \subseteq V_{\cre}(I_{\cre}(S))\). Indeed, let \(\mathfrak{p} \in S\). Then, \(I_{\cre}(S) \subseteq \mathfrak{p}\) by definition, and so \(\mathfrak{p} \in V_{\cre}(I_{\cre}(S))\). Now if $ T \subseteq I_{\cre}(S) $, then $ V_{\cre} $ being order-reversing and $ S \subseteq V _{\cre}(I_{\cre}(S)) $ together imply  $ S \subseteq V_{\cre}(T)$. Conversely
\[
S \subseteq V_{\cre}(T) \implies  \bigcap V_{\cre}(T) \subseteq \bigcap S \implies T \subseteq I_{\cre}(S) ,
\] 
as required.

    \((\textnormal{ii})\).     Let \(S \subseteq \ell\textnormal{-Spec}(G,\cre)\) be non-empty. Then \(\overline{S}^{\ell\text{-Spec}(G, \cre)}  \neq \emptyset\), hence it is clear from (i) that:
    \begin{align*}
        \overline{S}^{\ell\text{-Spec}(G, \cre)} = & \bigcap \{V(a) \cap \ell\textnormal{-Spec}(G,\cre) \ | \ S \subseteq V(a)\} \\
        = & \bigcap \{V(a) \cap \ell\textnormal{-Spec}(G,\cre) \ | \ a \in I_{\cre}(S)\} \\
        = & V_{\cre}(I_{\cre}(S)).
    \end{align*}

Now for \(T \subseteq G\) non-empty we have that \(I_{\cre}(V_{\cre}(T)) = \bigcap (V(T) \cap \ell\textnormal{-Spec}(G,\cre))\), hence \(I_{\cre}(V_{\cre}(T)) = \langle T \rangle_{\cre}\) by the Nullstellensatz for \(\cre\)-ideals. The statement for $ T=\emptyset $ follows from noting that $ \langle \emptyset \rangle_{\cre} = \langle 0 \rangle_{\cre}  $ and $ V_{\cre}(\emptyset) = V_{\cre}(0) $.

    \((\textnormal{iii)}\). Let \(I \subseteq G\) be a \(\cre\)-ideal and note that $ G \in V_{\cre}(I) $, so that $  V_{\cre}(I) \neq \emptyset $. Suppose first that \(I = \langle a \rangle_{\cre}\) for some $ a \in G $. As each \(\mathfrak{p} \in \ell\textnormal{-Spec}(G,\cre)\) is a \(\cre\)-ideal by Lemma \ref{lem.conv-spec-props.conv-spec-is-prec-ideals}, it follows that \(I \subseteq \mathfrak{p}\) if and only if \(a \in \mathfrak{p}\). Thus \(V_{\cre}(I) = V(a) \cap \ell\textnormal{-Spec}(G,\cre)\), which is closed constructible.  Suppose now that $ V_{\cre}(I) $ is non-empty and closed constructible in $ \ell\text{-Spec}(G, \cre) $, so that  there exists \(b \in G\)  such that \(V_{\cre}(I) = V(b) \cap \ell\textnormal{-Spec}(G,\cre)\). By \((\textnormal{ii})\) and the Nullstellensatz for \(\cre\)-ideals, we have that \(I = I_{\cre}(V_{\cre}(I)) = \bigcap V_{\cre}(I) = \langle b \rangle_{\cre}\), as required. 

    (iv). Immediate by (i), (ii), and (iii). 
\end{proof}

\begin{lemma}\label{lem.interaction_V_I_prec.clos_l-spec}    Let \(\cre\) be a convexity relation on $ G $ and let  $ T \subseteq G $ be any non-empty subset. Then  
\[
 V(\langle T \rangle_{\cre}) = \overline{V_{\cre}(T)}^{\ell\emph{-Spec}(G)}  \ (=  \overline{V(T) \cap \ell\emph{-Spec}(G, \cre)}^{\ell\emph{-Spec}(G)}).
\] 
\end{lemma}

\begin{proof}
	Let $ \mathfrak{p} \in V_{\cre}(T) =V(T) \cap \ell\text{-Spec}(G, \cre) $. Then $ \langle T \rangle_{\cre} \subseteq \mathfrak{p}  $ since $ \mathfrak{p} $ is a $ \cre $-ideal, therefore $ V_{\cre}(T)\subseteq V(\langle T \rangle_{\cre}) $ and thus $ \overline{V_{\cre}(T)}^{\ell\text{-Spec}(G)} \subseteq V(\langle T \rangle_{\cre})$ since $ V(\langle T \rangle_{\cre}) $ is closed in  $ \ell\text{-Spec}(G) $. To prove the other inclusion, let $ \mathfrak{p} \in  V(\langle T \rangle_{\cre})$ and $ b \in G^+ $ with  $ \mathfrak{p}\in D(b)  $; it must be shown that $ V_{\cre}(T) \cap D(b) \neq \emptyset $. 

	Assume for contradiction that   $ V(T) \cap \ell\text{-Spec}(G, \cre)\cap D(b) = \emptyset $, so that $$ \ell\text{-Spec}(G, \cre) \subseteq D(T) \cup V(b) = \left(\bigcup_{t \in T} D(t) \right)\cup V(b).$$ The space $ \ell\text{-Spec}(G)_{\text{con}} $ is compact  and $ \ell\text{-Spec}(G, \cre) $ is closed in $ \ell\text{-Spec}(G)_{\text{con}}  $, therefore  $ \ell\text{-Spec}(G, \cre) $ is quasi-compact in $ \ell\text{-Spec}(G)_{\text{con}}  $. The sets $ D(t) $ and $ V(b) $ are open in $ \ell\text{-Spec}(G)_{\text{con}}  $, therefore  there exist $ t_1, \dots, t_n \in T$ with  $ \ell\text{-Spec}(G, \cre) \subseteq D(t_1) \cup \ldots \cup D(t_n) \cup V(b)$.  Set $ a:= |t_1| \vee \ldots \vee |t_n| $, so that $ D(a) = D(t_1) \cup \ldots \cup D(t_n) $ and thus $ \ell\text{-Spec}(G, \cre) \subseteq D(a) \cup V(b)$, that is, $ V(a) \cap \ell\text{-Spec}(G, \cre) \subseteq V(b) \cap \ell\text{-Spec}(G, \cre). $ By Corollary \ref{cor.conv_rep_thm} it follows that $ a\cre b $, therefore $$ b \overset{\ref{prop.cre-id_gen}\text{ \ref{prop.cre-id_gen.a}}}{\in} \langle a \rangle_{\cre} = \langle |t_1| \vee \ldots \vee |t_n| \rangle_{\cre} \overset{\text{\ref{prop.prec-id_gen.cup}}}{=} \langle \{ t_1, \dots, t_n \}   \rangle_{\cre} \subseteq \langle T \rangle_{\cre} \subseteq \mathfrak{p},  $$ a contradiction to $ \mathfrak{p} \in D(b) $. 
\end{proof}

The remaining part of the section is devoted to how the patching condition on $ \cre $ relates with $ \ell\text{-Spec}(G,\cre) $. Here the special feature of $ \ell\text{-Spec}(G) $ being a spectral root system plays an essential role, in particular in Theorem \ref{thm.patching-and-sum-of-incomparable-prime-ideals}. 

\begin{theorem}\label{thm.patching_equiv_largest_prec-id}
Let $ \cre $ be a convexity relation on $ G $.	The following are equivalent:
\begin{enumerate}[\normalfont(i)]
	\item $ \cre $ satisfies the patching condition.
	\item For all  $\mathfrak{p}\in \ell\emph{-Spec}(G) $, if $ \mathfrak{p} $  contains a prime $\cre$-ideal, then it contains a largest  $ \cre $-ideal (which is necessarily prime).

	\item For all $ C, D \subseteq \ell\emph{-Spec}(G, \cre) $ closed in $ \ell\emph{-Spec}(G, \cre)  $:
		 \[
	\overline{C \cap D}^{\ell\emph{-Spec}(G)}=	\overline{C}^{\ell\emph{-Spec}(G)} \cap \overline{D}^{\ell\emph{-Spec}(G)}.
		\] 
		
	\item For all  $ a, b \in G^+ $: \[
	 \overline{V_{\cre}(a) \cap V_{\cre}(b)}^{\ell\emph{-Spec}(G)} = \overline{V_{\cre}(a) }^{\ell\emph{-Spec}(G)} \cap \overline{V_{\cre}(b) }^{\ell\emph{-Spec}(G)}.
	\] 	
\end{enumerate}
\end{theorem}
\begin{proof}
\underline{(i) $ \Ra $  (ii)}. Let $ \mathfrak{p} \in \ell\text{-Spec}(G) $ and suppose that $ \mathfrak{q} \subseteq \mathfrak{p} $ for some prime $ \cre $-ideal $ \mathfrak{q} $. By Proposition \ref{prop.largest} there exists a largest $ \cre $-ideal $ I$ contained in $\mathfrak{p}  $. Then $ \mathfrak{q} \subseteq I $ and thus $ I  $ is prime.

\underline{(ii) $ \Ra $  (iii)}.  Let $ C, D \in \ell\text{-Spec}(G, \cre) $ be closed in $ \ell\text{-Spec}(G, \cre) $ and assume without loss of generality that both $ C $ and $ D $ are non-empty. By Lemma \ref{lem.gal_conn} \ref{lem.gal_conn.antiiso}, there exist $ \cre $-ideals $ I $ and $ J $ with $ C = V_{\cre}(I) $ and $ D=V_{\cre}(J) $.

Let \(\mathfrak{p} \in \overline{C}^{\ell\text{-Spec}(G)} \cap \overline{D}^{\ell\text{-Spec}(G)}\). Then \(I, J  \subseteq \mathfrak{p}\) by Lemma \ref{lem.interaction_V_I_prec.clos_l-spec} and the fact that $ I $ and $ J $ are $ \cre $-ideals.  Moreover, since $ C  $ is closed in $ \ell\text{-Spec}(G,\cre) $ and $  \ell\text{-Spec}(G,\cre) $ is proconstructible in  $ \ell\text{-Spec}(G) $, it follows that $ C $ is proconstructible in $ \ell\text{-Spec}(G) $. Therefore by \cite[Theorem 1.5.4 (i)]{dickmann/schwartz/tressl.specbook} and $ \mathfrak{p} \in \overline{C}^{\ell\text{-Spec}(G)}  $, there exists some $ \mathfrak{q} \in C \subseteq \ell\text{-Spec}(G,\cre) $ with $ \mathfrak{q} \subseteq \mathfrak{p} $. Hence by (ii),  $ \mathfrak{p} $ contains a  largest  $ \cre $-ideal $ \mathfrak{p}^{\cre} \subseteq \mathfrak{p} $, which is moreover prime.

Since $ I $ and $ J $ are $ \cre $ ideals, $ I, J \subseteq \mathfrak{p}^{\cre} $ by maximality of $ \mathfrak{p}^{\cre} $ and thus $ I + J \subseteq \mathfrak{p}^{\cre} $. This means that  $   \mathfrak{p}^{\cre}\in V(I+J) \cap \ell\text{-Spec}(G,\cre) $. It now follows from $ \mathfrak{p}^{\cre}\subseteq \mathfrak{p} $ and \cite[Theorem 1.5.4 (i)]{dickmann/schwartz/tressl.specbook}  that
\begin{align*}
  \mathfrak{p}\in \overline{V(I+J) \cap \ell\text{-Spec}(G,\cre)}^{\ell\text{-Spec}(G)}&= \overline{V(I) \cap V(J) \cap \ell\text{-Spec}(G,\cre)}^{\ell\text{-Spec}(G)} \\
&= \overline{V_\cre(I) \cap V_\cre(J)}^{\ell\text{-Spec}(G)}\\
&= \overline{C\cap D}^{\ell\text{-Spec}(G)},
\end{align*}
as required.

\underline{(iii) $ \Ra $ (iv)}. Clear.

\underline{(iv) $ \Ra $  (i)}. We check that the condition in Theorem \ref{thm.patch_sum.prin_sum} holds. Let $ a, b \in G^+ $. To show that  $ \langle a \rangle_{\cre}+ \langle b \rangle_{\cre} =  \langle a+b \rangle_{\cre}  $ it suffices  to show  $ V(\langle a \rangle_{\cre}+ \langle b \rangle_{\cre}) = V(\langle a+b \rangle_{\cre}) $ by the Nullstellensatz for $ \ell $-ideals. Indeed,
\begin{align*}
	V(\langle a \rangle_{\cre}+ \langle b \rangle_{\cre}) = V(\langle a \rangle_{\cre}) \cap V(\langle b \rangle_{\cre}) &\overset{(1)}{=}  \overline{V_{\cre}(a) }^{\ell\text{-Spec}(G)} \cap \overline{V_{\cre}(b) }^{\ell\text{-Spec}(G)}\\
& \overset{(2)}{=}	 \overline{V_{\cre}(a) \cap V_{\cre}(b)}^{\ell\text{-Spec}(G)} \\
&= \overline{V(a) \cap V(b) \cap \ell\text{-Spec}(G,\cre)}^{\ell\text{-Spec}(G)}\\
&= \overline{V(a+b) \cap \ell\text{-Spec}(G,\cre)}^{\ell\text{-Spec}(G)}\\
&=\overline{V_{\cre}(a+b) }^{\ell\text{-Spec}(G)}\\
& \overset{(3)}{=}V(\langle a+b \rangle_{\cre}),
\end{align*}
where (1) and (3) follow by Lemma \ref{lem.interaction_V_I_prec.clos_l-spec} and (2) follows by (iv). 
\end{proof}

\begin{theorem} \label{thm.patching-and-sum-of-incomparable-prime-ideals}
    Let $ \cre $ be a convexity relation on $ G $. The following are equivalent:
    \begin{enumerate}[\normalfont(i)]
    \item $ \cre $ satisfies the patching condition.
    \item $ \mathfrak{p} + \mathfrak{q}  $ is a $ \cre $-ideal for all $ \mathfrak{p}, \mathfrak{q} \in \ell\emph{-Spec}(G, \cre) $ \emph{(}i.e., $   \ell\emph{-Spec}(G, \cre) $ is a join-subsemilattice of $ \ell\emph{-Id}(G) $\emph{)}. 
    \end{enumerate}
\end{theorem}

\begin{proof}
The implication (i) $ \Ra $ (ii) is clear by Theorem \ref{thm.patch_sum.two_id_sum} and Lemma \ref{lem.conv-spec-props.conv-spec-is-prec-ideals}. Suppose now that (ii) holds and  assume that $ \mathfrak{p} \in \ell\text{-Spec}(G) $ contains a prime $ \cre $-ideal $ \mathfrak{q} $. By the implication (ii) $ \Ra $ (i) in Theorem \ref{thm.patching_equiv_largest_prec-id} it suffices to show that $ \mathfrak{p} $ contains a largest $ \cre $-ideal. 

By assumption on $ \mathfrak{p} $ and since $ (\ell\text{-Spec}(G), \subseteq) $ is a  root system, the set $ \mathscr{C}:= \{ \mathfrak{r} \in \ell\text{-Spec}(G, \cre) \mid \mathfrak{q} \subseteq \mathfrak{r} \subseteq \mathfrak{p}\}  $ is a non-empty chain of prime $ \cre $-ideals. Therefore $ \mathfrak{s} := \bigcup \mathscr{C} $ is a prime $ \cre $-ideal contained in $ \mathfrak{p} $. 

\noindent \textit{Claim}. $ \mathfrak{s} $ is the largest prime $ \cre $-ideal contained in $ \mathfrak{p} $.

\noindent \textit{Proof of Claim}. If not, there exists $ \mathfrak{t} \in \ell\text{-Spec}(G,\cre) $ with $ \mathfrak{t} \subseteq \mathfrak{p} $ and $ \mathfrak{s} \subsetneq \mathfrak{s}+\mathfrak{t} $. Then $ \mathfrak{s}+\mathfrak{t}\in \ell\text{-Spec}(G,\cre) $ by (ii) and $ \mathfrak{s} +\mathfrak{t} \in \mathscr{C} $, hence $ \mathfrak{s} +\mathfrak{t} \subseteq \mathfrak{s} $, a contradiction. \hfill $ \square_{\text{Claim}} $

We now show that $ \mathfrak{s} $ is in fact the largest $ \cre $-ideal contained in $ \mathfrak{p} $. Let $ I $ be any $ \cre $-ideal contained in $ \mathfrak{p} $; it must be shown that $ I \subseteq \mathfrak{s} $.  Note that \[
\mathfrak{p} \in V(I) = V(\langle I \rangle_{\cre}) = \overline{V_{\cre}(I)}^{\ell\text{-Spec}(G)}
,\]
where the first equality follows because $ I $ is a $ \cre $-ideal and the second equality is by Lemma \ref{lem.interaction_V_I_prec.clos_l-spec}. Since $ V_{\cre}(I) $ is proconstructible in $ \ell\text{-Spec}(G) $, the above together with \cite[Theorem 1.5.4 (i)]{dickmann/schwartz/tressl.specbook} imply that there exists $ \mathfrak{t} \in V_{\cre}(I) $ with $ \mathfrak{t} \subseteq \mathfrak{p} $. Then \[
I = \bigcap V_{\cre}(I) \subseteq \mathfrak{t} \subseteq \mathfrak{s}
\] by the Nullstellensatz for $ \cre $-ideals and the Claim, as required.
\end{proof}

\begin{example}\label{ex.constr_not_patch}
 Theorems \ref{cor.bij-of-conv-rels-and-procons} and \ref{thm.patching-and-sum-of-incomparable-prime-ideals} provide an easy method to construct convexity relations without patching by choosing a suitable proconstructible $ X \subseteq \ell\text{-Spec}(G) $. For example, suppose that $ G $ is an $ \ell $-group for which $ (\ell\text{-Spec}(G), \subseteq) $ is 
\begin{center}
\begin{tikzpicture}[
  scale=0.5
]

\node (G) at (0,0) {$G$};

\node (A) at (-5,-2.5) {$ \mathfrak{p} $};
\node (B) at (0,-2.5)  {$ \bullet $};
\node (C) at (4.3,-2.5) {$ \bullet $};

\node (B2) at (0,-4.95) {$ \mathfrak{q} $};

\node (a1) at (-6.6,-6.5) {$ \bullet $};
\node (a2) at (-5,-6.5) {$ \bullet $};
\node (a3) at (-3.2,-6.5) {$ \bullet $};
\node (b1) at (-1.1,-6.5) {$ \bullet $};
\node (b2) at (1.2,-6.5) {$ \bullet $};
\node (c1) at (4.3,-6.5) {$ \bullet $};

\draw[-] (G) -- (A);
\draw[-] (G) -- (B);
\draw[-] (G) -- (C);

\draw[-, dashed] (A) -- (a1);
\draw[-, dashed] (A) -- (a2);
\draw[-, dashed] (A) -- (a3);

\draw[-, dashed] (B) -- (B2);
\draw[-, dashed] (B2) -- (b1);
\draw[-, dashed] (B2) -- (b2);

\draw[-, dashed] (C) -- (c1);

\end{tikzpicture}	
\end{center}
 where straight (resp., dashed) lines mean that there are no (resp., there could be) prime $ \ell $-ideals between the corresponding nodes. Such $ \ell $-group can be constructed using finitely many direct and fibre products starting from non-Archimedean $ o $-groups.  Since $ \ell\text{-Spec}(G)^{\text{min}} $ is finite, it is proconstructible, and thus $X:=  \ell\text{-Spec}(G, \cre^{\perp}) = \ell\text{-Spec}(G)^{\text{min}} \cup \{ G \} $ by Example \ref{ex.polar-cre-spectrum}. Then $ \cre^{\perp} $ is a dense convexity relation without patching since $ \mathfrak{p}, \mathfrak{q} \notin X  $. In other words, $ G $ is not $ d $-projectable, cf. Corollary \ref{cor.d-proj_prec_patch} and Example \ref{ex.not_z-proj}. However, $ \cre_Y $ has patching, where $ Y := X \cup \{ \mathfrak{p}, \mathfrak{q} \}  $. This same example also shows that if $ G $ is an \textit{orthofinite $ \ell $-group}, that is, an $ \ell $-group for which $ \ell\text{-Spec}(G)^{\text{min}} $ is finite \cite[pp. 139-140]{bkw.groupes}, then $ \cre^{\perp} $ has patching (that is, $ G $ is $ d $-projectable) if and only if $ G $ has stranded primes. More generally, if $ G $ is a \textit{complemented $ \ell $-group}, that is, an $ \ell $-group such that $ \ell\text{-Spec}(G)^{\text{min}} $ is proconstructible in $ \ell\text{-Spec}(G) $ (\cite[Theorem 2.2]{compl_lat_ord} and \cite[Proposition 4.4.16]{dickmann/schwartz/tressl.specbook}), then  $ \cre^{\perp} $ has patching if and only if $ G  $ has stranded primes. See also Corollary \ref{cor.d-proj_andPatch}. 
\end{example}

\begin{corollary}\label{cor.patch_min_dense}
	Let $ \cre $ be a dense convexity relation on $ G $. The following are equivalent:
	\begin{enumerate}[\normalfont(i)]
	\item $ \cre $ satisfies the patching condition.
	\item $ \mathfrak{p} + \mathfrak{q} \in \ell\emph{-Spec}(G,\cre) $ for all $ \mathfrak{p}, \mathfrak{q} \in \ell\emph{-Spec}(G)^{\emph{min}} $.
	\end{enumerate}
\end{corollary}

\begin{proof}
Note that since $ \cre $ is dense, $ \ell\text{-Spec}(G)^{\text{min}} \subseteq \ell\text{-Spec}(G, \cre)$ by Proposition \ref{prop.conv_rel_from_subset}. Moreover,  if $ \mathfrak{p}, \mathfrak{q} \in \ell\text{-Spec}(G, \cre) $ are incomparable, then it easily follows from the fact that $ (\ell\text{-Spec}(G),\subseteq) $ is a root system that $ \mathfrak{p}_0 + \mathfrak{q}_0 = \mathfrak{p} + \mathfrak{q} $ for any $ \mathfrak{p}_0, \mathfrak{q}_0 \in \ell\text{-Spec}(G)^{\text{min}} $ with $ \mathfrak{p}_0 \subseteq \mathfrak{p}  $ and $ \mathfrak{q}_0 \subseteq \mathfrak{q}  $. Hence the statement follows from Theorem \ref{thm.patching-and-sum-of-incomparable-prime-ideals}.
\end{proof}

\begin{corollary} \label{cor.closed-conv-rels-have-patching}
     \(\cre_{C}\) has patching for any non-empty closed $ C \subseteq \ell\emph{-Spec}(G) $.
\end{corollary}
\begin{proof}
Immediate from Theorem \ref{thm.patching-and-sum-of-incomparable-prime-ideals} and \cite[Theorem 1.5.4 (i)]{dickmann/schwartz/tressl.specbook}.
\end{proof}

For the next result recall that $ G $ has \textit{stranded primes} if every proper prime $ \ell $-ideal contains a unique minimal prime $ \ell $-ideal \cite[Definition 18.2]{darnel.theory_of_l-groups}.

\begin{corollary} \label{cor.weakly-projectable-and-patching}
     \(G\) has stranded primes if and only if  every convexity relation \(\cre\) on $ G $ has patching.
\end{corollary}
\begin{proof}
	Suppose first that $ G $ has stranded primes and let $ \cre $ be a convexity relation on $ G $. Then $ \mathfrak{p} + \mathfrak{q} = G \in \ell\text{-Spec}(G, \cre) $ for any $ \mathfrak{p}, \mathfrak{q} \in \ell\text{-Spec}(G) $ incomparable, hence $ \cre $ has patching by Theorem \ref{thm.patching-and-sum-of-incomparable-prime-ideals}. Conversely, suppose that every convexity relation on $ G $ has patching and assume for contradiction that \(G\) does not have stranded primes. Then there exists two incomparable prime \(\ell\)-ideals \(\mathfrak{p},\mathfrak{q}\) such that \(\mathfrak{p} + \mathfrak{q} \neq G\). Set \(X := \{\mathfrak{p},\mathfrak{q}, G\}\) and note that $ X= \ell\text{-Spec}(G, \cre_X) $  by Theorem \ref{cor.bij-of-conv-rels-and-procons} since $ X $ is proconstructible. Then $ \cre_X $ does not have patching by Theorem \ref{thm.patching-and-sum-of-incomparable-prime-ideals}, yielding the required contradiction.
\end{proof}

\begin{corollary}\label{cor.d-proj_andPatch}
$ G $ is $ d $-projectable if and only if every dense convexity relation $ \cre $ on $ G $ has patching. 
\end{corollary}

\begin{proof}
If every dense convexity relation on $ G $ has patching, then  $ \cre^{\perp} $ has patching  and thus $ G $ is $ d$-projectable by Corollary \ref{cor.d-proj_prec_patch}. Conversely, suppose that $ G $ is $ d $-projectable, so that $ \cre^{\perp} $ has  patching by Corollary \ref{cor.d-proj_prec_patch}. Let $ \cre $ be any dense convexity relation on $ G $. Then $ \ell\text{-Spec}(G)^{\text{min}} \subseteq \ell\text{-Spec}(G, \cre) $ by Theorem \ref{cor.bij-of-conv-rels-and-procons}, hence \[
\ell\text{-Spec}(G, \cre^{\perp}) = \overline{\ell\text{-Spec}(G)^{\text{min}}}^{\text{con}} \cup \{ G \}  \subseteq  \ell\text{-Spec}(G, \cre) 
\]  by Example \ref{ex.polar-cre-spectrum} and since $ \ell\text{-Spec}(G, \cre) $ is proconstructible. Pick $ \mathfrak{p} , \mathfrak{q}\in \ell\text{-Spec}(G)^{\text{min}} $. Then $ \mathfrak{p}+\mathfrak{q} \in  \ell\text{-Spec}(G, \cre^{\perp}) \subseteq \ell\text{-Spec}(G, \cre)$ by Corollary \ref{cor.patch_min_dense} and the fact that $ \cre^{\perp} $ has patching, hence $ \cre $ has patching again by Corollary \ref{cor.patch_min_dense}. 
\end{proof}

Condition (ii) in Theorem \ref{thm.patching-and-sum-of-incomparable-prime-ideals} admits a topological reformulation in terms of branching points in spectral root systems as is now explained.

\begin{definition}\label{def.branch}
	Let $ X $ be a spectral root system. A \textit{branching point of $ X $} is the smallest common specialization   of two  incomparable points in $ (X, \rightsquigarrow) $.
\end{definition} 
 
Hence, branching points of $ \ell\text{-Spec}(G) $ are exactly prime $ \ell $-ideals of the form $ \mathfrak{p} + \mathfrak{q} $ for $ \mathfrak{p}, \mathfrak{q} \in \ell\text{-Spec}(G) $ incomparable. More generally, one can show that  for any	$ x, y \in X $ in a spectral root system $ X $, if $ x $ and $ y $ have a common specialization,  either $ x $ and $  y$ are comparable in $ (X, \rightsquigarrow) $, or they have a smallest common specialization, namely the unique generic point of $ \overline{\{ x \} } \cap \overline{\{ y \} } $. 

\begin{corollary}\label{cor.patch_branch}
	Let $ \cre $ be a convexity relation on $ G $. The following are equivalent:
	\begin{enumerate}[\normalfont(i)]
	\item $ \cre $ satisfies the patching condition.
	\item $ \ell\emph{-Spec}(G,\cre) $ contains all the branching points of $ \overline{\ell\emph{-Spec}(G,\cre)}^{\ell\emph{-Spec}(G)}$.
	\end{enumerate}
\end{corollary}

\begin{proof}
Let $X:=  \overline{\ell\text{-Spec}(G,\cre)}^{\ell\text{-Spec}(G)} $. By Theorem \ref{thm.patching-and-sum-of-incomparable-prime-ideals} it suffices to show that the branching points of  $ X $ are exactly prime $ \ell $-ideals of the form $ \mathfrak{p} + \mathfrak{q} $ for $ \mathfrak{p}, \mathfrak{q} \in \ell\text{-Spec}(G,\cre) $ incomparable. Clearly, if $ \mathfrak{p}, \mathfrak{q} \in \ell\text{-Spec}(G,\cre) $ are incomparable, then $ \mathfrak{p}+\mathfrak{q} $ is a branching point of $ X $. Conversely, let $ \mathfrak{r} \in X $ be a branching point of $ X $, so that there exist $ \mathfrak{p}_0, \mathfrak{q}_0 \in X $ incomparable with $ \mathfrak{r} = \mathfrak{p}_0 + \mathfrak{q}_0 $. Since $ \ell\text{-Spec}(G, \cre) $ is proconstructible, by \cite[Theorem  1.5.4 (i)]{dickmann/schwartz/tressl.specbook} there exist $ \mathfrak{p}, \mathfrak{q} \in \ell\text{-Spec}(G, \cre) $ with $ \mathfrak{p} \subseteq \mathfrak{p}_0 $ and $ \mathfrak{q} \subseteq \mathfrak{q}_0 $. Using the fact that $ (\ell\text{-Spec}(G), \subseteq) $ is a root system one easily checks that $ \mathfrak{p} $ and $ \mathfrak{q} $ are incomparable and $ \mathfrak{p} + \mathfrak{q}  = \mathfrak{p}_0 + \mathfrak{q}_0 = \mathfrak{r} $, as required.	
\end{proof}

\begin{corollary}\label{cor.patch_branch_dense}
Let $ \cre $ be a dense convexity relation on $ G $. The following are equivalent:
\begin{enumerate}[\normalfont(i)]
\item $ \cre $ satisfies the patching condition.
\item $ \ell\emph{-Spec}(G,\cre) $ contains all the branching points of $ \ell\emph{-Spec}(G) $.
\end{enumerate}
\end{corollary}

\begin{proof}
Note that $ \ell\text{-Spec}(G,\cre) $ is dense in $ \ell\text{-Spec}(G) $ by Theorem \ref{cor.bij-of-conv-rels-and-procons}, hence the statement follows from Corollary \ref{cor.patch_branch}.
\end{proof}

It follows from Theorem \ref{cor.bij-of-conv-rels-and-procons} and Corollary \ref{cor.patch_branch_dense} that given any dense convexity relation $ \cre $ on $ G $, there exists a convexity relation $ \cre^{\text{p}} $ largest amongst dense convexity relations with patching which are contained in $ \cre $. Namely $ \cre^{\text{p}} \ =\ \cre_X $, where \[
X := \overline{\ell\text{-Spec}(G, \cre) \cup \text{Br}(\ell\text{-Spec}(G))}^{\text{con}} 
\] and where $ \text{Br}(\ell\text{-Spec}(G)) $ is the set of branching points of the spectral root system $ \ell\text{-Spec}(G) $.

We conclude the section with a sheaf-theoretical description of the patching condition. The presheaf of $ \ell $-groups on $ \ell\text{-Spec}(G,\cre)_{\text{inv}} $ given in Definition \ref{def.presh} is a direct generalization of Schwartz's sheaf on $ \ell\text{-Spec}(G)_{\text{inv}} $  \cite[Section 3]{schwartz.sheaves}. This construction is also analogous to  Rump's presheaf on $ \ell\text{-Spec}(G)^{\text{min}} $  \cite[Section 2]{rump.z-projectable}.

\begin{definition}\label{def.presh}   Let  \(\cre\) be a convexity relation on $  G$.  For each $ V \in \overset{\circ}{\mathcal{K}}(\ell\text{-Spec}(G,\cre)_{\text{inv}}) $ define \[
\mathcal{F}_{\cre}(V) := G/\bigcap V.
\] Since $ \overset{\circ}{\mathcal{K}}(\ell\text{-Spec}(G,\cre)_{\text{inv}}) = \{ V_{\cre}(a) \mid a \in G^+ \} \cup \{ \emptyset \}  $ by Lemma \ref{lem.gal_conn} \ref{lem.gal_conn.antiiso}, $ \mathcal{F}_{\cre}  $ is given by \[
\mathcal{F}_{\cre}(V_{\cre}(a)) =G/\bigcap V_{\cre}(a) = G/ \langle a \rangle_{\cre} \ \text{ and } \ \mathcal{F}_{\cre}(\emptyset) = G/\bigcap \emptyset = \{ 0 \} \] 
by the Nullstellensatz for $ \cre $-ideals. Since $ V_1 \subseteq V_2 $ implies $ \bigcap V_2 \subseteq \bigcap V_1 $, each inclusion  $ V_1 \subseteq V_2 $ in $ \overset{\circ}{\mathcal{K}}(\ell\text{-Spec}(G,\cre)_{\text{inv}})  $ induces a canonical surjective $ \ell $-group morphism  \[
\rho^{V_2}_{V_1}: \mathcal{F}_{\cre}(V_2) \lonto \mathcal{F}_{\cre}(V_1)
.\] Hence $ \mathcal{F}_{\cre} $ is a presheaf of $ \ell $-groups on the basis $ \overset{\circ}{\mathcal{K}}(\ell\text{-Spec}(G,\cre)_{\text{inv}}) $ of $ \ell\text{-Spec}(G,\cre)_{\text{inv}} $. Since the category of $ \ell $-groups and $ \ell $-group morphisms has all inverse limits, the presheaf on a basis $ \mathcal{F}_{\cre} $ extends to a presheaf on all opens of $ \ell\text{-Spec}(G,\cre)_{\text{inv}} $ \cite[Section 0.3.2.1]{ega1}, which is also denoted by $ \mathcal{F}_{\cre} $. 
\end{definition}

\begin{remark}\label{rem.global_sec}
The $ \ell $-group of global sections of $ \mathcal{F}_\cre $ is $\mathcal{F}_{\cre}(V_{\cre}(0))= G/\langle 0 \rangle_{\cre} $. Therefore the canonical map $ G \lonto \mathcal{F}_{\cre}(V_{\cre}(0)) $ is an isomorphism if and only if $ \cre $ is a dense convexity relation by the equivalence (i) $ \Leftrightarrow $ (v) in Lemma \ref{lem.prop_prec-id.dense}.
\end{remark}

\begin{lemma}\label{lem.presheaf}
	Let $ \cre $ be a convexity relation on $ G $. 
	\begin{enumerate}[\normalfont(i)]
	\item 	The stalk of $ \mathcal{F}_{\cre} $ at $ \mathfrak{p} \in \ell\emph{-Spec}(G,\cre)_{\emph{inv}} $ is (canonically isomorphic to) $ G/\mathfrak{p} $.
	\item\label{lem.presheaf.sep} $ \mathcal{F}_{\cre} $ is a separated presheaf (that is, a monopresheaf).
	\end{enumerate}
\end{lemma}

\begin{proof}
	These arguments are standard; we sketch a proof for completeness. 

	(i). Fix some $ \mathfrak{p} \in \ell\text{-Spec}(G, \cre)_{\text{inv}} $. The stalk of $ \mathcal{F}_{\cre} $ is $	(\mathscr{F}_{\cre})_{\mathfrak{p}}=\varinjlim\mathscr{F}_{\cre}(V)$, where the directed colimit is taken over the directed poset of quasi-compact opens $ V \subseteq \ell\text{-Spec}(G,\cre)_{\text{inv}} $ containing $ \mathfrak{p} $  ordered by reverse inclusion. The canonical surjective $ \ell $-group morphisms $p_\mathfrak{p}: \mathcal{F}_{\cre}(V) \lonto G/\mathfrak{p}  $ induce a surjective $ \ell $-group morphism $p: (\mathcal{F}_{\cre})_{\mathfrak{p}} \lonto G/\mathfrak{p} $ compatible with the germ morphisms $ \gamma_\mathfrak{p} : \mathcal{F}_{\cre}(V) \lra (\mathcal{F}_{\cre})_{\mathfrak{p}} $. 

	To show that $ p $ is injective, pick  $ g \in (\mathcal{F}_{\cre})_{\mathfrak{p}} $ with $ p(g) =0  $. Then there exists $ a \in G^+ $  and $ f \in G $ with $ \mathfrak{p} \in V:=V_{\cre}(a) $ and $ \gamma_\mathfrak{p}(f/\langle a \rangle_{\cre} ) = g $, so $$p_{\mathfrak{p}}(f/\langle a \rangle_{\cre})=  p(\gamma_\mathfrak{p}(f/\langle a \rangle_{\cre} )) = p(g) = 0, $$ and thus $ f \in \mathfrak{p} $. Let $ W:= V_{\cre}(a \vee |f|) $. Then $ \mathfrak{p} \in W$ (since $ a, f \in \mathfrak{p} $),  $ W\subseteq V $ (since $ a \leq a \vee |f| $) and $ \rho^{V}_W(f/\langle a \rangle_{\cre}) = 0  $ (since $ f \in \langle a \vee |f| \rangle_{\cre}  $ by Lemma \ref{lem.prop_conv_rel.I.leq} and Proposition \ref{prop.cre-id_gen} \ref{prop.cre-id_gen.a}), so \[
	g = \gamma_\mathfrak{p}(f/\langle a \rangle_{\cre} ) = \gamma_{\mathfrak{p}}( \rho^{V}_W(f/\langle a \rangle_{\cre}) ) = 0
	.\] 	

	(ii). This is immediate from (i) and the fact that the canonical morphism $ \mathcal{F}_{\cre}(V) \lra \prod_{\mathfrak{p} \in V} (\mathcal{F}_{\cre})_{\mathfrak{p}} $ is injective for every quasi-compact open $ V \subseteq \ell\text{-Spec}(G, \cre)_{\text{inv}} $ by the Nullstellensatz for $ \cre $-ideals. Alternatively, pick such $ V := V_{\cre}(a)$ and an open cover $ V = \bigcup_{i=1}^n V_{\cre}(a_i)  $ (which can be assumed finite by quasi-compactness of $ V $). If $ f, g \in G $ are such that $ f/\langle a_i \rangle_{\cre} = g/\langle a_i \rangle_{\cre}$  for all $ i $, then $ f-g \in \bigcap_{i=1}^n \langle a_i \rangle_{\cre} = \langle \bigwedge_{i=1}^n a_i \rangle_{\cre} $ by Corollary \ref{prop.prec_id_gen.id_gen-intersect}. Since $ V_{\cre}(a) = \bigcup_{i=1}^n V_{\cre}(a_i)  = V_\cre(\bigwedge_{i=1}^n a_i) $, now $ f/\langle a \rangle_{\cre}= g/\langle a \rangle_{\cre} $ follows by the Nullstellensatz for $ \cre $-ideals.
\end{proof}

\begin{theorem} \label{thm.patching-via-sheafs}
    Let $ \cre $ be a convexity relation on $ G $. The following are equivalent:
    \begin{enumerate}[\normalfont(i)]
    \item 	$ \cre $ satisfies the patching condition.
    \item The presheaf $ \mathcal{F}_{\cre} $ on $ \ell\emph{-Spec}(G, \cre)_{\emph{inv}} $ \emph{(Definition \ref{def.presh})} is a sheaf.
    \end{enumerate}
\end{theorem}
\begin{proof}
	\underline{(i) $ \Ra $ (ii)}. By Lemma \ref{lem.presheaf} \ref{lem.presheaf.sep} it is enough to show that \(\mathcal{F}_\cre\) has gluing. Let \(a\in G^+\) and choose an open cover \(V_\cre(a) = \bigcup_{i =1}^n V_\cre(a_i)\), which can be assumed to be finite by quasi-compactness of $ V_\cre(a) $.  Let \(f_i / \langle a_i\rangle_\cre \in \mathcal{F}_\cre(V_\cre(a_i))\) be such that $ \rho^{V_{\cre}(a_i)}_{V_{\cre}(a_i)\cap V_{\cre}(a_j)}(f_i/\langle a_i \rangle_{\cre}) =  \rho^{V_{\cre}(a_i)}_{V_{\cre}(a_i)\cap V_{\cre}(a_j)}(f_j/\langle a_j \rangle_{\cre}) $ for all $ i, j  \in \{ 1, \ldots, n \}  $. Since $ V_{\cre}(a_i)\cap V_{\cre}(a_j) = V_{\cre}(a_i + a_j) $, this condition is equivalent to $ f_i / \langle a_i+a_j \rangle_{\cre} = f_j / \langle a_i+a_j \rangle_{\cre} $ for all $ i, j \in \{ 1, \ldots, n \}  $. By (i) and the implication (vi) $ \Ra $ (viii) in 
Theorem \ref{thm.patching_sum},
the Chinese remainder theorem for principal $ \cre $-ideals holds, hence
there exists $ f \in G $ with $ f/\langle a_i \rangle_{\cre} = f_i / \langle a_i \rangle_{\cre}$ for all $ i \in \{ 1, \ldots, n \}  $.
Then $ f/\langle a \rangle_{\cre} \in \mathcal{F}_{\cre}(V_{\cre}(a))  $ glues $ f_i/\langle a_i \rangle_{\cre} \in \mathcal{F}_{\cre}(V_{\cre}(a_i))  $ over $ V_{\cre}(a) $.

    \underline{(ii) $ \Ra $ (i)}. We verify the condition in Definition \ref{def.cre_patch}. Let \(a,b \in G^+\) and \(c,d \in G\) be such that \(a + b \cre |c - d|\). Then \(c - d \in \langle a + b \rangle_\cre\) by Proposition \ref{prop.cre-id_gen} \ref{prop.cre-id_gen.a}, and so
$ \rho^{V_{\cre}(a)}_{V_{\cre}(a)\cap V_\cre(b)}(c/\langle a \rangle_\cre ) =  \rho^{V_{\cre}(b)}_{V_{\cre}(a)\cap V_\cre(b)}(d/\langle b \rangle_\cre)  $. 
Let \(h / \langle a \wedge b \rangle_\cre\) be the unique gluing of \(c/ \langle a\rangle_\cre\) and \(d /\langle b \rangle_\cre\) on  \( V_\cre(a \wedge b)= V_\cre(a) \cup V_\cre(b)\).  
Then $    h / \langle a\rangle_\cre = c / \langle a \rangle_\cre $ and $    h / \langle b\rangle_\cre = d / \langle b \rangle_\cre $. Hence $ h-c \in \langle a \rangle_{\cre} $ and $ h-d \in \langle b \rangle_{\cre} $, from which $ a\cre |h-c| $ and $ b\cre |h-d| $ follow.
\end{proof}

\section{\texorpdfstring{The category of $ \ell $-groups with convexity relations}{The category of ℓ-groups with convexity relations}}\label{sec.cat}

\begin{definition}\label{def.clgp}
A \textit{c$\ell$-group} is a pair $ (G, \cre) $, where $ G $ is an $ \ell $-group and $ \cre $ is a convexity relation on $ G $. A \textit{morphism of c$\ell$-groups} $ f: (G_1, \cre_1) \lra (G_2, \cre_2) $ is an $ \ell $-group morphism $ f: G_1 \lra G_2 $ preserving the convexity relations, that is, $ a \cre_1 b \Ra f(a) \cre_2 f(b) $ for all $ a, b \in G^+ $. Denote by $ c\ell $\textbf{-Gp} the resulting category of $ c\ell $-groups.
\end{definition}

The next two lemmas are analogues of the corresponding results for radical relations on rings, see \cite[Section 4]{prestel/schwartz.mod_th_rcr}.

\begin{lemma} \label{lem.spec-func-restricts-to-conv-spec}
    Let \((G_1, \cre_1)\) and \((G_2, \cre_2)\) be \(c\ell\)-groups and let \(f : G_1 \lra G_2\) be an \(\ell\)-group morphism. The following are equivalent:
    \begin{enumerate}[\normalfont(i)]
        \item \(f\) is a morphism of \(c\ell\)-groups.

        \item \(f^{-1}(I)\) is a \(\cre_1\)-ideal for every $ \cre_2 $-ideal  \(I \subseteq G_2\).
        
	\item $ \ell\emph{-Spec}(f)(\ell\emph{-Spec}(G_2, \cre_2))\subseteq \ell\emph{-Spec}(G_1, \cre_1) $.
\end{enumerate}
\end{lemma}
\begin{proof}
   \underline{(i) $ \Ra $ (ii)}. Let \(I \subseteq G_2\) be a \(\cre_2\)-ideal. Then $ I $ is an $ \ell $-ideal by  Lemma \ref{lem.prop_prec-id.l-id} and so $ f^{-1}(I) $ is an $ \ell $-ideal. If \(a,b \in G^+\) are such that $  a \cre_1 b \text{ and } a \in f^{-1}(I) $, then $ f(a) \cre_2 f(b) \text{ and } f(a) \in I $ by (i), and so $ f(b) \in I $, from which $ b \in f^{-1}(I) $ follows.

    \underline{(ii) $ \Ra $ (iii)}. Immediate by Lemma \ref{lem.conv-spec-props.conv-spec-is-prec-ideals}.

    \underline{(iii) $ \Ra $ (i)}.     Let \(a,b \in G^+\) with \(a \cre_1 b\). Let \(\mathfrak{p} \in \ell\textnormal{-Spec}(G_2,\cre_2)\) with \(f(a) \in \mathfrak{p}\). Then, \(a \in \ell\textnormal{-Spec}(f)(\mathfrak{p})\) and $ \ell\textnormal{-Spec}(f)(\mathfrak{p})$ is a $ \cre_1 $-ideal by (iii),  so \(b \in \ell\textnormal{-Spec}(f)(\mathfrak{p})\) and thus \(f(b) \in \mathfrak{p}\). This shows that $ V_{\cre_2}(f(a)) \subseteq V_{\cre_2}(f(b)) $. 
    Hence $ \langle f(b) \rangle_{\cre_2} \subseteq \langle f(a) \rangle_{\cre_2}  $ by the Nullstellensatz for $ \cre_2  $-ideals, so 
$ f(b) \in \langle f(a)  \rangle_{\cre_2}  $ and thus $ f(a)\cre_2 f(b) $ by Proposition \ref{prop.cre-id_gen} \ref{prop.cre-id_gen.a}.
\end{proof}

\begin{remark}\label{rem.iso_cat}
Let $ \mathbb{P} $ be the category whose objects are pairs $ (G, X) $, where $ G $ is an $ \ell $-group and $ X \subseteq \ell\text{-Spec}(G) $ is proconstructible with $ G \in X $, and whose morphisms $ f: (G, X) \lra (H, Y) $ are $ \ell $-group morphisms $ f: G \lra H $ with $ \ell\text{-Spec}(f)(Y) \subseteq X $. Then the assignment $ (G, \cre) \mapsto (G, \ell\text{-Spec}(G, \cre)) $  yields an isomorphism of categories $ c\ell\textbf{-Gp} \cong \mathbb{P}$ with inverse $ (G, X) \mapsto (G, \cre_X) $ by Theorem \ref{cor.bij-of-conv-rels-and-procons} and Lemma \ref{lem.spec-func-restricts-to-conv-spec}.
\end{remark}

\begin{lemma}
	    Let \((G_1, \cre_1)\) and \((G_2, \cre_2)\) be \(c\ell\)-groups and let \(f : G_1 \lra G_2\) be an \(\ell\)-group morphism. The following are equivalent:
\begin{enumerate}[\normalfont(i)]
\item $ f $ preserves and reflects the convexity relations, that is, 	$ a \cre_1 b \Leftrightarrow f(a) \cre_2 f(b) $ for all $ a, b \in G^+ $.
\item $ \ell\emph{-Spec}(f)(\ell\emph{-Spec}(G_2, \cre_2)) =  \ell\emph{-Spec}(G_1, \cre_1) $.
\end{enumerate}
\end{lemma}

\begin{proof}
	Let $ X:= \ell\text{-Spec}(G_1, \cre_1) $, $ Y:= \ell\text{-Spec}(G_2, \cre_2) $ and $Z:= \ell\text{-Spec}(f)(Y)  $, noting that $ \cre_1 \ = \ \cre_X $ and $ \cre_2 \ = \ \cre_Y $ by Theorem \ref{cor.bij-of-conv-rels-and-procons} and also  that $ Z $ is proconstructible containing $ G_1 $. Moreover,  \[
	f(a) \cre_2 f(b) \Leftrightarrow V(f(a)) \cap Y \subseteq  V(f(b)) \cap Y \Leftrightarrow V(a) \cap Z \subseteq V(b) \cap Z \Leftrightarrow a \cre_Z b,
	\] therefore (i) is equivalent to $ \cre_X \ = \ \cre_Z $, which is in turn equivalent to  $ X=Z $ by Theorem \ref{cor.bij-of-conv-rels-and-procons}. 
\end{proof}

We turn to the formation of quotients in $ c\ell\textbf{-Gp} $ and how this construction is reflected at the level of spectra. 

\begin{definition}\label{def.quot_conv_rel}
    Let \((G, \cre)\) be a $ c\ell $-group and $ I \subseteq G $ be an $ \ell $-ideal. Define the binary relation \(\cre_I \ \subseteq (G/I)^+ \times (G/I)^+\) by
    \[a/ I \cre_I b/I \overset{\text{def}}{\iff} \exists i \in I^+ \text{ such that } |a|+i \cre |b|+i.\]
\end{definition}

\begin{theorem} \label{lem.conv-quotient-is-well-defined}
    Let \((G, \cre)\) be a $ c\ell $-group and $ I \subseteq G $ be an $ \ell $-ideal.
    \begin{enumerate}[\normalfont(i)]
    \item The relation	\(\cre_I \) from \emph{Definition \ref{def.quot_conv_rel}} is a well-defined convexity relation on $ G/I $.
    \item \(\cre_I \) is dense if and only if $ I $ is a $ \cre $-ideal.
    \item The  canonical $ \ell $-group morphism $ \pi_I : G \lonto G/I $ 
	    is a morphism of $ c\ell $-groups $ \pi_I: (G, \cre) \lonto (G/I, \cre_I) $ 
	    with the following property: for every $ c\ell $-group morphism $ f: (G, \cre) \lra (G', \cre')  $ with $ I \subseteq \emph{ker}(f)  $ there exists a unique morphism of $ c\ell $-groups $ \overline{f}: (G/I, \cre_I) \lra (G', \cre') $ with $ \overline{f} \circ \pi_I = f  $.
    \item\label{lem.conv-quotient-is-well-defined.corr} The map 
	    \begin{align*}
		    \{J \subseteq G \ | \ J \text{ a } \cre\hspace{-0.1cm}\text{-ideal with }   I \subseteq J\} &\lra \left\{H \subseteq G/I \ | \ H \text{ a } \cre_I\hspace{-0.1cm}\text{-ideal}\right\}  \\
	    J&\longmapsto J/I
	    \end{align*}
	   is a poset isomorphism.	    
    \end{enumerate}
\end{theorem}
\begin{proof}
	(i). To prove well-definedness, let $ a, a', b, b' \in G $ be such that $ a/I, a'/I, b/I, b'/I \in (G/I)^+ $, $ a/I = a'/I  $ and  $ b/I = b'/I $. Suppose that $ a/I \cre_I b/I $, so that there exists $ i \in I^+ $ with $ |a| +i \cre |b|+i $. It must be shown that there exists $ i' \in I^+ $ such that $ |a'| + i'\cre |b'| + i' $.  Let $ x:= |a'| - |a|$ and $ y:= |b'|-|b|  $ and note that $ x, y \in I $. Define $ i':= i+  2|x| + |y| \in I^+ $. 

	\noindent \textit{Claim.} $0 \leq y + 2|x| + |y| \leq  2(x + 2|x| + |y|)  $.
	
	\noindent \textit{Proof of Claim.} $ 0 \leq y + 2|x| + |y|  $ is clear from $ y + |y| = y + (y \vee (-y)) \geq y + (-y) = 0 $ and the other inequality follows from \[
	2(x + 2|x| + |y|) - (y + 2|x| + |y|) = (2x + 2|x|)+ (|y|-y) \geq 0 
	.\]  \hfill $ \square_{\text{Claim}} $

	\noindent Since \[
|a'| + i' = |a| + i + (|a'|-|a|) + 2|x| + |y| = |a|+i + x + 2|x| +|y| 			
	\]  and $ x + 2|x| +|y| \geq 0 $, the assumption  $|a|+i \cre |b|+i $ implies 
\[
|a'| + i' \cre |b|+i + x + 2|x| + |y| .
\] Moreover, $  |b|+i + x + 2|x| + |y| \cre |b|+i + 2(x + 2|x| + |y|) $ by (C3) and (C5), and also $    2(x + 2|x| + |y|) \cre y + 2|x| + |y| $ by the Claim and Lemma \ref{lem.prop_conv_rel.I.leq}, therefore 
\[
|a'| + i' \cre |b|+i + y + 2|x| + |y|= |b'| +i'.
\] This shows that $ a/I\cre_I b/I $ implies $ a'/I \cre_I b'/I $, and the converse follows by symmetry. It remains to show that $ \cre_I $ is a convexity relation on $ G/I $. 

(C1), (C5) and (C6) for $ \cre_I $ follow by taking $ i= 0 \in I^+$ as a witness and from the fact that $ \cre $ satisfies these axioms. (C2) follows from the fact that if $ |a|+i \cre |b|+i $ and $ |b|+j \cre |c|+j $ for $ i, j \in I^+ $, then $ |a|+i+j \cre |c|+i+j $. Pick now $ a/I, b/I, c/I \in (G/I)^+ $ with $ a/I \cre_I b/I $. Since $ a/I = |a/I| = |a|/I $, we may assume that  $ a \geq 0 $ and similarly $ b ,  c \geq 0  $. Then $ a/I \cre_I b/I $ implies $ a + i \cre b+i $ for some $  i \in I^+ $, hence $  |a+c| + i = a +c +i  \cre b+c +i \cre |b+c| +i$ and thus $ (a+c)/I \cre_I (b+c)/I $, so $ \cre_I $ satisfies (C3). To conclude, \[
|a\wedge c| + i = (a\wedge c) + i = (a +i) \wedge (c+i) \cre(b +i) \wedge (c+i) = |b\wedge c|+i
,\] so $ \cre_I $ satisfies (C4). 

(ii). Suppose first that $ \cre_I $ is dense. Pick $a, b \in G^+$  with $ a \in I $ and $ a \cre b $. Then  $ 0/I = a/I\cre_I b/I$, so $ b \in I $. Conversely, suppose that $ I $ is a $ \cre $-ideal and let $ a/I \in (G/I)^+ $ be such that $0/I \cre_I a/I  $. Then $ i \cre |a|+i $ for some $ i \in I^+ $, therefore $ |a|+i \in I $ and thus $ a \in I $, hence $ a/I = 0/I $.

(iii). Let $ f : (G, \cre) \lra (G', \cre') $ be a  morphism of $ c\ell $-groups with $ I \subseteq \text{ker}(f) $. It suffices to show that the unique $ \ell $-group morphism $ \overline{f}: G/I  \lra G' $ with $ \overline{f} \circ \pi_I = f  $, namely the one given by $ \overline{f}(a/I)= f(a) $, preserves the convexity relation. Let $ a/I, b/I \in (G/I)^+ $ be such that $ a/I \cre_I b/I $. Assume without loss of generality that $ a, b \geq 0 $  and let $ i \in I^+ $ be such that $ a+i \cre b+i $. Then \[
\overline{f}(a/I) = f(a) =f(a) + f(i)= f(a+i) \cre' f(b+i) = \overline{f}(b/I).
\] 

(iv).     It is enough to show that if  \(J \subseteq G\) is an  \(\ell\)-ideal with \(I \subseteq J\), then \(J\) is a \(\cre\)-ideal if and only if $ J/I $ is a \(\cre_I\)-ideal.  Let $ J \subseteq G$ be an $ \ell $-ideal with $ I \subseteq J $. Suppose first that $ J $ is $ \cre $-ideal and let $ a/I, b/I \in (G/I)^+ $ be such that $ a/I \cre_I b/I $ and $ a/I \in J/I $. Then $ |a|+i \cre |b|+i $ for some $ i \in I^+ $ and since $ |a|+i \in J $, it follows that $|b|+i \in J $, so that $ b/I \in J/I $. Conversely, suppose that $ J/I $ is a $ \cre_I $-ideal and suppose that $ a\cre b $ for some $ a, b \in G^+ $ with $ a \in J $. Then $ a/I \cre_I b/I $ and  $ a/I \in J/I $, from which $ b/I \in J/I $ and $ b \in J $ follow.
\end{proof}

\begin{corollary}\label{cor.descrp_spec_conv_rel_quot}
	Let $ (G, \cre)  $ be a $ c\ell $-group and   $ I \subseteq G $ be an  $ \ell $-ideal. 
	\begin{enumerate}[\normalfont(i), ref=\ref{cor.descrp_spec_conv_rel_quot} (\roman*)]
\item		The map \begin{align*}
	 V_{\cre}(I) &\longrightarrow \ell\emph{-Spec}(G/I, \cre_I)   \\ 
	\mathfrak{p}&\longmapsto \mathfrak{p}/I
\end{align*}
is a homeomorphism.
\item\label{cor.descrp_spec_conv_rel_quot.spec-prec_cong_spec/prec_0} The map \begin{align*}
	 \ell\emph{-Spec}(G, \cre) &\longrightarrow \ell\emph{-Spec}(G/\langle 0 \rangle_{\cre}, \cre_{\langle 0 \rangle_{\cre}})   \\ 
	\mathfrak{p}&\longmapsto \mathfrak{p}/I
\end{align*}
is a homeomorphism.	
\end{enumerate}\end{corollary}

\begin{proof}
	(i). The map $ V(I) \lra \ell\text{-Spec}(G/I) $ given by $ \mathfrak{p} \mapsto \mathfrak{p}/I $ is a homeomorphism for any $ \ell $-ideal $ I $, hence the statement follows by Theorem \ref{lem.conv-quotient-is-well-defined} \ref{lem.conv-quotient-is-well-defined.corr}.

(ii). Note that 
\begin{align*}
	V_{\cre}(\langle 0 \rangle_{\cre}) &= V(\langle 0 \rangle_{\cre}) \cap \ell\text{-Spec}(G,\cre)  
\\
						 &=\overline{V(0 ) \cap \ell\text{-Spec}(G,\cre)}^{\ell\text{-Spec}(G)} \cap \ell\text{-Spec}(G,\cre) & \text{by Lemma \ref{lem.interaction_V_I_prec.clos_l-spec}}\\
						 &=\ell\text{-Spec}(G,\cre),
\end{align*}
therefore the statement follows by (i).
\end{proof}

To prove that arbitrary small limits and colimits exist in $ c\ell\textbf{-Gp} $ as well as to give an explicit description of these (Corollary \ref{cor.category-of-clgrps-is-complete-and-cocomplete}) we deploy the theory of topological functors as presented in \cite[Chapter VI, Section 21]{joy}, which is briefly recalled here.  Topological functors turn out to be a suitable categorical tool to transfer completeness and cocompleteness of $ \ell\textbf{-Gp} $ to $ c\ell\textbf{-Gp} $ via the forgetful functor $ U : c\ell\textbf{-Gp} \lra \ell\textbf{-Gp} $.

The main idea behind topological functors is as follows. The forgetful functor $ U : \textbf{Top} \lra \textbf{Set} $ sending a topological space to its underlying set has the following property: given a set $ X $ and a family of functions $ f_\lambda : X  \lra U(Y_\lambda) $ where each $ Y_\lambda $ is a topological space, there exists a smallest topology on $ X $ such that all  functions $ f_\lambda $ are continuous, namely the initial topology  on  $ X $ with respect to the given family of functions $ f_\lambda $. An arbitrary functor  $ U : \mathbb{C} \lra \mathbb{D} $ is \textit{topological} if it satisfies the categorical version of this same property: every $ U $-structured source has a unique $ U $-initial lift, see the definitions below.  

If $ U : \mathbb{C} \lra \mathbb{D} $ is a topological functor, then $ U $ also satisfies the categorical version of the property defining  the final topology: every $ U $-structured sink has a unique $  U$-final lift. Initial lifts of $ U $-structured sources are used to lift limits in $ \mathbb{D} $ to limits in $ \mathbb{C} $, and final lifts of $ U  $-structured sinks are used to lift colimits in $ \mathbb{D} $ to colimits in $ \mathbb{C} $. It is in this way that completeness and cocompleteness of $ \mathbb{D} $ is transferred to $ \mathbb{C} $ via $ U $, see Theorem \ref{lem.top-funct-props}.

\begin{definition}[Definition 17.1 in \cite{joy}]
	 Let \(\mathbb{C}\) and \(\mathbb{D}\) be categories and $ U: \mathbb{C} \lra \mathbb{D} $ be a functor.
	 \begin{enumerate}[\normalfont(i)]
	  \item A \textit{$ U $-structured source} is a pair $(f_\lambda : D \to U(C_\lambda))_{\Lambda}:=  (D, (f_\lambda, C_\lambda)_{\lambda \in \Lambda}) $ consisting of  an object $ D \in \mathbb{D} $ and $ \mathbb{D} $-morphisms $ f_\lambda : D \lra U(C_\lambda) $ indexed by some class $ \Lambda $. A $ U $-structured source is \textit{small} if the indexing class $ \Lambda $ is a set.

	  \item  A \textit{$ U $-structured sink} is a pair $(f_\lambda : U(C_\lambda)\to D)_{\Lambda}:= ((f_\lambda, C_\lambda)_{\lambda \in \Lambda}, D) $ consisting of an object $ D \in \mathbb{D} $ and  $ \mathbb{D} $-morphisms $ f_\lambda : U(C_\lambda)\lra D  $ indexed by some class $ \Lambda $.	A $ U $-structured sink is \textit{small} if the indexing class $ \Lambda $ is a set.
 \end{enumerate}
		  \end{definition}

\begin{definition}
		 Let \(\mathbb{C}\) and \(\mathbb{D}\) be categories and $ U: \mathbb{C} \lra \mathbb{D} $ be a functor.
		 \begin{enumerate}[\normalfont(i)]
		 \item 	 An \textit{$ U $-initial lift of a $ U $-structured source}  $  (f_\lambda : D \to U(C_\lambda))_{\Lambda} $ consists of an object $ \widehat{D} \in \mathbb{C} $ and $ \mathbb{C} $-morphisms $ \widehat{f}_{\lambda}: \widehat{D} \lra C_{\lambda} $ such that:
			 \begin{enumerate}[\normalfont(a)]
			 \item 	$ U(\widehat{D}) = D $ and $ U(\widehat{f}_{\lambda}) = f_{\lambda} $.
			 \item For all objects \(C \in \mathbb{C}\), all $ \mathbb{C} $-morphisms \(h_\lambda : C \lra C_\lambda\) and  all $ \mathbb{D} $-morphisms \(h : U(C) \lra D\) with \(f_\lambda \circ h = U(h_\lambda)\), there exists a unique $ \mathbb{C} $-morphism \(\overline{h} : C \lra \widehat{D}\) such that \(U(\overline{h}) = h\) and \(\widehat{f}_\lambda \circ \overline{h} = h_\lambda\). 
			 \end{enumerate}
In a diagram:
\begin{center}
\begin{tikzpicture}[
    every node/.style={inner sep=3pt},
    arr/.style={->,shorten >=2pt,shorten <=2pt},
    lab/.style={font=\small},
    scale=0.75
  ]

  \node (C)   at (0,2.6) {$\forall\, C$};
  \node (D)   at (3.6,2.6) {$\widehat{D}$};
  \node (Cl)  at (3.6,0) {$C_\lambda$};

  \draw[arr,dashed] (C) -- (D)
    node[midway,above,lab] {$\exists!\,\overline{h}$};
  \draw[arr] (D) -- (Cl)
    node[midway,right,lab] {$\widehat{f}_\lambda$};
  \draw[arr] (C) -- (Cl)
    node[midway,below left,lab] {$\forall\, h_\lambda$};

  \draw[->,shorten >=2pt,shorten <=2pt] (5.2,1.3) -- (7.0,1.3)
    node[midway,above,lab] {$U$};

  \node (UC)  at (8.6,2.6) {$U(C)$};
  \node (UD)  at (13.0,2.6) {$U(\widehat{D}) = D$};
  \node (UCl) at (13.0,0) {$U(C_\lambda)$};

  \draw[arr] (UC) -- (UD)
    node[midway,above,lab] {$\forall\, h$};
  \draw[arr] (UD) -- (UCl)
    node[midway,right,lab] {$U(\widehat{f}_\lambda)=f_\lambda$};
  \draw[arr] (UC) -- (UCl)
    node[midway,below left,lab] {$U(h_\lambda)$};
\end{tikzpicture}	
\end{center}
		 \item An \textit{$U$-final lift of a $U$-structured sink} $(f_\lambda : U(C_\lambda) \to D)_{\lambda\in\Lambda}$ consists of an object $\widehat{D} \in \mathbb{C}$ and $\mathbb{C}$-morphisms $\widehat{f}_{\lambda}: C_{\lambda} \lra \widehat{D}$ such that:
\begin{enumerate}[\normalfont(a)]
    \item $U(\widehat{D}) = D$ and     $U(\widehat{f}_{\lambda}) = f_{\lambda}$.
    \item For all objects $C \in \mathbb{C}$, all $\mathbb{C}$-morphisms $h_\lambda : C_\lambda \lra C$ and all $\mathbb{D}$-morphisms $h : D \lra U(C)$ with $h \circ f_\lambda = U(h_\lambda)$, there exists a unique $ \mathbb{C} $-morphism $\overline{h} : \widehat{D} \lra C$ such that $ U(\overline{h}) = h $ and $     \overline{h} \circ \widehat{f}_\lambda = h_\lambda. $
\end{enumerate}
In a diagram:
\begin{center}
\begin{tikzpicture}[
    every node/.style={inner sep=3pt},
    arr/.style={->,shorten >=2pt,shorten <=2pt},
    lab/.style={font=\small},
    scale=0.75
  ]

  \node (C)   at (0,2.6) {$\forall\, C$};
  \node (D)   at (3.6,2.6) {$\widehat{D}$};
  \node (Cl)  at (3.6,0) {$C_\lambda$};

  \draw[arr,dashed] (D) -- (C)
    node[midway,above,lab] {$\exists!\,\overline{h}$};
  \draw[arr] (Cl) -- (D)
    node[midway,right,lab] {$\widehat{f}_\lambda$};
  \draw[arr] (Cl) -- (C)
    node[midway,below left,lab] {$\forall\, h_\lambda$};

  \draw[->,shorten >=2pt,shorten <=2pt] (5.2,1.3) -- (7.0,1.3)
    node[midway,above,lab] {$U$};

  \node (UC)  at (8.6,2.6) {$U(C)$};
  \node (UD)  at (13.0,2.6) {$U(\widehat{D}) = D$};
  \node (UCl) at (13.0,0) {$U(C_\lambda)$};

  \draw[arr] (UD) -- (UC)
    node[midway,above,lab] {$\forall\, h$};
  \draw[arr] (UCl) -- (UD)
    node[midway,right,lab] {$U(\widehat{f}_\lambda)=f_\lambda$};
  \draw[arr] (UCl) -- (UC)
    node[midway,below left,lab] {$U(h_\lambda)$};
\end{tikzpicture}	
\end{center}\end{enumerate}
\end{definition}

\begin{definition}[Definition 21.1 \cite{joy}]\label{def.topfun}
		 Let \(\mathbb{C}\) and \(\mathbb{D}\) be categories. A functor $ U: \mathbb{C} \lra \mathbb{D} $ is \textit{topological} if every $ U $-structured source has a unique  $ U $-initial lift.
\end{definition}

    \begin{theorem} \label{lem.top-funct-props}
        Let \(U : \mathbb{C} \lra \mathbb{D}\) be a topological functor. Then:
        \begin{enumerate} [\normalfont(i), ref = \ref{lem.top-funct-props} (\roman*)]
		\item Every $ U $-structured sink has a unique $ U $-final lift.
            \item\label{lem.top-funct-props.has-adjoints} \(U\) has a left adjoint \(U_L\) and a right adjoint \(U_R\); moreover, \(U \circ U_L = U \circ U_R = \textnormal{id}_{\mathbb{D}}\).

            \item\label{lem.top-funct-props.limits-and-colimits} \(U\) uniquely lifts limits (via initially) and colimits (via finality). That is:
		    \begin{enumerate}[\normalfont(a)]
		    \item If $ D =  \emph{lim} \ U(C_{\lambda}) $, then $ \widehat{D}  = \emph{lim} \ C_{\lambda}$, where $ \widehat{D} $ is the unique $ U $-initial lift of the $ U $-structured source $ (D \to U(C_{\lambda}))_{\Lambda}  $.
		    \item If $ D =  \emph{colim} \ U(C_{\lambda}) $, then $ \widehat{D}  = \emph{colim} \ C_{\lambda}$, where $ \widehat{D} $ is the unique $ U $-final lift of the $ U $-structured sink $ (U(C_{\lambda})\to D)_{\Lambda}  $.
		    \end{enumerate}
    \item\label{lem.top-funct-props.complete} If $ \mathbb{D} $ is (co)complete, then $ \mathbb{C} $ is (co)complete.
\end{enumerate}
    \end{theorem}
    \begin{proof}
        Proofs of all of these can be found in \cite[Chapter VI, Section 21]{joy}. In particular: (i) is Theorem 21.9, \((\textnormal{ii})\) is Proposition \(21.12\), \((\textnormal{iii})\) is Proposition \(21.15\), and (iv) is Theorem 21.16 (1). Note that (iv) is an immediate consequence of (iii).
    \end{proof}

\begin{proposition}\label{prop.small_topo}
	Let $ U : \mathbb{C} \lra \mathbb{D} $ be a faithful functor such that for all $ D \in \mathbb{D} $, the class $ \{ C \in \mathbb{C} \mid U(C) =D \}  $ is a set. The following are equivalent:
	\begin{enumerate}[\normalfont(i)]
	\item $ U $ is a topological functor.
	\item Every small $ U $-structured source has a unique $ U $-initial lift.
	\item Every small $ U $-structured sink has a unique $ U $-final lift.
	\end{enumerate}
\end{proposition}

\begin{proof}
	This is \cite[Proposition 21.34]{joy}. Note that $ U $ being faithful is the same as saying that $ (\mathbb{C}, U) $ is a \textit{concrete category over $ \mathbb{D} $} \cite[Definition 5.1 (1)]{joy} and the other assumption on $ U $ says that $ (\mathbb{C}, U) $ is \textit{fibre-small}, see items (1) and (5) in \cite[Definition 5.4]{joy}.
\end{proof}

    \begin{theorem} \label{thm.clgrp-to-lgrp-funct-is-topological}
        The forgetful functor $ U: c\ell\emph{\textbf{-Gp}} \lra \ell\emph{\textbf{-Gp}} $ given by $ (G, \cre) \mapsto G $ is topological.  In particular, if $ \mathcal{S}:=(f_{\lambda} : G \to U(G_{\lambda}, \cre_{\lambda}))_{\Lambda} $ is a non-empty small $ U $-structured source, then
        \[a \cre^{\mathcal{S}} b \overset{\emph{def}}{\iff} f_\lambda(a) \cre_\lambda f_\lambda(b) \text{ for all }\lambda \in \Lambda \ \ (a, b \in G^+)\]
is a convexity relation on $ G $ such that $ \widehat{G}:= (G, \cre^{\mathcal{S}}) $ and $ \widehat{f}_{\lambda} := f_\lambda $ constitute the unique $ U $-initial lift of $ \mathcal{S} $. Further:
\begin{enumerate}[\normalfont(i)]
\item $ \cre^{\mathcal{S}} $ is the largest convexity relation on $ G $  such that each $ f_{\lambda}   $ is a $ c\ell $-group morphism $ (G, \cre^{\mathcal{S}})\lra (G_{\lambda}, \cre_\lambda) $.
\item $ \ell\emph{-Spec}(G, \cre^\mathcal{S}) = \overline{\bigcup_{\lambda \in \Lambda} \ell\emph{-Spec}(f_{\lambda})(\ell\emph{-Spec}(G_\lambda, \cre_{\lambda}))}^{\emph{con}}   $.
\item 	\(\cre^{\mathcal{S}}\) is dense if and only if \(\bigcap_{\lambda \in \Lambda} f_\lambda^{-1}(\langle 0 \rangle_{\cre_\lambda}) = \{0\}\).
\end{enumerate}    \end{theorem}
    \begin{proof}
The forgetful functor $ U: c\ell\textbf{-Gp} \lra \ell\textbf{-Gp} $ is clearly faithful. Moreover, for each $ H \in \ell\textbf{-Gp} $, the class $ \{ (G, \cre) \in c\ell\textbf{-Gp} \mid U(G, \cre) = H \}  $ is precisely the set $ \{ (H, \cre) \mid \ \cre \text{is a convexity relation on }H\}  $. Therefore by Proposition \ref{prop.small_topo} it suffices to check that every small $ U $-structured source $ \mathcal{S}:=(f_{\lambda} : G \to U(G_{\lambda}, \cre_{\lambda}))_{\Lambda} $ has a unique $ U $-initial lift.

Evidently $ \cre^{\mathcal{S}} $ as defined above is a convexity relation on $ G $ and each $ \widehat{f}_{\lambda} := f_{\lambda} $ is a $ c\ell $-group morphism $\widehat{f}_{\lambda}: (G, \cre^\mathcal{S}) \lra (G_\lambda, \cre_\lambda) $. To show that this choice of data is a $ U $-initial lift of $ \mathcal{S} $, let \((G',\cre')\) be a \(c\ell\)-group, \( h_{\lambda}: (G', \cre') \lra (G_{\lambda}, \cre_\lambda)\) be $ c\ell $-group morphisms  and  $ h: G' \lra G $ be an $ \ell $-group morphism with \(f_\lambda \circ h = U(h_\lambda)\).  Observe that if  \(a,b \in G'^+\) and $ \lambda \in \Lambda $,  then
        \[a \cre' b \Ra h_{\lambda}(a) \cre_\lambda h_{\lambda}(b)  \Ra f_\lambda(h(a)) \cre_\lambda f_\lambda(h(b)),\]
from which it follows that $ h(a) \cre^{\mathcal{S}} h(b) $. Hence $ \overline{h}:=h $ is a $ c\ell $-group morphism $  \overline{h}: (G', \cre') \lra (G, \cre^{\mathcal{S}})$ and clearly unique with $ U(\widehat{h})= h $ and $ \widehat{f}_{\lambda} \circ \overline{h}= h_{\lambda} $. 

It remains to argue that this $ U $-initial lift is unique. Note that any other $ U $-initial lift of $ \mathcal{S} $ is of the form $ (G, \cre^*) $, where $ \cre^* $ is a convexity relation on $ G $ such that each $ f_{\lambda}: G \lra G_\lambda $ is a $ c\ell $-group morphism $  (G, \cre^*) \lra (G_{\lambda}, \cre_\lambda) $. It thus suffices to show that $ \cre^* \ = \ \cre^\mathcal{S} $. But this is clear: the inclusion $ \cre^* \ \subseteq  \ \cre^{\mathcal{S}} $ follows from   $ (G, \cre^\mathcal{S})$ being a $ U $-initial lift,   and the other inclusion  follows from $ (G, \cre^*)$ being a $ U $-initial lift,  taking in both cases $ G':= G $, $ h:= \text{id}_G : G \lra G $ and $ h_{\lambda} := f_{\lambda} $.

(i). Let $ \cre' $ be any convexity relation on $ G $ such that  each $ f_{\lambda}   $ is a $ c\ell $-group morphism $ (G, \cre')\lra (G_{\lambda}, \cre_\lambda) $. Then $ \cre' \ \subseteq \ \cre^{\mathcal{S}} $ follows from the fact that $ (G, \cre^{\mathcal{S}}) $ is a $ U $-initial lift taking $ h:= \text{id}_G $ and $ h_{\lambda} := f_{\lambda} $.

(ii). By (i),  Theorem \ref{cor.bij-of-conv-rels-and-procons} and Remark \ref{rem.iso_cat}, $ X:= \ell\text{-Spec}(G,\cre^{\mathcal{S}}) $ is the smallest proconstructible subset of $ \ell\text{-Spec}(G) $ with $ G \in X $ and $ \ell\text{-Spec}(f_{\lambda})( \ell\text{-Spec}(G_\lambda,\cre_\lambda)) \subseteq X $ for all $ \lambda \in \Lambda $. The statement is immediate from this.

(iii). Suppose first that $ \cre^{\mathcal{S}} $ is dense and pick \(a \in I:= \bigcap_{\lambda \in \Lambda} f_\lambda^{-1}(\langle 0 \rangle_{\cre_\lambda})\) with \(a\geq 0\). In particular, \(f_\lambda(a) \in \langle 0 \rangle_{\cre_\lambda}\), and so \(0 \cre_\lambda f_\lambda(a)\) for all \(\lambda \in \Lambda\). Thus, \(0 \cre^{\mathcal{S}} a\), and therefore \(a = 0\), so \( I= \{0\}\). Conversely, suppose that $ I = \{ 0 \}  $ and pick \(a \in G^+\) with \(0 \cre^{\mathcal{S}} a\). By definition, \(0 \cre_\lambda f_{\lambda}(a)\) for all \(\lambda \in \Lambda\),  so \(a \in I = \{0\}\) and \(\cre\) is dense.
    \end{proof}

By Theorem \ref{lem.top-funct-props.has-adjoints} and Theorem \ref{thm.clgrp-to-lgrp-funct-is-topological}, the forgetful functor $ U: c\ell\textbf{-Gp} \lra \ell\textbf{-Gp} $ has  a left adjoint $ U_L $ and a right adjoint $ U_R $. It is straightforward to check that $ U_L(G):= (G, \cre^{\text{st}}) $ and $ U_R(G) := (G, \cre_{\{ G \} }) $.   Moreover, it is an immediate consequence of Theorem \ref{lem.top-funct-props.complete}, Theorem \ref{thm.clgrp-to-lgrp-funct-is-topological} and the fact that $ \ell\textbf{-Gp} $ is complete and cocomplete that $ c\ell\textbf{-Gp} $ is also complete and cocomplete. Before recording this in Corollary \ref{cor.category-of-clgrps-is-complete-and-cocomplete}, we describe $ U $-final lifts of $ U $-structured sinks for $ U: c\ell\textbf{-Gp} \lra \ell\textbf{-Gp} $ in order to compute colimits in $ c\ell\textbf{-Gp} $:

    \begin{proposition} \label{lem.final-cre}
    Let $ U: c\ell\emph{\textbf{-Gp}} \lra \ell\emph{\textbf{-Gp}} $ be the topological functor from \emph{Theorem \ref{thm.clgrp-to-lgrp-funct-is-topological}} and let $ \mathcal{S}:=(f_{\lambda} :  U(G_{\lambda}, \cre_{\lambda})\to G )_{\Lambda} $ be a small $ U $-structured sink. Define the proconstructible subset \[
    X(\mathcal{S}):= \bigcap_{\lambda \in \Lambda} \ell\textnormal{-Spec}(f_\lambda)^{-1}(\ell\textnormal{-Spec}(G_\lambda,\cre_\lambda)) \subseteq \ell\emph{-Spec}(G)
    .\] 
    \begin{enumerate}[\normalfont(i)]
    \item 	$ \widehat{G} := (G, \cre_{X(\mathcal{S})}) $ and $ \widehat{f}_{\lambda}:= f_\lambda $ constitute the unique $ U $-final lift of $ \mathcal{S} $.
    \item $ \cre_{X(\mathcal{S})}$ is the smallest convexity relation on $ G $ such that each $ f_\lambda $ is a $ c\ell $-group morphism $ (G_\lambda, \cre_\lambda) \lra (G, \cre_{X(\mathcal{S})}) $.
    \end{enumerate}
    \end{proposition}
    \begin{proof}
         The pair \((G,\cre_{X(\mathcal{S})})\) is a \(c\ell\)-group by Theorem \ref{cor.bij-of-conv-rels-and-procons} and $ \ell\text{-Spec}(f_\lambda)(X(\mathcal{S})) \subseteq \ell\text{-Spec}(G_\lambda, \cre_\lambda) $ for all $ \lambda $ by definition of $ X(\mathcal{S}) $. Therefore  each $ f_\lambda $ is a $ c\ell $-group morphism $ (G_\lambda, \cre_\lambda) \lra (G, \cre_{X(\mathcal{S})}) $ by Lemma \ref{lem.spec-func-restricts-to-conv-spec} and  $ X(\mathcal{S}) = \ell\text{-Spec}(G, \cre_{X(\mathcal{S})}) $.

	 (i). To show that this choice of data is a $ U $-final lift of $ \mathcal{S} $, let \((G',\cre')\) be a \(c\ell\)-group, \( h_{\lambda}: (G_{\lambda}, \cre_\lambda) \lra (G', \cre')\) be $ c\ell $-group morphisms  and  $ h:  G\lra G' $ be an $ \ell $-group morphism with \( h \circ f_\lambda = U(h_\lambda)\). It suffices to show that $ h $ is a $ c\ell $-group morphism $ (G,\cre_{X(\mathcal{S})}) \lra (G', \cre') $. In turn, it is enough to show \(\ell\textnormal{-Spec}(h)(\ell\text{-Spec}(G', \cre')) \subseteq X(\mathcal{S})\) by Lemma \ref{lem.spec-func-restricts-to-conv-spec}.   By applying the \(\ell\textnormal{-Spec}\) functor to $ h \circ f_\lambda = U(h_\lambda) $,  the following diagram commutes for all $ \lambda $:
\begin{center}
\begin{tikzpicture}[
    every node/.style={inner sep=3pt},
    arr/.style={->,shorten >=2pt,shorten <=2pt},
    lab/.style={font=\small},
    scale=0.75
  ]

  \node (UC)  at (7,2.6) {$\ell\text{-Spec}(G')$};
  \node (UD)  at (13.0,2.6) {$\ell\text{-Spec}(G)$};
  \node (UCl) at (13.0,0) {$\ell\text{-Spec}(G_\lambda)$};

  \draw[arr] (UC) -- (UD)
    node[midway,above,lab] {$\ell\text{-Spec}(h)$};
  \draw[arr] (UD) -- (UCl)
    node[midway,right,lab] {$\ell\text{-Spec}(f_\lambda)$};
  \draw[arr] (UC) -- (UCl)
    node[midway,below left,lab] {$\ell\text{-Spec}(U(h_\lambda))$};
\end{tikzpicture}	
\end{center}
Pick $ \mathfrak{p} \in \ell\text{-Spec}(G', \cre') $. Since $ h_\lambda $ is a $ c\ell $-group morphism, $$ \ell\text{-Spec}(U(h_\lambda))(\mathfrak{p})\in  \ell\text{-Spec}(G_\lambda, \cre_\lambda), $$
hence by commutativity of the diagram above \[
\ell\text{-Spec}(h)(\mathfrak{p}) \in \ell\text{-Spec}(f_\lambda)^{-1}( \ell\text{-Spec}(G_\lambda, \cre_\lambda))
.\] Since this holds for all $ \lambda $, it follows that  $  \ell\text{-Spec}(h)(\mathfrak{p}) \in X(\mathcal{S})$. Therefore the given choice of data is a $ U $-final lift of $ \mathcal{S} $. The fact that it is unique follows by the same argument given in Theorem \ref{thm.clgrp-to-lgrp-funct-is-topological}.

(ii). By Theorem \ref{cor.bij-of-conv-rels-and-procons} and Lemma \ref{lem.spec-func-restricts-to-conv-spec} it suffices to show that $ X(\mathcal{S}) $ is the largest proconstructible subset of $ \ell\text{-Spec}(G) $ containing $ G $ such that $ \ell\text{-Spec}(f_{\lambda})(X(\mathcal{S})) \subseteq \ell\text{-Spec}(G_\lambda, \cre_\lambda) $ for all $ \lambda $. Let $ Y \subseteq \ell\text{-Spec}(G)$  be proconstructible with $ G \in Y $ such that $ \ell\text{-Spec}(f_{\lambda})(Y) \subseteq \ell\text{-Spec}(G_\lambda, \cre_\lambda) $ for all $ \lambda $. Then $ Y \subseteq \ell\text{-Spec}(f_\lambda)^{-1}(\ell\text{-Spec}(G_\lambda, \cre_\lambda)) $ for all $ \lambda $ and thus $ Y \subseteq X(\mathcal{S}) $.
\end{proof}

    \begin{corollary} \label{cor.category-of-clgrps-is-complete-and-cocomplete}
        The category $ c\ell\emph{\textbf{-Gp}} $ is complete and cocomplete. In particular, if $ \Lambda \lra c\ell\emph{\textbf{-Gp}} $ is a small diagram given by $ \lambda \mapsto (G_\lambda, \cre_\lambda) $, then:
\begin{enumerate}[\normalfont(i)]
\item $ \emph{lim}\  (G_{\lambda}, \cre_\lambda) = (\emph{lim} \ G_\lambda, \cre^{\mathcal{S}}) $, where $ \cre^\mathcal{S} $ is the largest convexity relation on $ \emph{lim} \ G_\lambda $ turning all the universal $ \ell $-group morphisms of the $ U $-structured source $ \mathcal{S}:=(p_{\lambda} : \emph{lim} \ G_\lambda \to G_{\lambda})_{\Lambda} $ into $ c\ell $-group morphisms $ p_\lambda : (\emph{lim} \ G_\lambda, \cre^\mathcal{S}) \lra (G_{\lambda}, \cre_\lambda) $ \emph{(Theorem \ref{thm.clgrp-to-lgrp-funct-is-topological})}. Explicitly: 
        \[a \cre^{\mathcal{S}} b \iff p_\lambda(a) \cre_\lambda p_\lambda(b) \text{ for all }\lambda \in \Lambda \ \ (a, b \in G^+).\]
\item $ \emph{colim}\  (G_{\lambda}, \cre_\lambda) = (\emph{colim} \ G_\lambda, \cre_{X(\mathcal{S})}) $ where $ \cre_{X(\mathcal{S})} $ is the smallest convexity relation on $ \emph{colim} \ G_\lambda $ turning all the universal $ \ell $-group morphisms of the $ U $-structured sink $ \mathcal{S}:=(q_{\lambda} : G_{\lambda} \to \emph{colim} \ G_\lambda )_{\Lambda} $ into $ c\ell $-group morphisms $ q_\lambda : (G_{\lambda}, \cre_\lambda) \lra (\emph{colim} \ G_\lambda, \cre_{X(\mathcal{S})})  $ \emph{(Proposition \ref{lem.final-cre})}. Explicitly, $ \cre_{X(\mathcal{S})} $ is the convexity relation on $ \emph{colim} \ G_\lambda $ corresponding to the proconstructible subset \[
    X(\mathcal{S}):= \bigcap_{\lambda \in \Lambda} \ell\textnormal{-Spec}(q_\lambda)^{-1}(\ell\textnormal{-Spec}(G_\lambda,\cre_\lambda)).
    \]
\end{enumerate}
\end{corollary}
    \begin{proof}
        Immediate from  Theorem  \ref{lem.top-funct-props.limits-and-colimits}, Theorem \ref{thm.clgrp-to-lgrp-funct-is-topological}, and Proposition \ref{lem.final-cre}.
\end{proof}

Completeness and cocompleteness of $ c\ell\textbf{-Gp} $ together with the existence of quotients of $ c\ell $-groups provided by Theorem \ref{lem.conv-quotient-is-well-defined} imply that  the presheaf $ \mathcal{F}_{\cre} $ on $ \ell\text{-Spec}(G, \cre)_{\text{inv}} $ from Definition \ref{def.presh} can also be taken to be a presheaf of $ c\ell $-groups. We conclude observing that the convexity relation of a  direct limit in $ c\ell\textbf{-Gp} $ admits a more explicit description:

\begin{corollary}
Let $ \Lambda \lra c\ell\emph{\textbf{-Gp}} $ be a directed system given by $ \lambda \mapsto (G_\lambda, \cre_\lambda) $ and let $ \mathcal{S}:=(q_{\lambda} : G_{\lambda} \to \varinjlim \ G_\lambda) $ be the $ U $-structured sink given by the universal $ \ell $-group morphisms. The convexity relation $ \cre_{X(\mathcal{S})}$ of the direct limit $  \varinjlim \ (G_\lambda, \cre_\lambda) $  is given by 
\begin{align*}
	(a, \mu) \cre_{X(S)} (b, \nu) \iff & \exists \lambda \geq \mu, \nu  : q_{\mu\lambda}(a) \cre_\lambda	q_{\nu\lambda}(b) 
\end{align*}
 for all $ \mu, \nu \in \Lambda $, $ a^+ \in G_\mu $ and $ b^+ \in G_{\nu} $.
\end{corollary}

\begin{proof}
It is straightforward to check that the binary relation $ \cre $ on the right hand side is a well-defined convexity relation on $ \varinjlim \ G_\lambda $.\footnote{This also follows from general model-theoretic reasons. The category $ c\ell\textbf{-Gp} $ is the category of models and homomorphisms of a universal Horn theory \cite[p. 416]{hodges} in the language $\mathscr{L}:= \{+, -, 0 , \vee, \wedge, \cre\} $. The binary relation on the right hand side appearing in the statement is exactly the interpretation of $ \cre $ in the direct limit of $ \mathscr{L} $-structures $ \varinjlim \ (G_\lambda, \cre_\lambda)  $ \cite[pp. 50 - 51]{hodges}, hence by the preservation result \cite[Theorem 2.4.6]{hodges}, the interpretation of $ \cre $ in $ \varinjlim \ (G_\lambda, \cre_\lambda)  $ is a convexity relation. See also \cite[Exercise 5.2.24]{chang/keisler.model_theory}.}

It remains to show that $ \cre $ is the smallest convexity relation on $ \varinjlim \ G_\lambda  $ such that all the universal $ \ell $-group morphisms $ q_\lambda $ are $ c\ell $-group morphisms. Hence let $ \cre' $ be a convexity relation on $ \varinjlim \ G_\lambda  $ such that all universal $ \ell $-group morphisms $ q_\lambda $ are $ c\ell $-group morphisms. Let $ (a, \mu), (b, \nu) \in (\varinjlim \ G_\lambda)^+  $ be such that $ (a, \mu) \cre (b, \nu)$, so that $ q_{\mu\lambda}(a) \cre_\lambda	q_{\nu\lambda}(b)  $ for some $ \lambda \geq \mu, \nu $. Then \[ (a, \mu)= q_{\lambda}(q_{\mu\lambda}(a))  \cre' q_{\lambda}(q_{\nu\lambda}(b)) = (b, \nu),\]
and so $ \cre \ \subseteq \ \cre' $, as required.
\end{proof}

\noindent \textbf{Declaration of AI use.} We have used Claude Sonnet 5.5 and ChatGPT-6 Luna to do literature searches, identify possible errors in proofs, check grammar and typographical errors, and create all diagrams appearing the paper.   Johnstone's notion of a flat sublocale  was pointed out by ChatGPT-6 Luna in a literature search whose goal was to relate the patching condition with known results in frame theory. All proofs have been fully constructed and written by us, the authors of the paper. We have reviewed and verified all output and take full responsibility for the content of the paper.


\printbibliography

@misc{piepenborn2024modeltheorylocalreal,
      title={Model Theory of Local Real Closed SV-Rings of Finite Rank}, 
      author={Palomino Piepenborn, Ricardo J.},
      year={2024},
      eprint={2409.20295},
      archivePrefix={arXiv},
      primaryClass={math.LO},
      url={https://arxiv.org/abs/2409.20295}, 
}

@article {global_subdirect,
    AUTHOR = {Krauss, Peter H. and Clark, David M.},
     TITLE = {Global subdirect products},
   JOURNAL = {Mem. Amer. Math. Soc.},
  FJOURNAL = {Memoirs of the American Mathematical Society},
    VOLUME = {17},
      YEAR = {1979},
    NUMBER = {210},
     PAGES = {ii+109},
}

@article {schwartz.basic,
    AUTHOR = {Schwartz, Niels},
     TITLE = {The basic theory of real closed spaces},
   JOURNAL = {Mem. Amer. Math. Soc.},
  FJOURNAL = {Memoirs of the American Mathematical Society},
    VOLUME = {77},
      YEAR = {1989},
    NUMBER = {397},
     PAGES = {viii+122},
}

@incollection {weis.latprod,
    AUTHOR = {Weispfenning, Volker},
     TITLE = {Lattice products},
 BOOKTITLE = {Logic {C}olloquium '78 ({M}ons, 1978)},
    SERIES = {Stud. Logic Found. Math.},
    VOLUME = {97},
     PAGES = {423--426},
 PUBLISHER = {North-Holland, Amsterdam-New York},
      YEAR = {1979},
}

@phdthesis{weispfenning.latprod,
  title={Model Theory of Lattice Products},
  author={Weispfenning, Volker},
  year={1978},
  school       = {Heidelberg University},
  type         = {Habilitation thesis},
  pages = {1-235},
}

@article {wehrung.spectral,
    AUTHOR = {Wehrung, Friedrich},
     TITLE = {Spectral spaces of countable {A}belian lattice-ordered groups},
   JOURNAL = {Trans. Amer. Math. Soc.},
  FJOURNAL = {Transactions of the American Mathematical Society},
    VOLUME = {371},
      YEAR = {2019},
    NUMBER = {3},
     PAGES = {2133--2158},
}

@article {prime_spec_l-gp,
    AUTHOR = {Cignoli, R. and Gluschankof, D. and Lucas, F.},
     TITLE = {Prime spectra of lattice-ordered abelian groups},
   JOURNAL = {J. Pure Appl. Algebra},
  FJOURNAL = {Journal of Pure and Applied Algebra},
    VOLUME = {136},
      YEAR = {1999},
    NUMBER = {3},
     PAGES = {217--229},
}

@book {chang/keisler.model_theory,
    AUTHOR = {Chang, C. C. and Keisler, H. J.},
     TITLE = {Model theory},
    SERIES = {Studies in Logic and the Foundations of Mathematics},
    VOLUME = {73},
   EDITION = {Third},
 PUBLISHER = {North-Holland Publishing Co., Amsterdam},
      YEAR = {1990},
}

@book {hodges,
    AUTHOR = {Hodges, Wilfrid},
     TITLE = {Model theory},
    SERIES = {Encyclopedia of Mathematics and its Applications},
    VOLUME = {42},
 PUBLISHER = {Cambridge University Press, Cambridge},
      YEAR = {1993},
     PAGES = {xiv+772},
}

@article {joy,
    AUTHOR = {Ad\'amek, Ji\v r\'i{} and Herrlich, Horst and Strecker, George
              E.},
     TITLE = {Abstract and concrete categories: the joy of cats},
      NOTE = {Reprint of the 1990 original [Wiley, New York; MR1051419]},
   JOURNAL = {Repr. Theory Appl. Categ.},
  FJOURNAL = {Reprints in Theory and Applications of Categories},
    NUMBER = {17},
      YEAR = {2006},
     PAGES = {1--507},
}

@book {ega1,
    AUTHOR = {Grothendieck, A. and Dieudonn\'e, J. A.},
     TITLE = {\'El\'ements de g\'eom\'etrie alg\'ebrique. {I}},
    SERIES = {Grundlehren der mathematischen Wissenschaften [Fundamental
              Principles of Mathematical Sciences]},
    VOLUME = {166},
 PUBLISHER = {Springer-Verlag, Berlin},
      YEAR = {1971},
     PAGES = {ix+466},
}

@incollection {schwartz.rings_of_cts_functions_as_rcrs,
    AUTHOR = {Schwartz, Niels},
     TITLE = {Rings of continuous functions as real closed rings},
 BOOKTITLE = {Ordered algebraic structures ({C}ura\c{c}ao, 1995)},
     PAGES = {277--313},
 PUBLISHER = {Kluwer Acad. Publ., Dordrecht},
      YEAR = {1997},
}

@article{ball/hager.localic,
title = {On the localic Yosida representation of an archimedean lattice ordered group with weak order unit},
journal = {Journal of Pure and Applied Algebra},
volume = {70},
number = {1},
pages = {17-43},
year = {1991},
author = {Ball, Richard N. and Hager, Anthony W.},
}

@article {madden.frames_ass_with_l-gp,
    AUTHOR = {Madden, James J.},
     TITLE = {Frames associated with an abelian {$l$}-group},
   JOURNAL = {Trans. Amer. Math. Soc.},
  FJOURNAL = {Transactions of the American Mathematical Society},
    VOLUME = {331},
      YEAR = {1992},
    NUMBER = {1},
     PAGES = {265--279},
}

@article {ball/hager/kizanis.epi_adj,
    AUTHOR = {Ball, Richard N. and Hager, Anthony W. and Kizanis, Ann},
     TITLE = {Epimorphic adjunction of a weak order unit to an {A}rchimedean
              lattice-ordered group},
   JOURNAL = {Proc. Amer. Math. Soc.},
  FJOURNAL = {Proceedings of the American Mathematical Society},
    VOLUME = {116},
      YEAR = {1992},
    NUMBER = {2},
     PAGES = {297--303},
}

@misc{tressl2016interpretingformulasdivisiblelattice,
      title={Interpreting formulas of divisible lattice ordered abelian groups}, 
      author={Tressl, Marcus},
      year={2016},
      eprint={1609.07522},
      archivePrefix={arXiv},
      primaryClass={math.LO},
      url={https://arxiv.org/abs/1609.07522}, 
}

@book {bcr.rag,
    AUTHOR = {Bochnak, Jacek and Coste, Michel and Roy, Marie-Fran\c coise},
     TITLE = {Real algebraic geometry},
    SERIES = {Ergebnisse der Mathematik und ihrer Grenzgebiete (3) [Results
              in Mathematics and Related Areas (3)]},
    VOLUME = {36},
      NOTE = {Translated from the 1987 French original,
              Revised by the authors},
 PUBLISHER = {Springer-Verlag, Berlin},
      YEAR = {1998},
     PAGES = {x+430},
}

@article {semi,
    AUTHOR = {Bhattacharjee, Papiya and Hager, Anthony W. and McGovern,
              Warren Wm. and Wynne, Brian},
     TITLE = {Semi-boolean and {Y}osida {$\ell $}-groups, {M}art\'inez and
              {Y}osida frames, and the {$G+B$} construction},
   JOURNAL = {Order},
  FJOURNAL = {Order. A Journal on the Theory of Ordered Sets and its
              Applications},
    VOLUME = {43},
      YEAR = {2026},
    NUMBER = {1, Paper No. 10},
     PAGES = {1-19},
}

@article {scowcroft.alg,
    AUTHOR = {Scowcroft, Philip},
     TITLE = {Algebraically closed and existentially closed {A}belian
              lattice-ordered groups},
   JOURNAL = {Algebra Universalis},
  FJOURNAL = {Algebra Universalis},
    VOLUME = {75},
      YEAR = {2016},
    NUMBER = {3},
     PAGES = {257--300},
}

@article {bigard.semi,
    AUTHOR = {Bigard, Alain},
     TITLE = {Sur les {$z$}-sous-groupes d'un groupe r\'eticul\'e},
   JOURNAL = {C. R. Acad. Sci. Paris S\'er. A-B},
  FJOURNAL = {Comptes Rendus Hebdomadaires des S\'eances de l'Acad\'emie des
              Sciences. S\'eries A et B},
    VOLUME = {266, A261–A262}, 
      YEAR = {1968},

}

@article {dube.d-nucl,
    AUTHOR = {Dube, Themba and Sithole, Lindiwe},
     TITLE = {On the sublocale of an algebraic frame induced by the
              {$d$}-nucleus},
   JOURNAL = {Topology Appl.},
  FJOURNAL = {Topology and its Applications},
    VOLUME = {263},
      YEAR = {2019},
     PAGES = {90--106},
}

@article {schwartz.universelle,
    AUTHOR = {Schwartz, Niels},
     TITLE = {Eine universelle {E}igenschaft reell abgeschlossener
              {R}\"aume},
   JOURNAL = {Comm. Algebra},
  FJOURNAL = {Communications in Algebra},
    VOLUME = {18},
      YEAR = {1990},
    NUMBER = {3},
     PAGES = {755--774},
}

@book {lat_th,
     TITLE = {Lattice theory: special topics and applications. {V}ol. 1},
    EDITOR = {Gr\"atzer, George and Wehrung, Friedrich},
 PUBLISHER = {Birkh\"auser/Springer, Cham},
      YEAR = {2014},
     PAGES = {xiv+468},
}

@book {picado/pultr.frames_and_locales,
AUTHOR = {Picado, Jorge and Pultr, Ale\v s},
 TITLE = {Frames and locales},
SERIES = {Frontiers in Mathematics},
  NOTE = {Topology without points},
PUBLISHER = {Birkh\"auser/Springer Basel AG, Basel},
  YEAR = {2012},
 PAGES = {xix+398},
}

@article {fleeby,
    AUTHOR = {Knox, Michelle L. and McGovern, Warren Wm.},
     TITLE = {Feebly projectable {$\ell$}-groups},
   JOURNAL = {Algebra Universalis},
  FJOURNAL = {Algebra Universalis},
    VOLUME = {62},
      YEAR = {2009},
    NUMBER = {1},
     PAGES = {91--112},
}

@book {johnstone.stone_spaces,
    AUTHOR = {Johnstone, Peter T.},
     TITLE = {Stone spaces},
    SERIES = {Cambridge Studies in Advanced Mathematics},
    VOLUME = {3},
 PUBLISHER = {Cambridge University Press, Cambridge},
      YEAR = {1982},
     PAGES = {xxi+370},
}

@article {mart/zenk.when_alg_is_reg,
    AUTHOR = {Martinez, Jorge and Zenk, Eric R.},
     TITLE = {When an algebraic frame is regular},
   JOURNAL = {Algebra Universalis},
  FJOURNAL = {Algebra Universalis},
    VOLUME = {50},
      YEAR = {2003},
    NUMBER = {2},
     PAGES = {231--257},
}

@article {mart_frames,
    AUTHOR = {Bhattacharjee, Papiya and Klingler, Lee and McGovern, Warren
              Wm.},
     TITLE = {Mart\'inez frames},
   JOURNAL = {Houston J. Math.},
  FJOURNAL = {Houston Journal of Mathematics},
    VOLUME = {49},
      YEAR = {2023},
    NUMBER = {3},
     PAGES = {463--487},
}

@book {engelking.gen_top,
    AUTHOR = {Engelking, Ryszard},
     TITLE = {General topology},
    SERIES = {Sigma Series in Pure Mathematics},
    VOLUME = {6},
   EDITION = {Second},
      NOTE = {Translated from the Polish by the author},
 PUBLISHER = {Heldermann Verlag, Berlin},
      YEAR = {1989},
     PAGES = {viii+529},
}

@book {gillman/jerison.rings_cts_func,
    AUTHOR = {Gillman, Leonard and Jerison, Meyer},
     TITLE = {Rings of continuous functions},
    SERIES = {The University Series in Higher Mathematics},
 PUBLISHER = {D. Van Nostrand Co., Inc., Princeton, N.J.-Toronto-London-New
              York},
      YEAR = {1960},
     PAGES = {ix+300},
}

@article {gehrke/vanGool.sheaves_duality,
    AUTHOR = {Gehrke, Mai and v. Gool, Samuel J.},
     TITLE = {Sheaves and duality},
   JOURNAL = {J. Pure Appl. Algebra},
  FJOURNAL = {Journal of Pure and Applied Algebra},
    VOLUME = {222},
      YEAR = {2018},
    NUMBER = {8},
     PAGES = {2164--2180},
}

@article {marra.chinese_MV_l-gp,
    AUTHOR = {Marra, Vincenzo},
     TITLE = {The {C}hinese remainder theorem for strongly semisimple
              {MV}-algebras and lattice-groups},
   JOURNAL = {Math. Slovaca},
  FJOURNAL = {Mathematica Slovaca},
    VOLUME = {65},
      YEAR = {2015},
    NUMBER = {4},
     PAGES = {829--840},
}

@incollection {johnson/sun.rep_ua_sheaf_quot,
    AUTHOR = {Johnson, Michael and Sun, Shu Hao},
     TITLE = {Remarks on representations of universal algebras by sheaves of
              quotient algebras},
 BOOKTITLE = {Category theory 1991 ({M}ontreal, {PQ}, 1991)},
    SERIES = {CMS Conf. Proc.},
    VOLUME = {13},
     PAGES = {299--307},
     YEAR={1992},
}

@article {swamy.rep_ua_sheaf,
    AUTHOR = {Swamy, U. Maddana},
     TITLE = {Representation of universal algebras by sheaves},
   JOURNAL = {Proc. Amer. Math. Soc.},
  FJOURNAL = {Proceedings of the American Mathematical Society},
    VOLUME = {45},
      YEAR = {1974},
     PAGES = {55--58},
}

@article {vaggione.sheaf_chinese,
    AUTHOR = {Vaggione, Diego J.},
     TITLE = {Sheaf representation and {C}hinese remainder theorems},
   JOURNAL = {Algebra Universalis},
  FJOURNAL = {Algebra Universalis},
    VOLUME = {29},
      YEAR = {1992},
    NUMBER = {2},
     PAGES = {232--272},
}

@article {cornish.chinese_sheaf,
    AUTHOR = {Cornish, William H.},
     TITLE = {The {C}hinese remainder theorem and sheaf representations},
   JOURNAL = {Fund. Math.},
  FJOURNAL = {Polska Akademia Nauk. Fundamenta Mathematicae},
    VOLUME = {96},
      YEAR = {1977},
    NUMBER = {3},
     PAGES = {177--187},
}

@incollection {wolf.sheaf_arithm,
    AUTHOR = {Wolf, Albrecht},
     TITLE = {Sheaf representations of arithmetical algebras},
 BOOKTITLE = {Recent advances in the representation theory of rings and
              {$C^*$}-algebras by continuous sections ({S}em., {T}ulane
              {U}niv., {N}ew {O}rleans, {L}a., 1973)},
    SERIES = {Mem. Amer. Math. Soc.},
    VOLUME = {No. 148},
     PAGES = {87--93},
      YEAR = {1974},
}

@article {tressl.z-radical,
    AUTHOR = {Tressl, Marcus},
     TITLE = {Computation of the {$z$}-radical in {$C(X)$}},
   JOURNAL = {Adv. Geom.},
  FJOURNAL = {Advances in Geometry},
    VOLUME = {6},
      YEAR = {2006},
    NUMBER = {1},
     PAGES = {139--175},
}

@book {bkw.groupes,
    AUTHOR = {Bigard, Alain and Keimel, Klaus and Wolfenstein, Samuel},
     TITLE = {Groupes et anneaux r\'eticul\'es},
    SERIES = {Lecture Notes in Mathematics},
    VOLUME = {608},
 PUBLISHER = {Springer-Verlag, Berlin-New York},
      YEAR = {1977},
     PAGES = {xi+334},
}

@article {schwartz.sheaves,
    AUTHOR = {Schwartz, Niels},
     TITLE = {Sheaves of abelian {$l$}-groups},
   JOURNAL = {Order},
  FJOURNAL = {Order. A Journal on the Theory of Ordered Sets and its
              Applications},
    VOLUME = {30},
      YEAR = {2013},
    NUMBER = {2},
     PAGES = {497--526},
}

@book {anderson.feil/lat_ord_pg,
    AUTHOR = {Anderson, Marlow and Feil, Todd},
     TITLE = {Lattice-ordered groups},
    SERIES = {Reidel Texts in the Mathematical Sciences},
      NOTE = {An introduction},
 PUBLISHER = {D. Reidel Publishing Co., Dordrecht},
      YEAR = {1988},
     PAGES = {x+190},
}

@book {darnel.theory_of_l-groups,
    AUTHOR = {Darnel, Michael R.},
     TITLE = {Theory of lattice-ordered groups},
    SERIES = {Monographs and Textbooks in Pure and Applied Mathematics},
    VOLUME = {187},
 PUBLISHER = {Marcel Dekker, Inc., New York},
      YEAR = {1995},
     PAGES = {viii+539},
}

@article {prestel/schmid.ex_closed_dom_rad_rel,
    AUTHOR = {Prestel, A. and Schmid, J.},
     TITLE = {Existentially closed domains with radical relations: an
              axiomatization of the ring of algebraic integers},
   JOURNAL = {J. Reine Angew. Math.},
  FJOURNAL = {Journal f\"ur die Reine und Angewandte Mathematik. [Crelle's
              Journal]},
    VOLUME = {407},
      YEAR = {1990},
     PAGES = {178--201},
}

@incollection {prestel/schwartz.mod_th_rcr,
    AUTHOR = {Prestel, Alexander and Schwartz, Niels},
     TITLE = {Model theory of real closed rings},
 BOOKTITLE = {Valuation theory and its applications, {V}ol. {I}
              ({S}askatoon, {SK}, 1999)},
    SERIES = {Fields Inst. Commun.},
    VOLUME = {32},
     PAGES = {261--290},
 PUBLISHER = {Amer. Math. Soc., Providence, RI},
      YEAR = {2002},
}

@phdthesis{rjpp.thesis,
  author       = {Palomino Piepenborn, Ricardo J.},
  title        = {Contributions to the Model Theory of Lattice-Ordered Algebras},
  school       = {The University of Manchester},
  year         = {2025},
  month        = {March},
  day          = {13},
  type         = {PhD thesis},
  url          = {https://research.manchester.ac.uk/en/studentTheses/contributions-to-the-model-theory-of-lattice-ordered-algebras/},
addendum={Last accessed: 23/11/2026},  
}

@misc{schwartz.convex,
  author        = {Schwartz, Niels},
  title         = {Convex Extensions of Partially Ordered Rings},
  year          = {2004},
  url={https://www.fim.uni-passau.de/fileadmin/dokumente/fakultaeten/fim/lehrstuhl/schwartz/Publications/Convex_Ext_of_Porings_01.pdf},
addendum={A series of lectures given at the conference \enquote{Géométrie algébrique et analytique réelle} in Kenitra, Morocco. Last accessed: 11/12/2026}, 
}

@misc{shenweis,
  author        = {Shen, Fuxing and Weispfenning, Volker},
  title         = {Continuous functions: $\ell$-groups and decision problems},
  year          = {1987},
  addendum={Preliminary report, Universität Heidelberg},
}

@misc{john,
      title={A Model Companion for Abelian Lattice-Ordered Groups with a Valuation}, 
      author={Stokes-Waters, John},
      year={2026},
      eprint={2603.09423},
      archivePrefix={arXiv},
      primaryClass={math.LO},
      url={https://arxiv.org/abs/2603.09423}, 
}

@book {dickmann/schwartz/tressl.specbook,
    AUTHOR = {Dickmann, Max and Schwartz, Niels and Tressl, Marcus},
     TITLE = {Spectral spaces},
    SERIES = {New Mathematical Monographs},
    VOLUME = {35},
 PUBLISHER = {Cambridge University Press, Cambridge},
      YEAR = {2019},
     PAGES = {xvii+633},
}

@article {compl_lat_ord,
    AUTHOR = {Conrad, Paul and Martinez, Jorge},
     TITLE = {Complemented lattice-ordered groups},
   JOURNAL = {Indag. Math. (N.S.)},
  FJOURNAL = {Koninklijke Nederlandse Akademie van Wetenschappen.
              Indagationes Mathematicae. New Series},
    VOLUME = {1},
      YEAR = {1990},
    NUMBER = {3},
     PAGES = {281--297},
}

@incollection {weis.mod_th,
    AUTHOR = {Weispfenning, Volker},
     TITLE = {Model theory of abelian {$\ell$}-groups},
 BOOKTITLE = {Lattice-ordered groups},
    SERIES = {Math. Appl.},
    VOLUME = {48},
     PAGES = {41--79},
 PUBLISHER = {Kluwer Acad. Publ., Dordrecht},
      YEAR = {1989},
}

@article{rump.z-projectable,
    AUTHOR = {Rump, Wolfgang},
     TITLE = {Abelian lattice-ordered groups and a characterization of the maximal spectrum of a Pr\"ufer domain},
   JOURNAL = {Journal of Pure and Applied Algebra},
    VOLUME = {218},
      YEAR = {2014},
     PAGES = {2204-2217},
}

\end{document}